\RequirePackage{fix-cm}
\documentclass[aop,preprint]{imsart}
\RequirePackage{amsthm,amsmath,amsfonts,amssymb}
\RequirePackage[numbers,sort&compress]{natbib}
\RequirePackage[mathscr]{euscript}
\RequirePackage{booktabs,array,xcolor}
\RequirePackage{microtype}
\RequirePackage[hyperfootnotes=false,colorlinks,allcolors=blue]{hyperref}

\startlocaldefs
\DeclareFontShape{T1}{ptm}{m}{scit}{<->ssub*ptm/m/it}{}

\theoremstyle{plain}
\newtheorem{theorem}{Theorem}[section]
\newtheorem{lemma}[theorem]{Lemma}
\newtheorem{proposition}[theorem]{Proposition}
\newtheorem{corollary}[theorem]{Corollary}
\theoremstyle{definition}
\newtheorem{definition}[theorem]{Definition}
\newtheorem{remark}[theorem]{Remark}
\numberwithin{equation}{section}

\newcommand{\R}{\mathbb R}
\newcommand{\N}{\mathbb N}
\newcommand{\Z}{\mathbb Z}
\newcommand{\PP}{\mathbb P}
\newcommand{\E}{\mathbb E}
\newcommand{\one}{\mathbf 1}
\newcommand{\eps}{\varepsilon}
\newcommand{\cX}{\mathcal X}
\newcommand{\cA}{\mathcal A}
\newcommand{\cP}{\mathcal P}
\newcommand{\cF}{\mathcal F}
\newcommand{\cH}{\mathcal H}
\newcommand{\cT}{\mathcal T}
\newcommand{\cR}{\mathcal R}
\newcommand{\Mplus}{\mathcal M_+}
\newcommand{\Leb}{\operatorname{Leb}}
\newcommand{\diam}{\operatorname{diam}}
\newcommand{\fm}{\mathfrak m}
\newcommand{\bG}{\mathbf G}
\newcommand{\bD}{\mathbf D}
\newcommand{\bS}{\mathbf S}
\newcommand{\Hball}{\mathscr H}
\newcommand{\Cball}{\mathscr C}
\newcommand{\Bball}{\mathscr B}
\newcommand{\SB}{\mathrm{SB}}

\newcommand{\BERNSTEINCITE}{\cite[Chapter~2]{BLM2013}}
\newcommand{\TUSNADYCITE}{in the weaker form implied by
\cite[Theorem~1.1]{Massart2002}, which uses the same quantile transformation
for every $m\ge1$ and gives the smaller constant $3/4$ in place of $1$;
see also \cite{BretagnolleMassart1989,CarterPollard2004}}
\endlocaldefs

\hypersetup{bookmarksdepth=2,pdftitle={The Positivity Barrier in Empirical-to-Gaussian Approximation},pdfauthor={Lei Huang, Jianyu Lin, Tianyu Wang, and Lingyou Pang}}

\providecommand{\bseriesno}[1]{\textbf{#1}}

\begin{document}
\begin{frontmatter}
\pdfsubject{Preprint}
\title{The Positivity Barrier in Empirical-to-Gaussian Approximation}
\runtitle{The Positivity Barrier}
\runauthor{L. Huang, J. Lin, T. Wang and L. Pang}

\begin{aug}
\author[A]{\fnms{Lei}~\snm{Huang}\ead[label=e1]{lllhuang@ucdavis.edu}}
\author[B]{\fnms{Jianyu}~\snm{Lin}\thanksref{equal}\ead[label=e2]{jlin153@jh.edu}}
\author[C]{\fnms{Tianyu}~\snm{Wang}\thanksref{equal}\ead[label=e3]{timmwang@amazon.com}}
\author[B]{\fnms{Lingyou}~\snm{Pang}\thanksref{pi}\ead[label=e4]{lpang7@jh.edu}}
\address[A]{Department of Statistics and Data Science, University of California, Davis\printead[presep={,\ }]{e1}}
\address[B]{Department of Applied Mathematics and Statistics, Johns Hopkins University\printead[presep={,\ }]{e2,e4}}
\address[C]{Amazon\printead[presep={,\ }]{e3}}
\end{aug}
\thankstext[*]{equal}{Jianyu Lin and Tianyu Wang contributed equally and share second authorship.}
\thankstext[\textdagger]{pi}{Principal investigator.}

\begin{abstract}
How much of the error in empirical-to-Gaussian approximation is due to
positivity alone? When does the sampling law force a larger error?
If $P$ satisfies local two-sided density bounds and $\alpha\ge d/2$,
explicit bridge-measurable witnesses give a lower bound of order
$r_{n,\alpha}=n^{1/2-\alpha/d}$ simultaneously for all finite
nonnegative measures.
Under global two-sided bounds and for $\alpha>d/2$, we take the
pathwise infimum of the $H^{-\alpha}$ error over all probability measures
and, separately, over exactly $n$ freely chosen equal-weight points.
Both infima have root-mean-square order $r_{n,\alpha}$.
We attain this rate with an unbiased random measure $\mu$ satisfying
$1/2\le d\mu/dP\le 3/2$ and with exact local polynomial designs
allowing repeated points.
The first infimum exceeds $A r_{n,\alpha}$ with probability
$\exp\{-\Theta(n^{d/(2\alpha+d)})\}$ for sufficiently large fixed $A$.
The lower bound holds for every fixed $A>0$.
For $\alpha>d$, both infima are $o(n^{-1/2})$ in root mean square,
whereas a nonzero third central moment gives a $W_2$ lower bound of
order $n^{-1/2}$ for independent samples from $P$. This bound is sharp
conditional on Ruan's weighted finite-dimensional coupling theorem.
We derive an exact RKHS second-moment identity and relative tail
bounds for the dyadic Hungarian coupling, explain its saturation at
high smoothness and study classical distribution-function benchmarks.
\end{abstract}

\end{frontmatter}

\clearpage
{\small\tableofcontents\par}
\clearpage

\section{Introduction}\label{sec:intro}

Let $P_n=n^{-1}\sum_{i=1}^n\delta_{X_i}$ be the empirical measure of independent
observations with law $P$, and let $G_P$ be a centred Gaussian process with
covariance $P(fg)-Pf\,Pg$. A quantitative Gaussian approximation seeks a
coupling for which
\[
 \|\nu_n-G_P\|_{\cF}
 :=\sup_{f\in\cF}|\sqrt n(P_n-P)f-G_P(f)|,
 \qquad \nu_n=\sqrt n(P_n-P),
\]
is small. Classical strong approximation gives accurate such representations,
starting with the empirical distribution function \cite{KMT1975} and
extending to general classes through Haar expansions and multiscale
constructions \cite{Koltchinskii1994,Massart1989,Rio1994}.
For a smoothness ball of order $\alpha$ on a $d$-dimensional domain, however,
the scale $r_{n,\alpha}=n^{1/2-\alpha/d}$ is slower than $n^{-1/2}$ when $d/2<\alpha<d$.
Which constraint forces this scale: the number of observations, their joint
distribution, or the requirement that a measure be nonnegative?

\subsection{Three constraints and a local obstruction}

To separate these mechanisms, we organize the problem into a three-layer
hierarchy of constraints on an object approximating a fixed realization of the
bridge. At layer~\textup{(I)}, we relax the empirical measure to an arbitrary
probability measure chosen after observing the entire bridge, defining the
\emph{relaxed distance}
\[
 \varrho_n(\cF;G_P)
 =\inf_{\mu\in\cP}\|\sqrt n(\mu-P)-G_P\|_{\cF},
\]
where $\cP$ is the set of all probability measures. At layer~\textup{(II)}, we
restrict $\mu$ to an empirical configuration
$\mu_x=n^{-1}\sum_{i=1}^n\delta_{x_i}$ of exactly $n$ freely chosen labels
$x_i$ (repetitions allowed, and still adapted to the full bridge), writing
$q_n(\cF;G_P)=\inf_{x\in\cX^n}\|\sqrt n(\mu_x-P)-G_P\|_{\cF}$. At
layer~\textup{(III)}, we impose the genuine sampling law: the labels must be
independent with joint law $P^{\otimes n}$. For every genuine coupling,
\begin{equation}\label{eq:intro-hierarchy}
 \varrho_n(\cF;G_P)
 \le \inf_{x\in\cX^n}\|\sqrt n(\mu_x-P)-G_P\|_{\cF}
 \le \|\nu_n-G_P\|_{\cF}.
\end{equation}
Both inequalities are non-strict in general. Notice the qualitative shift at
the third step: layers~\textup{(I)} and~\textup{(II)} define pathwise
minimization problems for each bridge realization, whereas layer~\textup{(III)}
constrains the joint distribution of the sample.

The first level already contains an obstruction. For $f\ge0$ and any finite
nonnegative measure $\mu$,
\begin{equation}\label{eq:intro-positivity}
 (\sqrt n(\mu-P)-G_P)(f)\ge -G_P(f)-\sqrt n\,Pf.
\end{equation}
The right-hand side depends only on the bridge. If $P$ has a density bounded
above and below on a small cube, put disjoint nonnegative smooth bumps in
cells of width $w\asymp n^{-1/d}$. A bump of height $w^\alpha$ has
$Pf\asymp w^{d+\alpha}$ and Gaussian standard deviation of order
$w^{d/2+\alpha}$. Thus the two terms on the right of
\eqref{eq:intro-positivity} are comparable at this scale. For a positive
fraction of the cells, the bridge lies below the nonnegativity floor.
Selecting those cells using the bridge alone, and normalizing their sum in
the desired function class, gives an error of order $n^{1/2-\alpha/d}$.

The bridge values on disjoint cells are not independent, and the smoothness
norm of a sum depends on the number of selected bumps.
Lemma~\ref{lem:witness} handles the first issue by an independent Gaussian
correction, and Lemma~\ref{lem:bumps} handles the second. The resulting
Theorem~\ref{thm:lower} holds on one bridge event of probability at least
$1-3e^{-cn}$, simultaneously for \emph{every} finite nonnegative measure.
It applies to all three levels of \eqref{eq:intro-hierarchy}. At
$\alpha=d/2$ it still gives a finite-witness obstruction of constant order;
it requires no bounded bridge on the entire critical ball. No pointwise
Gaussian density is assumed in this argument.

Positivity is not the only barrier: a second obstruction enters only at
layer~\textup{(III)}. For a bounded test function with nonzero third central
moment, the normalized i.i.d.\ sum has third moment of order $n^{-1/2}$,
whereas a centred Gaussian has third moment zero. Comparing third and fourth
moments yields an $n^{-1/2}$ root mean-square (RMS) lower bound for every
genuine coupling (Proposition~\ref{prop:floor}). Because this argument relies
on the sampling law $P^{\otimes n}$, it constrains neither the
probability-measure relaxation $\varrho_n$ nor the free-label infimum $q_n$,
and by itself it implies no $W_1$ lower bound. On the smoothness balls studied
below, the layer~\textup{(I)} positivity barrier and the layer~\textup{(III)}
skewness floor together yield an RMS lower bound of scale
$\max(n^{1/2-\alpha/d},n^{-1/2})$.

\subsection{A constructive companion and its range}

To test when the layer~\textup{(I)} positivity barrier is already achieved by
a genuine layer~\textup{(III)} sample, we analyze the classical equal-mass
dyadic Hungarian construction, which couples recursive binomial splits to
independent normal coordinates
\cite{KMT1975,Koltchinskii1994,Rio1994,BretagnolleMassart1989,Massart2002}.
Drawing independent conditional positions inside terminal cells and applying a
uniform random label permutation restores the exact joint law $P^{\otimes n}$
together with the required bridge. In a separable reproducing kernel Hilbert
space $\cH$, write $\fm_\sigma=\int K_x\,d\sigma(x)$ for the mean embedding.
For an internal cell $Q$ with equal-mass children $Q',Q''$, put
$h_Q=\one_{Q'}-\one_{Q''}$ and $\kappa(Q)=\|\fm_{h_QP}\|_\cH^2$. Writing
$\eps_Q$ for the node count-splitting error and $\tau_L$ for the within-leaf
feature variance, Theorem~\ref{thm:identity} yields the exact identity
\begin{equation}\label{eq:intro-identity}
 \E\|\nu_n-G_P\|_{\cH^*}^2
 =\frac1n\sum_Q\E\eps_Q^2\frac{\kappa(Q)}{P(Q)^2}+2\tau_L.
\end{equation}
The weights are squared differences of \emph{conditional feature means}.
Kernel diameters bound them, but are not the weights in this equality.
The two leaf terms come from empirical positions and the Gaussian residual.
All three error components are orthogonal in $L^2(\PP;\cH)$.

The conditional structure also gives a relative exponential tail. If
$\omega_\ell$ is the maximal kernel diameter at level $\ell$ and
$R_L^2=n^{-1}\sum_{\ell<L}2^\ell\omega_\ell^2+\omega_L^2<\infty$, then
\[
 \PP\{\|\nu_n-G_P\|_{\cH^*}>tR_L\}\le14e^{-t/4},\qquad t\ge0.
\]
This controls every moment for the same coupling. It is a tail in the
relative multiplier $t$, not an $e^{-cn}$ failure probability at a fixed
multiple of $R_L$.

Under a density bounded above and below on the entire cube, regular
partitions and interpolation at each scale yield matching bounds on
\begin{equation}\label{eq:intro-window}
 \frac d2<\alpha<\min\left(d,1+\frac d2\right).
\end{equation}
For the full $H^\alpha$, $B^\alpha_{2,\infty}$ and $C^\alpha$ balls of radius
$M$, this coupling satisfies
\[
 (\E\|\nu_n-G_P\|_{\cF}^p)^{1/p}
 \le C p M n^{1/2-\alpha/d},\qquad p\ge1.
\]
The lower bound applies simultaneously to all nonnegative measures, while
the upper bound uses a genuine sample. All three levels of
\eqref{eq:intro-hierarchy} therefore have the same order in each fixed
$L^p$ norm, $p\ge1$, in this window. In the Sobolev Hilbert setting this
gives matching Wasserstein law distances. For fixed-scale Mat\'ern kernels,
the rate is $n^{-\nu/d}$ when $0<\nu<\min(1,d/2)$. These statements concern
the kernel mean embedding as a random element. Passing to a scalar
statistic such as its squared norm need not preserve a law-distance lower
bound.

\subsection{Positivity, tree saturation, and prior work}

Above \eqref{eq:intro-window}, the quality of this tree must be distinguished
from the best possible coupling. If $d\ge3$ and $\alpha>1+d/2$, its RMS
error for the uniform distribution has exact order $n^{-1/d}$.
Proposition~\ref{prop:tree-saturation} proves this from the internal terms
of \eqref{eq:intro-identity}: integer count increments cannot exactly match
a normal variable, and affine tests detect a feature-mean contrast at every
split. Removing the leaf residual alone cannot remove this obstruction.
At $\alpha=1+d/2$ the available tree upper bound has an additional
$\sqrt{\log n}$. These statements concern a specified construction.

A broader RMS comparison follows from another source. Conditional on the
weighted finite-dimensional theorem of Ruan's preprint
\cite[Theorem~2.1]{Ruan2026}, boundary wavelets give $n^{1/2-\alpha/d}$ for
$d/2<\alpha<d$ and $n^{-1/2}$ for $\alpha>d$ under the same global density
assumption. Appendix~\ref{app:weighted} supplies the derivation, including
centering, the covariance lower bound, and extension to a full sample and
bridge. There is no arbitrary loss in the power of $n$. We keep the
external preprint theorem as an explicit dependency and use an unspecified
absolute constant. Its RMS consequence does not supply the same-coupling
tail estimate or a sequential construction. In dimension one, the ordinary
Sobolev rate table is already obtainable from the construction of Huang and
Dudley \cite{HuangDudley2001}; we do not claim those rates as new.
The high-smoothness question requires a separate upper bound for the two
pathwise relaxations; it cannot be inferred from their positivity lower
bound. Theorem~\ref{thm:three-layer-sobolev} supplies that missing step for
Sobolev balls. For every $\alpha>d/2$, both $\varrho_n$ and $q_n$ have RMS
order $r_{n,\alpha}$. Its first construction is a bridge-measurable density
perturbation with a deterministic positivity margin and exact mean $P$.
Its second construction partitions that random density into integer-mass
rectangles and applies exact equal-weight polynomial designs in every leaf.
Consequently, when $\alpha>d$, both pathwise optima are
$o(n^{-1/2})$, while the genuine-sample $W_2$ distance is at least
$c n^{-1/2}$ by Proposition~\ref{prop:floor}. Conditional on
Proposition~\ref{prop:ruan-weighted}, the genuine-sample $W_2$ distance is
then exactly of order $n^{-1/2}$. This is a strict separation caused by the
sampling-law constraint, not by positivity or the number of free labels.
At $\alpha=d$ the genuine-sample upper and lower bounds leave a logarithmic
gap; both pathwise optima have order $n^{-1/2}$.

Table~\ref{tab:mechanisms} distinguishes the mechanisms and metrics, and
Table~\ref{tab:three-layer-phase} summarizes their rate phases.

The deterministic equal-weight step uses classical ingredients, not a new
cubature theorem in isolation. Kane's exact-size design theorem supplies
polynomial moment designs for every sufficiently large integer budget
\cite{Kane2015}; local Sobolev polynomial approximation is classical
\cite{DupontScott1980}. Brandolini et al. (2014, Introduction, result (1))
already obtain the $n^{-\alpha/d}$ equal-weight order for
$d/2<\alpha<d/2+1$ when an equal-mass mesh partition of a compact manifold
is available: one point is suitably chosen in each cell. Their result (3) gives
all-order Sobolev quadrature with positive weights, not necessarily equal
weights \cite{Brandolini2014}. Separately, Brandolini, Colzani and Travaglini
study approximation of absolutely continuous measures by atomic measures
for ball discrepancy on the torus, including equal-weight and general
nonnegative-weight settings \cite{BrandoliniColzaniTravaglini2025}. These
are important adjacent results, but their stated geometries, density
assumptions and test metrics differ from the bridge-adapted bounded-density
Sobolev problem here. Our use of Kane's exact-size designs is to retain exact
equal weights beyond the one-point-per-cell smoothness range and on
integer-mass leaves for measurable densities bounded above and away from
zero, then combine that
cubature with the clipped Gaussian bridge density. We make no priority claim
for equal-weight cubature or polynomial approximation in isolation.

\begin{table}[t]
\centering\small
\begin{tabular}{@{}>{\raggedright\arraybackslash}p{.21\textwidth}>{\raggedright\arraybackslash}p{.24\textwidth}>{\raggedright\arraybackslash}p{.25\textwidth}>{\raggedright\arraybackslash}p{.21\textwidth}@{}}
\toprule
Mechanism & Assumption & Error scale & Meaning \\
\midrule
Positivity & Local density; $\alpha\ge d/2$ & $n^{1/2-\alpha/d}$ & One event for all nonnegative measures \\
Sample skewness & Bounded test with nonzero third moment & $n^{-1/2}$ & Every genuine coupling, in RMS \\
Dyadic matching & Global density; \eqref{eq:intro-window} & $n^{1/2-\alpha/d}$ & Same coupling, all moments and relative tails \\
Dyadic saturation & Uniform cube; $d\ge3$, $\alpha>1+d/2$ & $n^{-1/d}$ & Exact RMS order of this tree \\
Weighted comparison & Global density; $\alpha>d/2$; Ruan's Theorem~2.1 & $n^{1/2-\alpha/d}$ if $\alpha<d$; $n^{-1/2}\log(en)$ if $\alpha=d$; $n^{-1/2}$ if $\alpha>d$ & Conditional RMS coupling; Sobolev at $\alpha=d$ \\
\bottomrule
\end{tabular}
\caption{Approximation mechanisms in normalized empirical-process units.
Table~\ref{tab:phase} gives the full dyadic upper table, including critical
logarithms. The separate all-smoothness pathwise upper bounds are in
Theorem~\ref{thm:three-layer-sobolev}.}
\label{tab:mechanisms}
\end{table}

\begin{table}[t]
\centering\small
\begin{tabular}{@{}>{\raggedright\arraybackslash}p{.17\textwidth}>{\raggedright\arraybackslash}p{.22\textwidth}>{\raggedright\arraybackslash}p{.25\textwidth}>{\raggedright\arraybackslash}p{.26\textwidth}@{}}
\toprule
Smoothness & (I) All probability measures & (II) Free equal-weight labels & (III) Genuine i.i.d. law \\
\midrule
$d/2<\alpha<d$ & $\|\varrho_n\|_2\asymp r_{n,\alpha}$ & $\|q_n\|_2\asymp r_{n,\alpha}$ & $W_2\asymp r_{n,\alpha}$, upper bound conditional on Ruan; direct dyadic upper in the matching window \\
$\alpha=d$ & $\asymp n^{-1/2}$ & $\asymp n^{-1/2}$ & $c n^{-1/2}\le W_2\le C n^{-1/2}\log(en)$, upper conditional on Ruan; exact logarithm unresolved \\
$\alpha>d$ & $\asymp n^{1/2-\alpha/d}$ & $\asymp n^{1/2-\alpha/d}$ & $W_2\asymp n^{-1/2}$, lower from skewness and upper conditional on Ruan \\
\bottomrule
\end{tabular}
\caption{Three-constraint Sobolev phase map under the global density condition \textup{(D)}, with $r_{n,\alpha}=n^{1/2-\alpha/d}$. Here $\|\cdot\|_2$ denotes the RMS norm over the bridge. The first two columns are RMS norms of pathwise infima; the third is the Wasserstein law distance. Every statement involving the upper bound from Ruan is conditional on the external weighted finite-dimensional theorem of Ruan (2026, Theorem~2.1), with an unspecified absolute constant. At $\alpha=d$ the logarithmic gap is not closed within the scope of this manuscript.}
\label{tab:three-layer-phase}\label{tab:three-layer-phase-main}
\end{table}

\subsection{Distribution functions and scope}

Classical distribution-function problems provide complementary benchmarks that
illustrate the same constraint hierarchy in a different geometry; see also
Beck \cite{Beck1985} for geometric lower bounds on multivariate set-indexed
empirical processes. In dimension $d\ge2$, an explicit hyperbolic Haar witness
gives a count-scaled $L^2$ lower bound of order $(\log n)^{d-3/2}$ at
layer~\textup{(I)}, simultaneously over all probability measures. The same
rate, with a smaller exceptional probability, is also derivable from the
entropy theorem of Blei, Gao and Li \cite{BleiGaoLi2007}, Gaussian small-ball
estimates, and Anderson's inequality \cite{Anderson1955}; we include that
derivation to clarify that the Haar proof supplies an explicit witness rather
than a claim of rate priority. For the supremum norm, a separate counting
argument moves to layer~\textup{(II)}, relying on the equal-weight label
constraint together with a stated Brownian-sheet small-ball hypothesis.

In dimension one, monotonicity of distribution functions isolates the exact
leading constant $1/4$ at layer~\textup{(I)}: a finite-sample bridge argument
with summable exceptional probabilities yields an almost-sure lower limit for
arbitrary sequences of couplings, and the probability-measure relaxation
has exactly this leading constant in probability. The monotone projection identity is classical
\cite{Ubhaya1974}, and the asymptotic constant $1/4$ is also derivable from
the Gaussian increment law of Erd\H{o}s and R\'enyi \cite{ErdosRenyi1970};
our finite-sample argument makes the arbitrary-coupling and arbitrary-sequence
quantifiers explicit without constructing a genuine sample attaining $1/4$.

Two scope boundaries apply throughout. Every upper coupling in this paper is
constructed for a fixed sample size $n$ and therefore does not specify the
joint covariance across sample sizes required of a sequential Kiefer process.
Likewise, a Wasserstein bound between laws does not furnish an exponential
tail bound for a particular coupling. The remainder of the paper is organized
as follows. Section~\ref{sec:positivity} formalizes the three-constraint
hierarchy, duality, and the witness lemma; Section~\ref{sec:lower} establishes
the smoothness positivity lower bound and the genuine-sample skewness floor;
Section~\ref{sec:coupling} derives the RKHS identity and relative tails of the
dyadic Hungarian coupling; Section~\ref{sec:rates} evaluates the matching
window, proves the all-smoothness Sobolev pathwise optima, and diagnoses tree
saturation and external comparisons; Section~\ref{sec:orthants} treats the
distribution-function benchmarks; and Section~\ref{sec:open} synthesizes the
conclusions and remaining scope limits. Technical proofs---including embeddings,
moment and tail bounds, CDF comparisons, external-theorem implications, and
the all-order Sobolev density, cubature, and fixed-multiple-tail
constructions---are placed in Appendices~\ref{app:aux}--\ref{app:relaxed-tail}.
\section{Framework, three constraints, and the positivity relaxation}\label{sec:positivity}

\subsection{Setting and notation}\label{ssec:setting}

Let $(\cX,\cA)$ be a measurable space and $P$ a probability measure on it. We
write $\mu(f)=\mu f=\int f\,d\mu$, $\Mplus$ for the set of finite nonnegative
measures on $(\cX,\cA)$ and $\cP\subset\Mplus$ for the set of probability
measures. For a class $\cF$ of bounded measurable functions and a real function
$\psi$ on $\cF$ we put $\|\psi\|_\cF=\sup_{f\in\cF}|\psi(f)|$. A \emph{$P$-bridge
indexed by $\cF$} is a centred Gaussian process $G=(G(f))_{f\in\cF}$ with
\begin{align}
  \E\,G(f)G(g)=P(fg)-Pf\,Pg,\qquad f,g\in\cF. \label{eq:bridge-cov}
\end{align}
If $f_1,\dots,f_N\in\cF$, $a\in\R^N$ and $\sum_ka_kf_k\in\cF$, then
$G(\sum_ka_kf_k)=\sum_ka_kG(f_k)$ almost surely, because by
\eqref{eq:bridge-cov} the difference has variance zero. We use this for finitely
many linear combinations at a time; these finite-witness arguments need no
further regularity of the paths of $G$.

Given $X_1,\dots,X_n$ independent with law $P$, the empirical measure is
$P_n=n^{-1}\sum_i\delta_{X_i}$ and the empirical process is
$\nu_n=\sqrt n\,(P_n-P)$. A \emph{coupling} is a probability space
$(\Omega,\mathcal E,\PP)$ carrying such a sample and a $P$-bridge $G$ indexed by
$\cF$; the object of study is the random variable $\|\nu_n-G\|_\cF$. When the
supremum is not measurable, a statement such as
``$\|\nu_n-G\|_\cF\ge r$ with probability at least $1-\eta$'' means that the
inequality holds on a measurable event of probability at least $1-\eta$.
The lower bounds of Theorems~\ref{thm:lower}, \ref{thm:orthantL2}
and~\ref{thm:quarter} are of the following stronger kind: we exhibit an event,
determined by finitely many Gaussian functionals of the bridge, on which
$\|\sqrt n(\mu-P)-G\|_\cF\ge r$ \emph{for every} $\mu$ in $\cP$ (or in $\Mplus$);
taking $\mu=P_n$ then gives the statement for every coupling.
Two lower bounds are of a different nature.
Proposition~\ref{prop:floor} is a bound in mean square that uses the law of the
i.i.d.\ sample itself, and not only the fact that $P_n$ is a probability
measure. Theorem~\ref{thm:orthant-sup} holds for measures represented by $n$ equal-weight labels only; repetitions are allowed.

\subsection{Three constraints and four kinds of approximation}\label{ssec:constraints}

For a fixed realization of the bridge $G$, define the layer~\textup{(I)}
probability-measure relaxation and the layer~\textup{(II)} free-label infimum
by
\begin{align}
 \varrho_n(\cF;G)&=\inf_{\mu\in\cP}\|\sqrt n(\mu-P)-G\|_\cF,\notag\\
 q_n(\cF;G)&=\inf_{x\in\cX^n}\|\sqrt n(\mu_x-P)-G\|_\cF,
 \qquad \mu_x=n^{-1}\sum_{i=1}^n\delta_{x_i}.\label{eq:hierarchy-def}
\end{align}
We abbreviate the first quantity to $\varrho_n(\cF)$ when the bridge is
understood. In $q_n(\cF;G)$, repeated labels are permitted, so $\mu_x$ may be
supported on fewer than $n$ distinct points. For every genuine
layer~\textup{(III)} coupling with sample law $P^{\otimes n}$,
$\varrho_n(\cF)\le q_n(\cF;G)\le\|\nu_n-G\|_\cF$ pathwise; neither inequality
is asserted to be strict. Passing from layer~\textup{(II)} to
layer~\textup{(III)} imposes the exact joint distribution $P^{\otimes n}$, not
merely the correct one-dimensional marginal for each label.

Four distinct approximation notions must be kept separate throughout. First,
the quantities in \eqref{eq:hierarchy-def} are pathwise infima over feasible
measures or label configurations for a given bridge. Second, a fixed-$n$
coupling specifies a joint law of $(P_n,G)$ at one sample size $n$; when both
$\nu_n$ and $G$ take values in a separable normed space, the optimal $L^q$
coupling error is the Wasserstein law distance
\[
 W_q(\mathcal L(\nu_n),\mathcal L(G))
 =\inf_{(U,V)}(\E\|U-V\|^q)^{1/q},\qquad q\ge1,
\]
taken over all joint laws with these two marginals. Third, a tail bound for a
specified coupling controls deviations of $\|\nu_n-G\|_\cF$ for that coupling
and does not follow from a $W_q$ bound alone. Fourth, a sequential (Kiefer)
approximation prescribes the joint covariance of the Gaussian processes across
sample sizes; none of our fixed-$n$ upper constructions supplies that
sequential structure.

For lower bounds, the finite-witness convention above avoids any
uncountable intersection of null sets. For upper bounds we use continuous
linear versions on separable Hilbert spaces. In the smoothness applications,
choose $d/2<\beta<\alpha$. The bridge is a continuous random functional on
$H^\beta$, and the other classes are evaluated through their inclusion in
that space after multiplication by a fixed smooth cutoff. If two functions
have the same restriction to the cube, their difference lies in the closed
subspace of $H^\beta$ vanishing there. The bridge vanishes simultaneously
on this subspace: first on a countable dense set, since each variance is
zero, and then everywhere by continuity. Thus these versions respect
restrictions. Every subset of the separable Hilbert space is separable in
its induced metric, so its continuous-functional supremum is determined
by a countable dense subset. For bounded continuous kernels on a compact
cube the map $\mu\mapsto\fm_\mu$ is continuous in the weak topology; for
our other classes its continuity in the stronger $H^{-\beta}$ norm, with $\beta<\alpha$,
suffices.
Consequently the relaxed distances used in moment statements are measurable
infima over countable dense subsets of the compact space of probability
measures. No continuous-functional version is required on the entire
critical $\alpha=d/2$ ball.

\subsection{The basic inequality}

\begin{lemma}[positivity]\label{lem:positivity}
Let $f$ be a bounded measurable function on $\cX$ and $n\ge1$.
\begin{enumerate}
\item[\textup{(i)}] For every $\mu\in\cP$,
  $\ \sqrt n\,(\inf f-Pf)\le\sqrt n\,(\mu-P)(f)\le\sqrt n\,(\sup f-Pf)$.
\item[\textup{(ii)}] If $f\ge0$, then $\sqrt n\,(\mu-P)(f)\ge-\sqrt n\,Pf$ for every
  $\mu\in\Mplus$.
\end{enumerate}
Consequently, if $G$ is a $P$-bridge indexed by $\cF$, then surely, for all
$\mu\in\cP$,
\begin{align}
  \|\sqrt n(\mu-P)-G\|_\cF
  \ge\sup_{f\in\cF}\max\Bigl\{G(f)-\sqrt n\,(\sup f-Pf),\
    -G(f)-\sqrt n\,P(f-\inf f)\Bigr\}, \label{eq:barrier-P}
\end{align}
and, for all $\mu\in\Mplus$,
\begin{align}
  \|\sqrt n(\mu-P)-G\|_\cF
  \ge\sup_{f\in\cF,\ f\ge0}\bigl\{-G(f)-\sqrt n\,Pf\bigr\}. \label{eq:barrier-M}
\end{align}
\end{lemma}

\begin{proof}
(i) and (ii) hold because $\inf f\le\mu f\le\sup f$ for a probability measure and
$\mu f\ge0$ for a nonnegative measure and $f\ge0$. For \eqref{eq:barrier-P} write
$\|\sqrt n(\mu-P)-G\|_\cF\ge G(f)-\sqrt n(\mu-P)(f)\ge G(f)-\sqrt n(\sup f-Pf)$ and
$\|\sqrt n(\mu-P)-G\|_\cF\ge\sqrt n(\mu-P)(f)-G(f)\ge-G(f)-\sqrt n\,P(f-\inf f)$. The
proof of \eqref{eq:barrier-M} is the same with (ii).
\end{proof}

The right-hand sides of \eqref{eq:barrier-P} and \eqref{eq:barrier-M} are
functionals of the Gaussian process alone: they do not involve the sample, the
coupling, or even the fact that $P_n$ is an empirical measure. To see why they
can be large, let $f=\one_A$. Then $-G(f)$ is of the order $\sqrt{P(A)}$ with
probability bounded below, while the penalty is $\sqrt n\,P(A)$; the difference
is positive, of order $n^{-1/2}$, with probability bounded below when
$P(A)$ is a small multiple of $1/n$. This is a localized interpretation
of a Gaussian random functional, not a pointwise density. In words: \emph{on
sets of mass $1/n$ the Gaussian process $P+n^{-1/2}G$ asks for a negative amount
of mass}, and no measure can follow it there. A single set gives only the
trivial order $n^{-1/2}$. The lower bounds of this paper are obtained by adding
up of the order of $n$ such local deficits with a test function that the class
$\cF$ can afford, and the rate is decided by the price $\cF$ puts on such test
functions.

\subsection{Duality: the barrier is the distance to the probability measures}

The next proposition shows that nothing is lost in \eqref{eq:barrier-P}: its
right-hand side is exactly the distance from the Gaussian process to the set of
all centred and rescaled probability measures. We state it for a deterministic
linear functional in the place of a sample path of $G$.

\begin{proposition}[duality]\label{prop:duality}
Let $\cX$ be a compact metric space, $P$ a Borel probability measure on $\cX$,
$\cF\subset C(\cX)$ a convex set with $\cF=-\cF$, and $\ell$ a linear functional on
the linear span of $\cF$. Then for every $n\ge1$,
\begin{align}
  \min_{\mu\in\cP}\ \sup_{f\in\cF}\bigl|\sqrt n\,(\mu-P)(f)-\ell(f)\bigr|
  =\sup_{f\in\cF}\bigl\{\ell(f)-\sqrt n\,(\max f-Pf)\bigr\}, \label{eq:duality}
\end{align}
where both sides may be $+\infty$, and the minimum is attained.
\end{proposition}

\begin{proof}
Let $\Psi(\mu,f)=\ell(f)-\sqrt n\,(\mu-P)(f)$ on $\cP\times\cF$. Since $\cF=-\cF$
and $\Psi(\mu,-f)=-\Psi(\mu,f)$, the left-hand side of \eqref{eq:duality} equals
$\inf_\mu\sup_f\Psi(\mu,f)$. The set $\cP$ is convex and compact in the weak$^*$
topology, and for every $f\in C(\cX)$ the map $\mu\mapsto\Psi(\mu,f)$ is affine and
weak$^*$ continuous. Equip the span of $\cF$ with the finest locally convex
topology, in which every linear functional is continuous; then for every $\mu$
the map $f\mapsto\Psi(\mu,f)$ is linear and continuous on the convex set $\cF$.
Sion's minimax theorem, in the form in which only one of the two sets is
compact \cite[Corollary~3.3 on p.~174]{Sion1958}, therefore applies and gives
\begin{align}
  \min_{\mu\in\cP}\sup_{f\in\cF}\Psi(\mu,f)
  =\sup_{f\in\cF}\min_{\mu\in\cP}\Psi(\mu,f)
  =\sup_{f\in\cF}\Bigl\{\ell(f)+\sqrt n\,Pf-\sqrt n\max_{\mu\in\cP}\mu f\Bigr\},\notag
\end{align}
and $\max_{\mu\in\cP}\mu f=\max f$, attained at a point mass. The minimum over
$\mu$ on the left is attained because $\mu\mapsto\sup_f\Psi(\mu,f)$ is lower
semicontinuous on a compact set.
\end{proof}

The proposition and its proof remain valid when the elements of $\cF$ are
continuous functions on a larger space that contains $\cX$, with $\max f$
understood as the maximum over $\cX$; this is how it is applied to balls of
function spaces on $\R^d$ when $P$ is carried by $[0,1]^d$. When $\cF$ is convex
and symmetric and $G$ is realised as a random linear functional on the span of
$\cF$ (for the unit ball of a reproducing kernel Hilbert space of continuous
functions in Section~\ref{sec:coupling}, for Besov and H\"older balls in
Section~\ref{ssec:besov}), Proposition~\ref{prop:duality} applies to almost
every path: the \emph{relaxed distance}
\begin{align}
  \varrho_n(\cF)=\min_{\mu\in\cP}\|\sqrt n\,(\mu-P)-G\|_\cF
  =\sup_{f\in\cF}\bigl\{G(f)-\sqrt n\,(\max f-Pf)\bigr\} \label{eq:relaxed}
\end{align}
is a lower bound for $\|\nu_n-G\|_\cF$ under every coupling, and it is the best
lower bound that uses only the fact that $P_n$ is a probability measure. (For a
version of $G$ whose paths are not linear, the first expression in
\eqref{eq:relaxed}, with an infimum in place of the minimum, is still a lower
bound for $\|\nu_n-G\|_\cF$, since $P_n\in\cP$; the linearity of the paths is
used only for the second equality.) One of
the findings of this paper is that for smoothness classes with
$\frac d2<\alpha<\min(d,1+\frac d2)$ the relaxed distance
$\varrho_n(\cF)$ already has the order of the optimal coupling
(Corollary~\ref{cor:sharp}), whereas for distribution functions in dimension one
it has the right order and a constant that we compute
(Proposition~\ref{prop:relaxed1d}).

\subsection{The witness lemma}

The following lemma produces the test functions. Adding one independent
scalar normal to the bridge coordinates cancels their rank-one covariance
correction. A pathwise comparison on a high-probability event then reduces
the count of local deficits to independent Gaussian thresholds; it does not
assert conditional binomial domination. In Section~\ref{sec:lower}, the
functions $\varphi_k$ will be bumps of width $w\asymp n^{-1/d}$.

\begin{lemma}[witnesses]\label{lem:witness}
Let $n,N\ge1$ and let $\varphi_1,\dots,\varphi_N$ be bounded measurable nonnegative
functions with pairwise disjoint supports $\{\varphi_k>0\}$, such that
$\sigma_k^2:=P\varphi_k^2>0$ and
\begin{align}
  4\sqrt n\,P\varphi_k\le\sigma_k,\qquad k=1,\dots,N. \label{eq:witness-cond}
\end{align}
For every nonempty $S\subset\{1,\dots,N\}$ let coefficients $a^S_k\ge0$, $k\in S$,
be given, and put $f_S=\sum_{k\in S}a^S_k\varphi_k$. Let $G$ be a $P$-bridge indexed
by a class containing all $\varphi_k$ and all $f_S$, and let
\begin{align}
  \widehat S=\bigl\{k\le N:\ G(\varphi_k)\le-\tfrac12\sigma_k\bigr\}.\notag
\end{align}
Then there is an event $\Omega_0$, measurable with respect to the finitely many
variables $G(\varphi_k)$ and $G(f_S)$, with
\begin{align}
  \PP(\Omega_0)\ge1-e^{-N/51}-2e^{-n/2}, \label{eq:witness-prob}
\end{align}
on which $|\widehat S|\ge N/13$ (in particular $\widehat S\ne\emptyset$, so that
$f_{\widehat S}$ is defined) and, for every $\mu\in\Mplus$,
\begin{align}
  \sqrt n\,(\mu-P)(f_{\widehat S})-G(f_{\widehat S})
  \ \ge\ \frac14\sum_{k\in\widehat S}a^{\widehat S}_k\sigma_k. \label{eq:witness}
\end{align}
\end{lemma}

\begin{proof}
Write $G_k=G(\varphi_k)$. Since $\varphi_k\varphi_l=0$ for $k\ne l$,
\eqref{eq:bridge-cov} gives $\E G_kG_l=\delta_{kl}\sigma_k^2-P\varphi_k\,P\varphi_l$.
Let $q=\Phi(-1)$, where $\Phi$ is the standard normal distribution function; then
$0.158<q<0.159$. Let $\Omega_0$ be the event that $|\widehat S|\ge qN/2$ and that
$G(f_S)=\sum_{k\in S}a^S_kG_k$ for all nonempty $S$; the second requirement
removes a null set, and $qN/2\ge N/13$.

To bound $\PP(\Omega_0^c)=\PP\{|\widehat S|<qN/2\}$, which depends only on the law
of $(G_k)$, we may enlarge the probability space so that it carries a standard
normal variable $\zeta$ independent of $(G_k)$. Put $V_k=G_k+P\varphi_k\,\zeta$.
Then $\E V_kV_l=\delta_{kl}\sigma_k^2$, so $V_1,\dots,V_N$ are independent with
$V_k\sim N(0,\sigma_k^2)$. On the event $\{|\zeta|\le\sqrt n\}$, by
\eqref{eq:witness-cond},
\begin{align}
  V_k\le-\sigma_k\ \Longrightarrow\
  G_k=V_k-P\varphi_k\,\zeta\le-\sigma_k+\sqrt n\,P\varphi_k\le-\tfrac34\sigma_k,\notag
\end{align}
so that $|\widehat S|\ge N':=\#\{k:V_k\le-\sigma_k\}$. The variable $N'$ is
binomial with parameters $N$ and $q$, hence
$\PP\{N'<qN/2\}\le e^{-qN/8}\le e^{-N/51}$ by the Chernoff bound for the lower
tail of a binomial variable: for $0<\eta<1$, Markov's inequality applied to
$e^{-sN'}$ with $e^{-s}=1-\eta$ and $\log(1-q+qe^{-s})\le q(e^{-s}-1)$ give
$\PP\{N'\le(1-\eta)qN\}\le\exp(-qN((1-\eta)\log(1-\eta)+\eta))\le e^{-\eta^2qN/2}$.
Also $\PP\{|\zeta|>\sqrt n\}\le2e^{-n/2}$. This proves
\eqref{eq:witness-prob}.

On $\Omega_0$, for $k\in\widehat S$ we have by \eqref{eq:witness-cond}
$-G_k-\sqrt n\,P\varphi_k\ge\frac12\sigma_k-\frac14\sigma_k=\frac14\sigma_k$. Since
$f_{\widehat S}\ge0$, Lemma~\ref{lem:positivity}(ii) gives for every $\mu\in\Mplus$
\begin{align}
  \sqrt n\,(\mu-P)(f_{\widehat S})-G(f_{\widehat S})
  \ge\sum_{k\in\widehat S}a^{\widehat S}_k\bigl(-G_k-\sqrt n\,P\varphi_k\bigr)
  \ge\frac14\sum_{k\in\widehat S}a^{\widehat S}_k\sigma_k.\notag
\end{align}
\end{proof}

\begin{remark}\label{rem:witness}
The proof uses no entropy bound, no small-ball estimate and no counting of
configurations. It shows that on $\Omega_0$ the functional
$f\mapsto\sqrt n(\mu-P)(f)-G(f)$ is large at the \emph{single} function
$f_{\widehat S}$, which is chosen by the Gaussian process, simultaneously for all
$\mu\in\Mplus$. In particular the bound applies to every random nonnegative
measure in the place of $P_n$, for instance a weighted, smoothed or bootstrap
empirical measure, whenever the approximating Gaussian process is a $P$-bridge.
In each case it is a statement about the distance from
$\sqrt n(\hat\mu-P)$ to a $P$-bridge. For the bootstrap this is not the natural
problem: there $\sqrt n(P_n^*-P_n)$ is centred at $P_n$ and approximated,
conditionally on the sample, by a $P_n$-bridge, and the bound says nothing
about that approximation.
For dependent observations the natural Gaussian limit has a different
covariance; the proof uses \eqref{eq:bridge-cov} and would have to be adapted to
that covariance.
\end{remark}
\section{Universal lower bounds: positivity and skewness}\label{sec:lower}

We now specialize the abstract framework of Section~\ref{sec:positivity} to
smoothness balls in $\R^d$ and establish the two universal lower bounds of the
paper: the layer~\textup{(I)} positivity barrier (Theorem~\ref{thm:lower}),
which holds simultaneously for all finite nonnegative measures under a local
density condition, and the layer~\textup{(III)} skewness floor
(Proposition~\ref{prop:floor}), which requires the genuine i.i.d.\ sampling
law.

\subsection{Function classes}\label{ssec:classes}

Throughout, $\hat f(\xi)=\int_{\R^d}f(x)e^{-i\xi\cdot x}\,dx$. For $\alpha\ge0$ the
Sobolev space $H^\alpha=H^\alpha(\R^d)$ consists of the $f\in L^2(\R^d)$ with
\begin{align}
  \|f\|_{H^\alpha}^2=(2\pi)^{-d}\int_{\R^d}(1+|\xi|^2)^{\alpha}|\hat f(\xi)|^2\,d\xi<\infty.
  \label{eq:sobolev-norm}
\end{align}
For $\alpha>d/2$ every element of $H^\alpha$ has a continuous representative, which
we always use. For $\alpha=k+\gamma$ with $k\in\N_0$ and $\gamma\in(0,1]$ the
H\"older norm of $f\in C^k(\R^d)$ is
\begin{align}
  \|f\|_{C^\alpha}=\max_{|\beta|\le k}\|\partial^\beta f\|_\infty
  +\max_{|\beta|=k}\,\sup_{x\ne y}\frac{|\partial^\beta f(x)-\partial^\beta f(y)|}{|x-y|^\gamma}.
  \label{eq:holder-norm}
\end{align}
For $M>0$ we consider the balls
\begin{align}
  \Hball_\alpha(M)=\{f\in H^\alpha:\ \|f\|_{H^\alpha}\le M\},\qquad
  \Cball_\alpha(M)=\{f\in C^k(\R^d):\ \|f\|_{C^\alpha}\le M\}.\notag
\end{align}
These are classes of functions on $\R^d$; when $P$ is carried by a set
$\cX\subset\R^d$, only the restrictions to $\cX$ matter, and for $\alpha>d/2$ the
class $\{f|_\cX:f\in\Hball_\alpha(M)\}$ is the ball of radius $M$ of the restriction
space $H^\alpha(\cX)$ with its quotient norm. For a cube $Q_0$ we write
$C_c^\infty(Q_0)$ for the set of infinitely differentiable functions on $\R^d$
with compact support contained in the interior of $Q_0$. For $\alpha>d/2$ both
classes are $P$-Donsker when $P$ has bounded support: for H\"older balls by the
entropy bound of \cite[Theorem~2.7.1]{vdVW1996} for H\"older balls on a bounded
convex set with nonempty interior, applied on a cube that contains the support
of $P$, and for Sobolev balls, for
every $P$, by the central limit theorem in the separable Hilbert space
$H^\alpha$ applied to the bounded random elements $K_\alpha(\cdot,X_i)$, where
$K_\alpha$ is the reproducing kernel of $H^\alpha$ (Section~\ref{sec:rates}).

The lower bound needs the following local assumption on $P$, a Borel probability
measure on $\R^d$.

\begin{itemize}
\item[\textup{(D$_{\rm loc}$)}] There are a cube $Q_0=x_0+[0,s_0]^d$ with
  $0<s_0\le1$ and constants $0<p_0\le p_1<\infty$ such that
  $p_0\Leb(A)\le P(A)\le p_1\Leb(A)$ for every Borel set $A\subset Q_0$.
\end{itemize}

\subsection{Bumps}

Fix once and for all a function $\varphi\in C_c^\infty((0,1)^d)$ with
$\varphi\ge0$ and $\varphi\not\equiv0$; constants that depend on $\varphi$ are
regarded as depending on $d$ and $\alpha$ only. For integer Sobolev
orders, disjoint supports make the squared derivative norms add.
Fourier interpolation yields the same upper scaling at fractional orders;
it does not assert spatial orthogonality in fractional Sobolev norms.

\begin{lemma}[sums of bumps]\label{lem:bumps}
Let $0<w\le1$, let $z_1,\dots,z_N\in\R^d$ be such that the cubes $z_k+(0,w)^d$ are
pairwise disjoint, and let $\varphi_k(x)=\varphi((x-z_k)/w)$. Then for every
$S\subset\{1,\dots,N\}$ and every $\alpha>0$:
\begin{enumerate}
\item[\textup{(i)}]
  $\bigl\|\sum_{k\in S}\varphi_k\bigr\|_{H^\alpha}\le C_{\rm S}\,w^{d/2-\alpha}\,|S|^{1/2}$
  with $C_{\rm S}=\|\varphi\|_{H^{\lceil\alpha\rceil}}$;
\item[\textup{(ii)}]
  $\bigl\|\sum_{k\in S}\varphi_k\bigr\|_{C^\alpha}\le C_{\rm H}\,w^{-\alpha}$, where,
  with $\alpha=k_*+\gamma$, $k_*\in\N_0$ and $\gamma\in(0,1]$ as in
  \eqref{eq:holder-norm},
  \begin{align}
    C_{\rm H}=\max_{|\beta|\le k_*}\|\partial^\beta\varphi\|_\infty
    +\max_{|\beta|=k_*}\bigl(2\|\partial^\beta\varphi\|_\infty
    +\||\nabla\partial^\beta\varphi|\|_\infty\bigr).\notag
  \end{align}
\end{enumerate}
\end{lemma}

\begin{proof}
Let $f=\sum_{k\in S}\varphi_k$; it is a $C^\infty$ function, and for every
multi-index $\beta$ the functions $\partial^\beta\varphi_k$, $k\in S$, have pairwise
disjoint supports and
$\partial^\beta\varphi_k(x)=w^{-|\beta|}(\partial^\beta\varphi)((x-z_k)/w)$.

(i) Let first $\alpha=j$ be an integer. Expanding
$(1+|\xi|^2)^j=\sum_{|\beta|\le j}c_{j,\beta}\,\xi^{2\beta}$ with
$c_{j,\beta}=j!/((j-|\beta|)!\,\beta!)$ and using Plancherel's identity,
$\|g\|_{H^j}^2=\sum_{|\beta|\le j}c_{j,\beta}\|\partial^\beta g\|_2^2$ for every
$g\in H^j$. By the disjointness of the supports and $w\le1$,
\begin{align}
  \|f\|_{H^j}^2=\sum_{|\beta|\le j}c_{j,\beta}\sum_{k\in S}w^{d-2|\beta|}\|\partial^\beta\varphi\|_2^2
  \le|S|\,w^{d-2j}\,\|\varphi\|_{H^j}^2. \label{eq:bump-integer}
\end{align}
If $\alpha$ is not an integer let $j_0=\lfloor\alpha\rfloor$, $j_1=j_0+1$ and
$\theta=\alpha-j_0$. H\"older's inequality applied to \eqref{eq:sobolev-norm}
gives $\|f\|_{H^\alpha}\le\|f\|_{H^{j_0}}^{1-\theta}\|f\|_{H^{j_1}}^{\theta}$, and
by \eqref{eq:bump-integer} and $\|\varphi\|_{H^{j_0}}\le\|\varphi\|_{H^{j_1}}$,
\begin{align}
  \|f\|_{H^\alpha}^2\le|S|\,w^{(d-2j_0)(1-\theta)+(d-2j_1)\theta}\,\|\varphi\|_{H^{j_1}}^2
  =|S|\,w^{d-2\alpha}\,\|\varphi\|_{H^{j_1}}^2.\notag
\end{align}

(ii) For $|\beta|\le k_*$ we have
$\|\partial^\beta f\|_\infty=w^{-|\beta|}\|\partial^\beta\varphi\|_\infty\le w^{-\alpha}\|\partial^\beta\varphi\|_\infty$.
Let $|\beta|=k_*$ and $g=\partial^\beta f$. If $|x-y|\ge w$ then
$|g(x)-g(y)|\le2w^{-k_*}\|\partial^\beta\varphi\|_\infty\le2w^{-k_*-\gamma}\|\partial^\beta\varphi\|_\infty|x-y|^\gamma$.
If $|x-y|<w$, the mean value theorem and
$\||\nabla g|\|_\infty=w^{-k_*-1}\||\nabla\partial^\beta\varphi|\|_\infty$ give
$|g(x)-g(y)|\le w^{-k_*-1}\||\nabla\partial^\beta\varphi|\|_\infty|x-y|
\le w^{-k_*-\gamma}\||\nabla\partial^\beta\varphi|\|_\infty|x-y|^\gamma$.
\end{proof}

\subsection{The lower bound}

\begin{theorem}[lower bound for smoothness classes]\label{thm:lower}
Let $P$ satisfy \textup{(D$_{\rm loc}$)}, let $\alpha\ge d/2$ and $M>0$, and let
$\cF$ be a class of bounded measurable functions that contains
$\Hball_\alpha(M)\cap C_c^\infty(Q_0)$ or $\Cball_\alpha(M)\cap C_c^\infty(Q_0)$.
There are constants $c_1,c_2>0$ and $n_0$, depending only on
$d,\alpha,s_0,p_0,p_1$, such that for every $n\ge n_0$ and every $P$-bridge $G$
indexed by $\cF$ there is an event $\Omega_n$, measurable with respect to $G$,
with
\begin{align}
  \PP(\Omega_n)\ge1-3e^{-c_1n},\notag
\end{align}
on which
\begin{align}
  \bigl\|\sqrt n\,(\mu-P)-G\bigr\|_\cF\ \ge\ c_2\,M\,n^{-(\alpha/d-1/2)}
  \qquad\text{for every }\mu\in\Mplus. \label{eq:lower}
\end{align}
In particular, for every coupling of an i.i.d.\ sample from $P$ with a
$P$-bridge,
\begin{align}
  \PP\Bigl\{\|\nu_n-G\|_\cF\ge c_2\,M\,n^{-(\alpha/d-1/2)}\Bigr\}\ge1-3e^{-c_1n}.
  \label{eq:lower-coupling}
\end{align}
\end{theorem}

\begin{proof}
Put
\[
 A=\frac{p_0\|\varphi\|_2^2}{16p_1^2\|\varphi\|_1^2},
 \qquad n_0=\lceil\max\{1,A\,s_0^{-d}\}\rceil.
\]
For $n\ge n_0$ let $m=\lceil s_0(n/A)^{1/d}\rceil$, $w=s_0/m$ and $N=m^d$. Since
$s_0(n/A)^{1/d}\ge1$ we have $m\le2s_0(n/A)^{1/d}$, hence
\begin{align}
  2^{-d}A/n\le w^d\le A/n\le1\qquad\text{and}\qquad N=(s_0/w)^d\ge s_0^d\,n/A.
  \label{eq:w-range}
\end{align}
Let $z_k$, $k\le N$, be the points $x_0+w\,j$ with $j\in\{0,\dots,m-1\}^d$, and
$\varphi_k(x)=\varphi((x-z_k)/w)$. The $\varphi_k$ are nonnegative, belong to
$C_c^\infty(Q_0)$ and have disjoint supports contained in the cubes
$z_k+(0,w)^d\subset Q_0$. By \textup{(D$_{\rm loc}$)},
\begin{align}
  P\varphi_k\le p_1w^d\|\varphi\|_1,\qquad
  \sigma_k^2=P\varphi_k^2\ge p_0w^d\|\varphi\|_2^2, \label{eq:bump-moments}
\end{align}
so that
$4\sqrt n\,P\varphi_k/\sigma_k\le4\sqrt{nw^d}\,p_1\|\varphi\|_1/(\sqrt{p_0}\|\varphi\|_2)
=\sqrt{nw^d/A}\le1$. Thus condition \eqref{eq:witness-cond} holds for the
$\varphi_k$, and also for the functions $\psi_k=a\varphi_k$ with any constant
$a>0$, because both sides are multiplied by $a$; note that
$(P\psi_k^2)^{1/2}=a\,\sigma_k$. The functions $\varphi_k$ themselves need not
belong to $\cF$, so we apply Lemma~\ref{lem:witness} to suitable multiples.

\emph{Sobolev case.} Let $\psi_k=M\,C_{\rm S}^{-1}w^{\alpha-d/2}\varphi_k$ and, for
nonempty $S$, $f_S=|S|^{-1/2}\sum_{k\in S}\psi_k$. By Lemma~\ref{lem:bumps}(i),
the functions $\psi_k=f_{\{k\}}$ and $f_S$ belong to
$\Hball_\alpha(M)\cap C_c^\infty(Q_0)\subset\cF$. Lemma~\ref{lem:witness}, applied
to $\psi_1,\dots,\psi_N$ with $a^S_k=|S|^{-1/2}$, gives an event
$\Omega_n=\Omega_0$ on which $|\widehat S|\ge N/13$ and, for every $\mu\in\Mplus$,
by \eqref{eq:witness}, \eqref{eq:bump-moments} and \eqref{eq:w-range},
\begin{align}
  \|\sqrt n(\mu-P)-G\|_\cF
  &\ge\frac{M}{4C_{\rm S}}\,w^{\alpha-d/2}\,|\widehat S|^{1/2}\,\sqrt{p_0}\,w^{d/2}\|\varphi\|_2
  \ge\frac{M\sqrt{p_0}\,\|\varphi\|_2\,s_0^{d/2}}{4\sqrt{13}\,C_{\rm S}}\;w^{\alpha-d/2}\notag\\
  &\ge\frac{M\sqrt{p_0}\,\|\varphi\|_2\,s_0^{d/2}}{4\sqrt{13}\,C_{\rm S}}
  \Bigl(\frac{A}{2^dn}\Bigr)^{\alpha/d-1/2}.\notag
\end{align}

\emph{H\"older case.} Let $\psi_k=M\,C_{\rm H}^{-1}w^{\alpha}\varphi_k$ and
$f_S=\sum_{k\in S}\psi_k$; these functions belong to
$\Cball_\alpha(M)\cap C_c^\infty(Q_0)$ by Lemma~\ref{lem:bumps}(ii). In the same
way, with $a^S_k=1$, on $\Omega_0$ and for every $\mu\in\Mplus$,
\begin{align}
  \|\sqrt n(\mu-P)-G\|_\cF
  \ge\frac{M}{4C_{\rm H}}\,w^{\alpha}\,|\widehat S|\,\sqrt{p_0}\,w^{d/2}\|\varphi\|_2
  \ge\frac{M\sqrt{p_0}\,\|\varphi\|_2\,s_0^{d}}{52\,C_{\rm H}}
  \Bigl(\frac{A}{2^dn}\Bigr)^{\alpha/d-1/2}.\notag
\end{align}

In both cases \eqref{eq:witness-prob} and \eqref{eq:w-range} give
$\PP(\Omega_n^c)\le e^{-s_0^dn/(51A)}+2e^{-n/2}\le3e^{-c_1n}$ with
$c_1=\min\{s_0^d/(51A),\frac12\}$. Finally \eqref{eq:lower-coupling} follows
from \eqref{eq:lower} with $\mu=P_n$.
\end{proof}

\begin{remark}[what is used]\label{rem:lower-uses}
(a) The assumption on $P$ is local: nothing is assumed outside a small cube, and
the sample space may be all of $\R^d$. (b) For $\alpha=d/2$
the finite family of witnesses still gives the order-one bound \eqref{eq:lower}. No assertion of a bounded or Donsker bridge on the entire critical ball is needed. (c) The theorem
holds for every $\alpha\ge d/2$, but for $\alpha>d$ the bound
$n^{-(\alpha/d-1/2)}$ is below the elementary floor $n^{-1/2}$ of
Proposition~\ref{prop:floor}, which is a bound in mean square.
(d) The proof uses the class $\cF$ only through the scaling of the norm of
sums of disjoint bumps in Lemma~\ref{lem:bumps}. If, for some $p\in[1,\infty]$,
the functions $c\,w^{\alpha-d/p}|S|^{-1/p}\sum_{k\in S}\varphi_k$ belong to $\cF$ for
all $S$ and all small $w$, the same computation gives \eqref{eq:lower}; the cases
$p=2$ and $p=\infty$ are the two cases treated above.
\end{remark}

\subsection{The genuine-sample skewness floor}

A bounded test with nonzero third central moment gives an $n^{-1/2}$
RMS lower bound for every genuine-sample coupling. This elementary
sampling-law obstruction is relevant in every dimension: for $\alpha>d$,
Theorem~\ref{thm:three-layer-sobolev} shows that the two pathwise optima
are $o(n^{-1/2})$. The argument below uses the i.i.d. marginal and
proves an RMS/$W_2$ bound; it does not constrain the relaxed measures
or prove a $W_1$ lower bound.

\begin{proposition}[floor]\label{prop:floor}
Let $f_0$ be a bounded measurable function with
$\kappa_3=P(f_0-Pf_0)^3\ne0$, $\sigma^2=P(f_0-Pf_0)^2$ and
$b=\|f_0-Pf_0\|_\infty$. For every coupling of an i.i.d.\ sample with a centred
normal variable $Y$ of variance $\sigma^2$,
\begin{align}
  \bigl(\E|\nu_n(f_0)-Y|^2\bigr)^{1/2}\ \ge\
  \frac{2\,|\kappa_3|}{3\bigl(\sqrt{3\sigma^4+b^2\sigma^2}+\sqrt3\,\sigma^2\bigr)}\;n^{-1/2}.\notag
\end{align}
In particular $\E\|\nu_n-G\|_\cF^2\ge c\,n^{-1}$ for every class $\cF$ containing
such a function. Under \textup{(D$_{\rm loc}$)} each of the balls
$\Hball_\alpha(M)$, $\Bball_\alpha(M)$ (defined in Section~\ref{ssec:besov}) and
$\Cball_\alpha(M)$, $\alpha>0$, contains such a function in $C_c^\infty(Q_0)$.
\end{proposition}

\begin{proof}
Let $X=\nu_n(f_0)$. Then $\E X^3=\kappa_3n^{-1/2}$, $\E Y^3=0$,
$\E Y^4=3\sigma^4$ and
$\E X^4=3\sigma^4(1-n^{-1})+n^{-1}P(f_0-Pf_0)^4\le3\sigma^4+b^2\sigma^2$. Since
$|X^3-Y^3|=|X-Y|\,|X^2+XY+Y^2|\le\frac32|X-Y|(X^2+Y^2)$, the Cauchy--Schwarz and
Minkowski inequalities give
$|\kappa_3|n^{-1/2}\le\frac32\|X-Y\|_{2}\,(\|X\|_{4}^2+\|Y\|_{4}^2)$, where
$\|\cdot\|_p$ denotes the norm of $L^p(\PP)$.

For the last statement write $\|\varphi\|_q$ for the norms of $L^q(\R^d)$, let
\begin{align}
  w^d=\min\Bigl\{s_0^d,\ \frac{p_0\|\varphi\|_3^3}{6p_1^2\|\varphi\|_2^2\|\varphi\|_1}\Bigr\},\notag
\end{align}
choose $z$ with $z+(0,w)^d\subset Q_0$, and let $f(x)=\varphi((x-z)/w)$ with the
bump $\varphi$ fixed above. Then $f\in C_c^\infty(Q_0)$, and
\textup{(D$_{\rm loc}$)} gives $Pf^3\ge p_0w^d\|\varphi\|_3^3$,
$Pf^2\le p_1w^d\|\varphi\|_2^2$ and $Pf\le p_1w^d\|\varphi\|_1$, hence
\begin{align}
  P(f-Pf)^3&=Pf^3-3\,Pf^2\,Pf+2\,(Pf)^3
  \notag\\
  &\ge p_0w^d\|\varphi\|_3^3-3p_1^2w^{2d}\|\varphi\|_2^2\|\varphi\|_1
  \ge\tfrac12\,p_0w^d\|\varphi\|_3^3.\notag
\end{align}
Moreover $P(f-Pf)^2\le p_1w^d\|\varphi\|_2^2$, and $\|f-Pf\|_\infty\le\|\varphi\|_\infty$
because $0\le f\le\|\varphi\|_\infty$. By Lemma~\ref{lem:bumps} with $|S|=1$, the
function $f_0=af$ lies in $\Hball_\alpha(M)$ for $a=Mw^{\alpha-d/2}/C_{\rm S}$ and
in $\Cball_\alpha(M)$ for $a=Mw^{\alpha}/C_{\rm H}$, and by
Lemma~\ref{lem:embed}(b) it lies in $\Bball_\alpha(M)\supset\Hball_\alpha(2^{-\alpha}M)$ for
$a=2^{-\alpha}Mw^{\alpha-d/2}/C_{\rm S}$. Since $\kappa_3$, $\sigma^2$ and $b$ are
multiplied by $a^3$, $a^2$ and $a$ when $f$ is replaced by $af$, the bound of the
proposition is then at least $c\,M\,n^{-1/2}$, with $c>0$ depending only on
$d,\alpha,s_0,p_0,p_1$.
\end{proof}
\section{Dyadic Hungarian coupling: an RKHS identity and relative tails}\label{sec:coupling}

To test when the layer~\textup{(I)} positivity lower bound of
Section~\ref{sec:lower} is already matched by a genuine layer~\textup{(III)}
i.i.d.\ sample, we now turn to the classical equal-mass dyadic (Hungarian)
construction. Its formulation on an abstract standard Borel space is
self-contained and follows Koltchinskii
\cite{Koltchinskii1994}. After verifying that
the construction recovers the exact joint law $P^{\otimes n}$ and that its
node-splitting errors are orthogonal across the dyadic tree (a martingale
property used in earlier work; see Remark~\ref{rem:martingale}), we establish
an exact identity for the mean square coupling error over the unit ball of an
arbitrary reproducing kernel Hilbert space, together with all-moment bounds
and relative exponential tails.

\subsection{The construction}\label{ssec:construction}

Let $(\cX,\cA)$ be a standard Borel space and $P$ a probability measure on it.

\begin{definition}\label{def:scheme}
A \emph{dyadic scheme of depth $L$} for $P$ is a sequence of partitions
$\cA_0,\cA_1,\dots,\cA_L$ of $\cX$ into measurable sets, with $\cA_0=\{\cX\}$,
such that for $\ell<L$ every $Q\in\cA_\ell$ is the disjoint union of two sets
$Q',Q''\in\cA_{\ell+1}$ with $P(Q')=P(Q'')=\frac12P(Q)$.
\end{definition}

Thus $\cA_\ell$ has $2^\ell$ elements, each of mass $2^{-\ell}$. Such schemes exist
for every $L$ if $P$ has no atoms. For $Q\in\cA_\ell$, $\ell<L$, let
\begin{align}
  h_Q=\one_{Q'}-\one_{Q''},\notag
\end{align}
write $\cT=\bigcup_{\ell<L}\cA_\ell$ for the set of internal nodes, and
$P_Q=P(\,\cdot\,|\,Q)$. The functions $1$ and $h_Q$, $Q\in\cT$, are orthogonal in
$L^2(P)$, and $\|h_Q\|_{L^2(P)}^2=P(Q)$. For a function $f\in L^1(P)$ let
\begin{align}
  \Pi_Lf=\sum_{Q\in\cA_L}P_Q(f)\,\one_Q
  =Pf+\sum_{Q\in\cT}\frac{P(fh_Q)}{P(Q)}\,h_Q. \label{eq:haar}
\end{align}
The second equality holds pointwise: by induction on $\ell$, using
$P_Q(f)=\frac12(P_{Q'}f+P_{Q''}f)$ and
$P(fh_Q)=\frac12P(Q)(P_{Q'}f-P_{Q''}f)$.

\medskip
\noindent\textbf{Probability space.} Let $(\Omega,\mathcal E,\PP)$ carry the
following independent objects:
\begin{itemize}
\item an isonormal process $W_P$ on $L^2(P)$, that is, a centred Gaussian family
  $(W_P(f))_{f\in L^2(P)}$ with $\E W_P(f)W_P(g)=P(fg)$;
\item for every $Q\in\cA_L$ a sequence $(Y_{Q,j})_{j\ge1}$ of independent random
  elements of $Q$ with law $P_Q$, the sequences for different $Q$ being
  independent of each other;
\item a uniformly distributed random permutation $\pi$ of $\{1,\dots,n\}$.
\end{itemize}

\noindent\textbf{The bridge.} $G(f)=W_P(f)-Pf\,W_P(1)$, $f\in L^2(P)$. This is a
$P$-bridge indexed by $L^2(P)$, and the variables
\begin{align}
  Z_Q=P(Q)^{-1/2}\,W_P(h_Q)=P(Q)^{-1/2}\,G(h_Q),\qquad Q\in\cT,\notag
\end{align}
are independent standard normal.

\medskip
\noindent\textbf{The counts.} For an integer $m\ge0$ let $q_m$ be the quantile
function of the binomial distribution with parameters $m$ and $\frac12$,
$q_m(u)=\min\{k:\ \PP\{\mathrm{Bin}(m,\frac12)\le k\}\ge u\}$, $0<u<1$. Put
$N_\cX=n$ and, recursively for $Q\in\cA_\ell$, $\ell=0,\dots,L-1$,
\begin{align}
  N_{Q'}=q_{N_Q}\bigl(\Phi(Z_Q)\bigr),\qquad N_{Q''}=N_Q-N_{Q'}. \label{eq:counts}
\end{align}

\noindent\textbf{The sample.} List the points $Y_{Q,j}$, $j\le N_Q$, $Q\in\cA_L$,
in a fixed order as $\tilde x_1,\dots,\tilde x_n$, and put $X_i=\tilde x_{\pi(i)}$.
Let $P_n$ and $\nu_n$ be the empirical measure and the empirical process of
$X_1,\dots,X_n$, so that $nP_n(Q)=N_Q$ for all $Q\in\bigcup_{\ell\le L}\cA_\ell$.

\medskip
The \emph{node errors} are
\begin{align}
  \eps_Q=\sqrt n\,\bigl(\nu_n(h_Q)-G(h_Q)\bigr)
  =\bigl(2N_{Q'}-N_Q\bigr)-\sqrt{nP(Q)}\;Z_Q,\qquad Q\in\cT. \label{eq:node-error}
\end{align}

The only analytic input is Tusn\'ady's lemma, in the following form.

\begin{lemma}[Tusn\'ady]\label{lem:tusnady}
Let $m\ge0$ be an integer and $Z$ standard normal. Then $q_m(\Phi(Z))$ has the
binomial distribution with parameters $m$ and $\frac12$, and
\begin{align}
  \bigl|2q_m(\Phi(Z))-m-\sqrt m\,Z\bigr|\le2+\tfrac14Z^2. \label{eq:tusnady}
\end{align}
\end{lemma}

\begin{proof}
The first statement holds because $\Phi(Z)$ is uniform on $(0,1)$. For $m\ge1$
the inequality $|q_m(\Phi(Z))-\frac m2-\frac{\sqrt m}2Z|\le1+\frac18Z^2$ is
Tusn\'ady's lemma, \TUSNADYCITE. For $m=0$ the left-hand side of
\eqref{eq:tusnady} vanishes.
\end{proof}

\begin{proposition}[properties of the construction]\label{prop:construction}
\begin{enumerate}
\item[\textup{(a)}] $X_1,\dots,X_n$ are independent with law $P$.
\item[\textup{(b)}] For all $Q\ne R$ in $\cT$,
  \begin{align}
    \E\,\eps_Q=0,\qquad\E\,\eps_Q\eps_R=0,\qquad\E\,\eps_Q^2\le13. \label{eq:orth}
  \end{align}
  More precisely, if $\mathcal G_R$ denotes the $\sigma$-field generated by
  $(Z_S)_{S\in\cT,\,S\ne R}$, $(Y_{Q,j})$ and $\pi$, then
  $\E[\eps_R\,|\,\mathcal G_R]=0$.
\item[\textup{(c)}] The process $\bigl(G(f-\Pi_Lf)\bigr)_{f\in L^2(P)}$ is independent of
  $\bigl((Z_Q)_{Q\in\cT},(Y_{Q,j}),\pi\bigr)$, hence of the sample and of the node
  errors. Conditionally on $\bigl((Z_Q)_{Q\in\cT},\pi\bigr)$, the variables
  $X_1,\dots,X_n$ are independent and $X_i$ has law $P_{Q}$, where $Q$ is the
  element of $\cA_L$ containing $X_i$ (which is determined by
  $((Z_Q),\pi)$).
\end{enumerate}
\end{proposition}

\begin{proof}
(a) By induction on $\ell$, the vector $(N_Q)_{Q\in\cA_\ell}$ is multinomial with
parameters $n$ and $(2^{-\ell},\dots,2^{-\ell})$: it is a function of
$(Z_R)_{R\in\cA_k,k<\ell}$, the variables $(Z_Q)_{Q\in\cA_\ell}$ are independent of
these, and by Lemma~\ref{lem:tusnady} and \eqref{eq:counts} each count $N_Q$ is
split binomially with parameter $\frac12$, independently over $Q\in\cA_\ell$.
Let $c(i)\in\cA_L$ be the cell containing $X_i$. Given the counts, the assignment
$(c(1),\dots,c(n))$ is uniformly distributed over the $n!/\prod_QN_Q!$
assignments with these counts, because $\pi$ is uniform and independent of the
counts. Hence every assignment has probability
$\bigl(n!\,2^{-Ln}/\prod_QN_Q!\bigr)\cdot\bigl(\prod_QN_Q!/n!\bigr)=2^{-Ln}$: the
$c(i)$ are independent and uniform on $\cA_L$. Given $(Z_Q)$ and $\pi$, the
points $X_i$ are distinct members of the independent family $(Y_{Q,j})$, with
$X_i$ taken from the sequence of the cell $c(i)$; this is the second statement of
(c). Therefore $X_1,\dots,X_n$ are independent with law
$\sum_{Q\in\cA_L}2^{-L}P_Q=P$.

(b) Fix $R\in\cT$. The count $N_R$ is a function of $(Z_S)$ for the strict
ancestors $S$ of $R$, hence is $\mathcal G_R$-measurable, while $Z_R$ is
independent of $\mathcal G_R$. By \eqref{eq:counts}, \eqref{eq:node-error} and
Lemma~\ref{lem:tusnady},
\begin{align}
  \E[\eps_R\,|\,\mathcal G_R]=\Bigl(\E\bigl[2q_m(\Phi(Z))-m\bigr]
  -\sqrt{nP(R)}\,\E Z\Bigr)\Big|_{m=N_R}=0,\notag
\end{align}
because a binomial variable with parameters $m$ and $\frac12$ has mean $m/2$. Let
$Q\ne R$. Exchanging the roles of $Q$ and $R$ if necessary, we may assume that
$R$ is not an ancestor of $Q$. Then $\eps_Q$, a function of $Z_Q$ and of $(Z_S)$
for the ancestors $S$ of $Q$, is $\mathcal G_R$-measurable, and
$\E\eps_Q\eps_R=\E\bigl[\eps_Q\,\E[\eps_R|\mathcal G_R]\bigr]=0$ once we know that
the node errors are square integrable. For the second moment write
\begin{align}
  \eps_Q=\bigl(2N_{Q'}-N_Q-\sqrt{N_Q}\,Z_Q\bigr)
  +\bigl(\sqrt{N_Q}-\sqrt{nP(Q)}\bigr)Z_Q.\notag
\end{align}
Since $Z_Q$ is independent of $N_Q$, \eqref{eq:tusnady} bounds the second moment
of the first term by $\E(2+\frac14Z^2)^2=4+1+\frac3{16}$. For the second term,
$N_Q$ is binomial with parameters $n$ and $p=P(Q)$, and
\begin{align}
  \E\bigl(\sqrt{N_Q}-\sqrt{np}\bigr)^2
  =\E\,\frac{(N_Q-np)^2}{(\sqrt{N_Q}+\sqrt{np})^2}\le\frac{np(1-p)}{np}\le1.\notag
\end{align}
Hence $\E\eps_Q^2\le2(5+\frac3{16})+2<13$.

(c) For $f\in L^2(P)$ the function $f-\Pi_Lf$ is orthogonal in $L^2(P)$ to $1$
and to all $h_Q$, $Q\in\cT$, and $P(f-\Pi_Lf)=0$, so
$G(f-\Pi_Lf)=W_P(f-\Pi_Lf)$ is uncorrelated with every $Z_Q$. As the family is
jointly Gaussian, the process $(G(f-\Pi_Lf))_f$ is independent of $(Z_Q)_{Q\in\cT}$;
it is independent of $(Y_{Q,j})$ and $\pi$ by construction.
\end{proof}

\begin{remark}[martingale structure and earlier work]\label{rem:martingale}
Order $\cT$ so that every node comes after its ancestors. By (b) the node errors
form a martingale difference sequence with respect to the filtration generated
by the $Z_Q$ in this order. The reason is that the quantile transformation
preserves the mean of the binomial distribution exactly: the coupling error of
a node has no bias whatever the (random) number of points in it. This structure
is not new. Rio's Theorem~2.1 in \cite{Rio1994} concerns the uniform distribution
on $(0,1]$ with dyadic intervals and a single function $g$ that is constant on
the cells of $\cA_L$; it bounds the tail of $\nu_n(g)-G(g)$ by a sub-Gaussian
term whose variance proxy is the sum of the squares of the Haar coefficients of
$g$, plus a sub-exponential term. Its proof expands $\nu_n(g)-G(g)$ over the
nodes as in \eqref{eq:haar} and \eqref{eq:node-error}, splits the node errors
into a Tusn\'ady term and a term $(\sqrt{N_Q}-\sqrt{nP(Q)})Z_Q$ as in the proof of
(b) above, and uses that given the coarser scales the Tusn\'ady terms of a
generation are independent and symmetric. Koltchinskii
\cite{Koltchinskii1994} developed the construction for probability spaces
admitting a generating binary expansion into equal-mass cells. His
single-function exponential inequality, stated in terms of a Haar
approximation functional, is restated in
\cite[Proposition~4.2 and Remark~4.3]{LRM2022}, with the general form
attributed there to \cite[Theorem~3.5]{Koltchinskii1994}. A union bound then
gives a corresponding statement for finite classes. In the
bivariate Hungarian construction, martingales in the error terms were
identified and used by Castelle \cite{Castelle2009}. For a single function that
is constant on the cells of $\cA_L$, the orthogonality of the node errors, and
with it a formula for the mean square error, follows in a few lines from the
conditional centring used in these proofs. What we add is that over the unit
ball of a Hilbert space of functions, where the supremum is a Hilbert norm, the
structure gives an \emph{identity} for the mean square of the supremum itself,
with no remainder term and no logarithmic factor, including the error inside
the cells of $\cA_L$ (Theorem~\ref{thm:identity}), and the consequences of this
identity for smoothness classes, where bounding the node errors one at a time
loses a polynomial factor when $d\ge2$ (Remark~\ref{rem:cs}).
\end{remark}

\subsection{An identity for kernel classes}\label{ssec:identity}

Let $\cH$ be a separable reproducing kernel Hilbert space of real functions on
$\cX$ with a kernel $K$ that is jointly measurable on $\cX\times\cX$ and such that
\begin{align}
  \int K(x,x)\,dP(x)<\infty. \label{eq:trace}
\end{align}
Write $K_x=K(\cdot,x)$. The elements of $\cH$ are measurable functions, and
$\cH\subset L^2(P)$ with
\begin{align}
  \|f\|_{L^2(P)}^2=\int\langle f,K_x\rangle^2\,dP\le\|f\|_\cH^2\int K(x,x)\,dP.\notag
\end{align}
Let $\sigma$ be a finite signed measure with
$\int K(x,x)^{1/2}\,d|\sigma|(x)<\infty$. Its \emph{mean embedding}
$\fm_\sigma=\int K_x\,d\sigma(x)$ is well defined as a Bochner integral in $\cH$
and satisfies $\langle f,\fm_\sigma\rangle_\cH=\sigma(f)$ for $f\in\cH$, so that
\begin{align}
  \|\sigma\|_{\cH^*}:=\sup_{\|f\|_\cH\le1}|\sigma(f)|=\|\fm_\sigma\|_\cH
  =\Bigl(\iint K(x,y)\,d\sigma(x)\,d\sigma(y)\Bigr)^{1/2}. \label{eq:mmd}
\end{align}
For $\sigma=\mu-\mu'$ with probability measures $\mu,\mu'$ this is the maximum
mean discrepancy \cite{Gretton2012}.

A $P$-bridge on $L^2(P)$ defines a random element of $\cH$. Let $(e_j)$ be an
orthonormal basis of $\cH$. By \eqref{eq:trace},
$\sum_j\E G(e_j)^2\le\sum_jPe_j^2=\int K(x,x)\,dP<\infty$, so
$\bG=\sum_jG(e_j)e_j$ converges in $\cH$ almost surely and in $L^2(\PP;\cH)$, and
$\langle\bG,f\rangle_\cH=G(f)$ almost surely for each $f\in\cH$. We put
\begin{align}
  \|\nu_n-G\|_{\cH^*}=\bigl\|\sqrt n\,(\fm_{P_n}-\fm_P)-\bG\bigr\|_\cH
  =\sup_{\|f\|_\cH\le1}\bigl|\nu_n(f)-\langle\bG,f\rangle\bigr|.\notag
\end{align}

For a dyadic scheme define
\begin{align}
  \kappa(Q)&=\|\fm_{h_QP}\|_\cH^2=\iint h_Q(x)h_Q(y)K(x,y)\,dP(x)\,dP(y),\qquad Q\in\cT,
  \label{eq:kappa}\\
  \tau_L&=\sum_{Q\in\cA_L}\int_Q\bigl\|K_x-\fm_{P_Q}\bigr\|_\cH^2\,dP(x)
  \notag\\
  &=\sum_{Q\in\cA_L}\Bigl(\int_QK(x,x)\,dP-\frac1{P(Q)}\iint_{Q\times Q}K\,dP\,dP\Bigr).
  \label{eq:tau}
\end{align}
Here $h_QP$ denotes the signed measure with density $h_Q$ with respect to $P$.
The identity below follows by separating the error into internal count
errors, empirical within-leaf variation, and an independent Gaussian
within-leaf residual. The empirical variation is centred conditionally
on all internal split normals and the label permutation, a sigma-field
that determines the internal error. Counts alone do not determine that
error. The two within-leaf terms each contribute $\tau_L$.

\begin{theorem}[coupling identity]\label{thm:identity}
Let $\cH$ be a separable reproducing kernel Hilbert space with a measurable kernel
satisfying \eqref{eq:trace}, and let $(\cA_\ell)_{\ell\le L}$ be a dyadic scheme
for $P$. For the coupling of Section~\ref{ssec:construction},
\begin{align}
  \E\,\|\nu_n-G\|_{\cH^*}^2
  =\frac1n\sum_{Q\in\cT}\E\bigl[\eps_Q^2\bigr]\,\frac{\kappa(Q)}{P(Q)^2}+2\,\tau_L
  \ \le\ \frac{13}{n}\sum_{\ell=0}^{L-1}4^{\ell}\sum_{Q\in\cA_\ell}\kappa(Q)+2\,\tau_L.
  \label{eq:identity}
\end{align}
\end{theorem}

\begin{proof}
Let $\bD=\sqrt n\,(\fm_{P_n}-\fm_P)-\bG$, and define the random elements of $\cH$
\begin{align}
  \bD_1&=\frac1{\sqrt n}\sum_{Q\in\cT}\eps_Q\,\frac{\fm_{h_QP}}{P(Q)},\qquad
  \bD_2=\frac1{\sqrt n}\sum_{i=1}^n\xi_i,\quad\xi_i=K_{X_i}-\fm_{P_{c(i)}},\notag\\
  \bD_3&=\bG-\sum_{Q\in\cA_L}G(\one_Q)\,\fm_{P_Q},\notag
\end{align}
where $c(i)\in\cA_L$ is the cell containing $X_i$. We claim that
$\bD=\bD_1+\bD_2-\bD_3$ almost surely. Let $f\in\cH$. By \eqref{eq:haar},
$\nu_n(1)=G(1)=0$ and \eqref{eq:node-error},
\begin{align}
  \nu_n(\Pi_Lf)-G(\Pi_Lf)=\frac1{\sqrt n}\sum_{Q\in\cT}\frac{P(fh_Q)}{P(Q)}\,\eps_Q
  =\langle\bD_1,f\rangle\qquad\text{a.s.},\notag
\end{align}
because $P(fh_Q)=\langle f,\fm_{h_QP}\rangle$. Next, $P(f-\Pi_Lf)=0$ and
$(f-\Pi_Lf)(x)=\langle f,K_x-\fm_{P_Q}\rangle$ for $x\in Q\in\cA_L$, hence
$\nu_n(f-\Pi_Lf)=\langle\bD_2,f\rangle$. Finally
$G(\Pi_Lf)=\sum_{Q\in\cA_L}P_Q(f)G(\one_Q)$ a.s., so
$G(f-\Pi_Lf)=\langle\bD_3,f\rangle$ a.s. Adding up,
$\langle\bD,f\rangle=\nu_n(f)-G(f)=\langle\bD_1+\bD_2-\bD_3,f\rangle$ a.s.\ for each
$f$ in a countable dense subset of $\cH$, which proves the claim.

We compute the second moments. By \eqref{eq:orth} and \eqref{eq:kappa},
\begin{align}
  \E\|\bD_1\|^2=\frac1n\sum_{Q,R\in\cT}\E[\eps_Q\eps_R]\,
  \frac{\langle\fm_{h_QP},\fm_{h_RP}\rangle}{P(Q)P(R)}
  =\frac1n\sum_{Q\in\cT}\E[\eps_Q^2]\,\frac{\kappa(Q)}{P(Q)^2}.\notag
\end{align}
The $\xi_i$ are independent, identically distributed and centred in $\cH$, since
$\E K_{X_1}=\fm_P=\sum_{Q\in\cA_L}P(Q)\fm_{P_Q}$; hence
$\E\|\bD_2\|^2=\E\|\xi_1\|^2=\tau_L$. With an orthonormal basis $(e_j)$ of $\cH$,
\begin{align}
  \E\|\bD_3\|^2&=\sum_j\E\,G(e_j-\Pi_Le_j)^2=\sum_jP\bigl[(e_j-\Pi_Le_j)^2\bigr]
  \notag\\
  &=\int\sum_j\bigl\langle e_j,K_x-\fm_{P_{Q(x)}}\bigr\rangle^2dP(x)=\tau_L,\notag
\end{align}
where $Q(x)$ is the element of $\cA_L$ containing $x$.

It remains to show that the three terms are orthogonal in $L^2(\PP;\cH)$. We
have $\bD_3=\sum_jG(e_j-\Pi_Le_j)\,e_j$ almost surely, because
$\fm_{P_Q}=\sum_jP_Q(e_j)e_j$; so $\bD_3$ is a centred measurable function of the process
$(G(f-\Pi_Lf))_f$, while $\bD_1$ and $\bD_2$ are functions of $(Z_Q)$, $(Y_{Q,j})$
and $\pi$. By Proposition~\ref{prop:construction}(c), therefore,
$\E\langle\bD_3,\bD_1\rangle=0$ and $\E\langle\bD_3,\bD_2\rangle=0$. Let
$\mathcal G$ be the $\sigma$-field generated by $(Z_Q)_{Q\in\cT}$ and $\pi$. Then
$\bD_1$ is $\mathcal G$-measurable, and by
Proposition~\ref{prop:construction}(c),
$\E[\xi_i|\mathcal G]=\int K_x\,dP_{c(i)}(x)-\fm_{P_{c(i)}}=0$. Hence
$\E\langle\bD_1,\bD_2\rangle=0$, and
\begin{align}
  \E\|\bD\|^2=\E\|\bD_1\|^2+\E\|\bD_2\|^2+\E\|\bD_3\|^2,\notag
\end{align}
which is the identity in \eqref{eq:identity}. The inequality follows from $\E\eps_Q^2\le13$ and
$P(Q)=2^{-\ell}$ for $Q\in\cA_\ell$.
\end{proof}

The quantities in \eqref{eq:identity} are controlled by the oscillation of the
feature map $x\mapsto K_x$ over the cells. Let
\begin{align}
  d_K(x,y)=\|K_x-K_y\|_\cH=\bigl(K(x,x)-2K(x,y)+K(y,y)\bigr)^{1/2}\notag
\end{align}
be the kernel metric and
$\omega_\ell=\max_{Q\in\cA_\ell}\sup_{x,y\in Q}d_K(x,y)$ the largest $d_K$-diameter
of a cell of generation $\ell$.

\begin{corollary}[kernel-metric form]\label{cor:kernel-metric}
In the setting of Theorem~\ref{thm:identity},
\begin{align}
  \E\,\|\nu_n-G\|_{\cH^*}^2\ \le\ \frac{13}{4n}\sum_{\ell=0}^{L-1}2^{\ell}\,\omega_\ell^2
  +\omega_L^2. \label{eq:kernel-metric}
\end{align}
\end{corollary}

\begin{proof}
Let $Q\in\cA_\ell$, $\ell<L$. Since $P(Q')=P(Q'')=\frac12P(Q)$,
\begin{align}
  \fm_{h_QP}=\int_{Q'}K_x\,dP(x)-\int_{Q''}K_y\,dP(y)
  =\frac2{P(Q)}\int_{Q'}\int_{Q''}(K_x-K_y)\,dP(y)\,dP(x),\notag
\end{align}
so $\kappa(Q)^{1/2}\le\frac2{P(Q)}\cdot\frac{P(Q)^2}{4}\,\omega_\ell=\frac12P(Q)\omega_\ell$
and $4^\ell\sum_{Q\in\cA_\ell}\kappa(Q)\le\frac14\,2^\ell\omega_\ell^2$. For
$Q\in\cA_L$, since $\fm_{P_Q}$ is the mean of $K_x$ under $P_Q$,
$\int\|K_x-\fm_{P_Q}\|^2dP_Q(x)=\frac12\iint\|K_x-K_y\|^2dP_Q(x)\,dP_Q(y)\le\frac12\omega_L^2$,
hence $\tau_L\le\frac12\omega_L^2$.
\end{proof}

\begin{remark}[geometric meaning]\label{rem:geometric}
Suppose that $\cX$ carries a metric $\rho$, that the feature map is H\"older,
$d_K(x,y)\le A\,\rho(x,y)^{\beta}$ with $0<\beta\le1$, and that $P$ admits dyadic
schemes whose cells satisfy $\diam_\rho(Q)\le C_0P(Q)^{1/d}$ for some $d>0$. By
Lemma~\ref{lem:scheme} below this is the case for a density bounded above and
below on a cube; it is an assumption on the pair $(\cX,P)$ that can fail, for
instance when $\cX$ is disconnected. Taking $2^L\in[n,2n)$, $n\ge2$, in
\eqref{eq:kernel-metric} gives
\begin{align}
  \E\,\|\nu_n-G\|_{\cH^*}^2\le C\begin{cases}
    n^{-2\beta/d},&\beta<d/2,\\ n^{-1}\log n,&\beta=d/2,\\ n^{-1},&\beta>d/2,
  \end{cases}\notag
\end{align}
with $C$ depending on $A,C_0,\beta,d$ only. No regularity of $P$ beyond the
existence of the scheme is needed. Section~\ref{sec:rates} shows that for
Sobolev kernels on a cube the first line is sharp.
\end{remark}

\begin{remark}[the role of orthogonality]\label{rem:cs}
Without \eqref{eq:orth} one would bound the contribution of generation $\ell$
to $\nu_n(f)-G(f)$ by the Cauchy--Schwarz inequality,
\begin{align}
  \Bigl|\frac1{\sqrt n}\sum_{Q\in\cA_\ell}\frac{P(fh_Q)}{P(Q)}\eps_Q\Bigr|
  \le\frac{2^{\ell/2}}{\sqrt n}\,\|\Pi_{\ell+1}f-\Pi_\ell f\|_{L^2(P)}
  \Bigl(\sum_{Q\in\cA_\ell}\eps_Q^2\Bigr)^{1/2},\notag
\end{align}
whose mean is bounded above by a constant times
$2^{\ell}n^{-1/2}\|\Pi_{\ell+1}f-\Pi_\ell f\|_{L^2(P)}$. For a
smooth function on a cube in $\R^d$, a density bounded above and below
and the scheme of Lemma~\ref{lem:scheme} below, the Haar increments
$\|\Pi_{\ell+1}f-\Pi_\ell f\|_{L^2(P)}$ are
at most $c_*2^{-\ell/d}$ times the Lipschitz constant of $f$, and this
order cannot be improved in general, whatever the smoothness of $f$: for the
uniform distribution and $f(x)=x_1+\dots+x_d$ they are equal to
$\frac14\,2^{-\lfloor\ell/d\rfloor}$ at every generation. For this $f$, in dimension $d\ge2$, the sum
over $\ell\le\log_2n$ is of order
$n^{1/2-1/d}$: the bound does not even tend to zero when $d\ge2$. The identity
\eqref{eq:identity} replaces the sum over $Q$ of $|P(fh_Q)|$ by the dual quantity
$\kappa(Q)$, in which the cancellation between the two halves of a cell is
measured in the norm of $\cH^*$ rather than pointwise. In the notation of
Corollary~\ref{cor:kernel-metric}, generation $\ell$ then contributes
$n^{-1/2}2^{\ell/2}\omega_\ell$ to the root mean square error instead of
$n^{-1/2}2^{\ell}\omega_\ell$, a gain of $2^{-\ell/2}$ per generation.
\end{remark}

\subsection{All moments and relative exponential tails}\label{ssec:moments}

The orthogonality in \eqref{eq:identity} comes from a martingale structure.
Ordering internal nodes after their ancestors, then revealing the sample
positions and finally the Gaussian residual, gives Hilbert-valued
martingale differences. This first yields the following explicit bound.

\begin{theorem}[moments of all orders]\label{thm:moments}
In the setting of Theorem~\ref{thm:identity}, for every $p\ge2$,
\begin{align}
  \bigl(\E\,\|\nu_n-G\|_{\cH^*}^p\bigr)^{2/p}
  \le(p-1)\Bigl(\frac{\beta_p^2}n\sum_{Q\in\cT}\frac{\kappa(Q)}{P(Q)^2}
  +\omega_L^2+p\,\tau_L\Bigr), \label{eq:moments}
\end{align}
with $\beta_p=2+p/2+\sqrt2\,p$ and $\omega_L$ as in
Corollary~\ref{cor:kernel-metric}. Consequently,
\begin{align}
  \bigl(\E\,\|\nu_n-G\|_{\cH^*}^p\bigr)^{1/p}\le(p+1)^{3/2}R_L,\qquad
  R_L=\Bigl(\frac1n\sum_{\ell=0}^{L-1}2^\ell\omega_\ell^2+\omega_L^2\Bigr)^{1/2},
  \label{eq:moments-metric}
\end{align}
and $\PP\{\|\nu_n-G\|_{\cH^*}>t\,R_L\}\le e^{3/2}\exp\bigl(-\frac3{2e}\,t^{2/3}\bigr)$
for $t\ge(3e)^{3/2}$.
\end{theorem}

The proof is in Appendix~\ref{app:moments}. To improve the growth in $p$,
split the node error into a centred quantile error and a conditionally
Gaussian error with a predictable random scale. A hyperbolic-cosine
supermartingale controls these terms without taking a maximum over all
nodes. The resulting estimate is stronger in its tail dependence.

\begin{theorem}[exponential tails]\label{thm:exp-tails}
In the setting of Theorem~\ref{thm:identity}, with $R_L$ as in
\eqref{eq:moments-metric} and $R_L<\infty$,
\begin{align}
  \PP\bigl\{\|\nu_n-G\|_{\cH^*}>t\,R_L\bigr\}\le14\,e^{-t/4}\qquad\text{for all }t\ge0.
  \label{eq:exp-tails}
\end{align}
Consequently
$(\E\,\|\nu_n-G\|_{\cH^*}^p)^{1/p}\le4\cdot14^{1/p}\,\Gamma(p+1)^{1/p}R_L\le15\,p\,R_L$
for every $p\ge2$.
\end{theorem}

The complete proof, with explicit constants, appears in
Appendix~\ref{app:moments}; the scale $R_L$ is finite whenever the kernel
diameters $\omega_\ell$ ($\ell\le L$) are finite. We emphasize that
\eqref{eq:exp-tails} is a \emph{relative-multiplier} tail in $t$ at scale
$R_L$: at a fixed multiplier $t$, its right-hand side does not decay
exponentially in $n$ (contrast the fixed-multiple relaxed tail of
Proposition~\ref{prop:relaxed-tail}), and no sub-Gaussian bound is asserted
for the full error. Section~\ref{sec:rates} evaluates this coupling on
smoothness balls, establishes matching rates in the stated window, and separates its
higher-smoothness behavior from the pathwise optima of layers~\textup{(I)}
and~\textup{(II)}.
\section{Matching window, applications, and regime diagnosis}\label{sec:rates}

We first evaluate the dyadic coupling of Section~\ref{sec:coupling}
on Sobolev, Besov, and H\"older balls and derive the sharp-rate corollary
in the window $d/2<\alpha<\min(d,1+d/2)$. We then determine the
all-smoothness Sobolev pathwise optima at layers~\textup{(I)} and
\textup{(II)} (Theorem~\ref{thm:three-layer-sobolev}) and explain the
sampling-law separation for $\alpha>d$. The subsequent corollaries
treat kernel mean embeddings, Wasserstein distances, and moments and
relative tails. Finally, we compare the rates with Ruan's conditional
weighted bound, the classical one-dimensional construction, and the
saturation of the specified tree. Throughout this section, $P$ satisfies
the following global counterpart of \textup{(D$_{\rm loc}$)}.

\begin{itemize}
\item[\textup{(D)}] $P$ is a probability measure on $[0,1]^d$ with a density $p$
  such that $p_0\le p\le p_1$ almost everywhere on $[0,1]^d$, where
  $0<p_0\le p_1<\infty$.
\end{itemize}

\subsection{Two lemmas}

\begin{lemma}[regular dyadic schemes]\label{lem:scheme}
Assume \textup{(D)}. For every $L\ge0$ there is a dyadic scheme
$(\cA_\ell)_{\ell\le L}$ for $P$ whose cells are boxes (products of intervals)
with
\begin{align}
  \diam(Q)\le c_*\,2^{-\ell/d}\qquad\text{for all }Q\in\cA_\ell,\ \ell\le L,
  \qquad c_*=2\sqrt d\,p_1\,p_0^{-1-1/d}. \label{eq:diam}
\end{align}
\end{lemma}

\begin{proof}
Start with $\cA_0=\{[0,1]^d\}$. Given a box $Q=\prod_jI_j\in\cA_\ell$, let $j^*$ be
the smallest index of a longest side, let $a<b$ be the endpoints of $I_{j^*}$, and
let $c\in(a,b)$ be the unique point with $P(Q\cap\{x_{j^*}\le c\})=\frac12P(Q)$; it
exists and is unique because $t\mapsto P(Q\cap\{x_{j^*}\le t\})$ is continuous and
strictly increasing on $[a,b]$. Put $Q'=Q\cap\{x_{j^*}\le c\}$ and
$Q''=Q\cap\{x_{j^*}>c\}$. This defines a dyadic scheme. Let $\theta=p_0/(2p_1)$.
Since $\frac12p_0\Leb(Q)\le\frac12P(Q)=P(Q')\le p_1\Leb(Q')=p_1\Leb(Q)\frac{c-a}{b-a}$,
and symmetrically for $Q''$,
\begin{align}
  \theta\,(b-a)\le c-a\le(1-\theta)(b-a). \label{eq:split}
\end{align}
We claim that every cell has its shortest side at least $\theta$ times its
longest side. This holds for the cube, since $\theta\le\frac12$. If it holds for
$Q$, with longest side $s$, then each of $Q',Q''$ has one side of length in
$[\theta s,s]$ by \eqref{eq:split} and the other sides, of length in
$[\theta s,s]$, unchanged; so its longest side is at most $s$ and its shortest
side at least $\theta s$. Now let $Q\in\cA_\ell$ have longest side $s$. Then
$\theta^{d-1}s^d\le\Leb(Q)\le P(Q)/p_0=2^{-\ell}/p_0$, hence
$s\le\theta^{-1}p_0^{-1/d}2^{-\ell/d}$ and
$\diam(Q)\le\sqrt d\,s\le c_*2^{-\ell/d}$.
\end{proof}

For $\alpha>d/2$ let
\begin{align}
  k_\alpha(x)=(2\pi)^{-d}\int_{\R^d}e^{i\xi\cdot x}(1+|\xi|^2)^{-\alpha}\,d\xi,\qquad
  K_\alpha(x,y)=k_\alpha(x-y).\notag
\end{align}
The function $k_\alpha$ is bounded, continuous and real. By the Fourier inversion
formula, $f(y)=\langle f,K_\alpha(\cdot,y)\rangle_{H^\alpha}$ for $f\in H^\alpha$:
the space $H^\alpha$ with the norm \eqref{eq:sobolev-norm} is the reproducing
kernel Hilbert space of $K_\alpha$, it is separable, and
$\int K_\alpha(x,x)\,dP=k_\alpha(0)<\infty$. The norm \eqref{eq:mmd} of a finite
signed measure $\sigma$ is
$\|\sigma\|_{H^{-\alpha}}=\bigl((2\pi)^{-d}\int|\hat\sigma(\xi)|^2(1+|\xi|^2)^{-\alpha}d\xi\bigr)^{1/2}$.
The results of Section~\ref{sec:coupling} are applied on $\cX=[0,1]^d$ with the
restriction of $K_\alpha$ to $[0,1]^d\times[0,1]^d$. Its reproducing kernel
Hilbert space consists of the restrictions to $[0,1]^d$ of the elements of
$H^\alpha$, with the quotient norm, so that its unit ball is the set of
restrictions of the elements of $\Hball_\alpha(1)$; and for measures carried by
$[0,1]^d$ the mean embeddings, the dual norm \eqref{eq:mmd} and the quantities
\eqref{eq:kappa}, \eqref{eq:tau} are the same whether computed on $[0,1]^d$ or
on $\R^d$. We therefore do not distinguish the two in the notation. Define, for
$r>0$,
\begin{align}
  \psi_\alpha(r)=\begin{cases}
    r^{2\alpha-d},&d/2<\alpha<1+d/2,\\
    r^2\log(e+1/r),&\alpha=1+d/2,\\
    r^2,&\alpha>1+d/2.\end{cases} \label{eq:psi}
\end{align}

\begin{lemma}[kernel metric of Sobolev spaces]\label{lem:kernel-metric}
Let $\alpha>d/2$. There is a constant $C_{d,\alpha}$ such that for all
$x,y\in\R^d$,
\begin{align}
  d_{K_\alpha}(x,y)^2=\|\delta_x-\delta_y\|_{H^{-\alpha}}^2
  =2\bigl(k_\alpha(0)-k_\alpha(x-y)\bigr)\le C_{d,\alpha}\,\psi_\alpha(|x-y|).\notag
\end{align}
\end{lemma}

\begin{proof}
Let $r=|x-y|>0$ and let $v_d$ be the volume of the unit ball of $\R^d$. We have
$d_{K_\alpha}(x,y)^2=2(2\pi)^{-d}\int(1-\cos(\xi\cdot(x-y)))(1+|\xi|^2)^{-\alpha}d\xi$
and $1-\cos t\le\min(t^2/2,2)$. If $d/2<\alpha<1+d/2$, we use
$(1+|\xi|^2)^{-\alpha}\le|\xi|^{-2\alpha}$ and split the integral at $|\xi|=1/r$:
\begin{align}
  d_{K_\alpha}(x,y)^2
  &\le2(2\pi)^{-d}\Bigl(\frac{r^2}2\int_{|\xi|\le1/r}|\xi|^{2-2\alpha}d\xi
   +2\int_{|\xi|>1/r}|\xi|^{-2\alpha}d\xi\Bigr)\notag\\
  &=2(2\pi)^{-d}\,d\,v_d\Bigl(\frac1{2(d+2-2\alpha)}+\frac2{2\alpha-d}\Bigr)r^{2\alpha-d}.\notag
\end{align}
If $\alpha>1+d/2$, then
$d_{K_\alpha}(x,y)^2\le(2\pi)^{-d}r^2\int|\xi|^2(1+|\xi|^2)^{-\alpha}d\xi$, and the
integral is finite. Let $\alpha=1+d/2$. For $r\le1$ we split at $|\xi|=1/r$ as
before, but bound the first integral by
$\int_{|\xi|\le1/r}|\xi|^2(1+|\xi|^2)^{-\alpha}d\xi\le d\,v_d\bigl(\int_0^1\rho^{d+1}d\rho
+\int_1^{1/r}\rho^{-1}d\rho\bigr)\le d\,v_d\log(e/r)$, while
$\int_{|\xi|>1/r}|\xi|^{-2\alpha}d\xi=d\,v_dr^2/2$. With the factors of the display
above this gives
$d_{K_\alpha}(x,y)^2\le(2\pi)^{-d}d\,v_d\,r^2(\log(e/r)+2)\le3(2\pi)^{-d}d\,v_d\,r^2\log(e/r)$, and
$\log(e/r)\le2\log(e+1/r)$. For $r>1$ we use
$d_{K_\alpha}(x,y)^2\le4k_\alpha(0)\le4k_\alpha(0)\,r^2\log(e+1/r)$.
\end{proof}

\subsection{Sobolev balls}

\begin{theorem}[upper bound for Sobolev balls]\label{thm:sobolev-upper}
Assume \textup{(D)}, let $\alpha>d/2$ and $n\ge2$. For the dyadic coupling of
Section~\ref{ssec:construction} with the scheme of Lemma~\ref{lem:scheme} and
$L=\lceil\log_2n\rceil$,
\begin{align}
  \E\,\sup_{f\in\Hball_\alpha(M)}\bigl|\nu_n(f)-G(f)\bigr|^2
  =M^2\,\E\,\|\nu_n-G\|_{H^{-\alpha}}^2\le C\,M^2\,r_n(\alpha,d)^2, \label{eq:sobolev-upper}
\end{align}
where $C$ depends only on $d,\alpha,p_0,p_1$ and $r_n(\alpha,d)$ is given in
Table~\ref{tab:phase}. In particular,
\begin{align}
  \E\,\|\nu_n-G\|_{H^{-\alpha}}^2\le C\,n^{-(2\alpha/d-1)}\qquad
  \text{for }\ \frac d2<\alpha<\min\Bigl(d,1+\frac d2\Bigr). \label{eq:sobolev-sharp}
\end{align}
\end{theorem}

\begin{table}[t]
\centering
\renewcommand{\arraystretch}{1.25}
\begin{tabular}{llll}
\toprule
dimension & range of $\alpha$ & upper bound $r_n(\alpha,d)$ & lower bound\\
\midrule
$d=1$ & $\frac12<\alpha<1$ & $n^{-(\alpha-1/2)}$ & $n^{-(\alpha-1/2)}$\\
      & $\alpha=1$ & $n^{-1/2}(\log n)^{1/2}$ & $n^{-1/2}$\\
      & $\alpha>1$ & $n^{-1/2}$ & $n^{-1/2}$\\
\midrule
$d=2$ & $1<\alpha<2$ & $n^{-(\alpha-1)/2}$ & $n^{-(\alpha-1)/2}$\\
      & $\alpha=2$ & $n^{-1/2}\log n$ & $n^{-1/2}$\\
      & $\alpha>2$ & $n^{-1/2}(\log n)^{1/2}$ & $n^{-1/2}$\\
\midrule
$d\ge3$ & $\frac d2<\alpha<1+\frac d2$ & $n^{-(\alpha/d-1/2)}$ & $n^{-(\alpha/d-1/2)}$\\
        & $\alpha=1+\frac d2$ & $n^{-1/d}(\log n)^{1/2}$ & $n^{-1/d}$\\
        & $\alpha>1+\frac d2$ & $n^{-1/d}$ & $\max\bigl(n^{-(\alpha/d-1/2)},n^{-1/2}\bigr)$\\
\bottomrule
\end{tabular}
\caption{Strong approximation of the empirical process over the Sobolev ball
$\Hball_\alpha(1)$ under assumption \textup{(D)}. The table records bounds proved
in this paper, not a claim to list every available lower bound. Upper bound: bound for the root
mean square error of the dyadic coupling (Theorem~\ref{thm:sobolev-upper}). Lower bound:
valid for every coupling, up to constants; for $\alpha\le d$ it holds with
probability at least $1-3e^{-c_1n}$ (Theorem~\ref{thm:lower}), and the entries
$n^{-1/2}$ for $\alpha>d$ hold in root mean square
(Proposition~\ref{prop:floor}).}
\label{tab:phase}
\end{table}

\begin{proof}
The equality in \eqref{eq:sobolev-upper} is the definition of
$\|\nu_n-G\|_{\cH^*}$ in Section~\ref{ssec:identity} with $\cH=H^\alpha$, since
$\Hball_\alpha(M)$ is $M$ times the unit ball. By
Lemmas~\ref{lem:scheme} and~\ref{lem:kernel-metric} and the monotonicity of
$\psi_\alpha$, the quantities of Corollary~\ref{cor:kernel-metric} satisfy
$\omega_\ell^2\le C_{d,\alpha}\psi_\alpha(c_*2^{-\ell/d})$. We insert this into
\eqref{eq:kernel-metric}; $C$ denotes constants depending on $d,\alpha,p_0,p_1$,
and we use $n\le2^L<2n$.

\emph{Case $\alpha<1+d/2$.} Here $\omega_\ell^2\le C2^{-\ell(2\alpha/d-1)}$, so
$\E\|\nu_n-G\|_{H^{-\alpha}}^2\le Cn^{-1}\sum_{\ell<L}2^{\ell a}+C2^{-L(2\alpha/d-1)}$
with $a=2-2\alpha/d$. If $\alpha<d$ then $a>0$ and
$\sum_{\ell<L}2^{\ell a}\le(2n)^a/(2^a-1)$, which gives the bound
$Cn^{1-2\alpha/d}$, that is, \eqref{eq:sobolev-sharp}. If $\alpha=d$ (which
requires $d=1$) the sum is $L\le3\log n$ and the bound is $Cn^{-1}\log n$. If
$\alpha>d$ (again $d=1$) the sum is bounded and the bound is $Cn^{-1}$.

\emph{Case $\alpha=1+d/2$.} Here
$\omega_\ell^2\le C(1+\ell)2^{-2\ell/d}$, and
$\sum_{\ell<L}(1+\ell)2^{\ell(1-2/d)}$ is bounded for $d=1$, at most $(L+1)^2$ for
$d=2$, and at most $C(1+L)2^{L(1-2/d)}$ for $d\ge3$; the term $\omega_L^2$ is of
smaller or equal order. This gives $Cn^{-1}$, $Cn^{-1}\log^2n$ and
$Cn^{-2/d}\log n$ respectively.

\emph{Case $\alpha>1+d/2$.} Here $\omega_\ell^2\le C2^{-2\ell/d}$, and the same
computation without the factor $1+\ell$ gives $Cn^{-1}$, $Cn^{-1}\log n$ and
$Cn^{-2/d}$ for $d=1$, $d=2$ and $d\ge3$.
\end{proof}

\subsection{Besov and H\"older balls}\label{ssec:besov}

Because $\Bball_\alpha(M)$ and $\Cball_\alpha(M)$ are not Hilbert-space balls,
Theorem~\ref{thm:identity} does not apply to them directly. Inside the
matching window, however, we can bracket $\alpha$ between two Sobolev orders
$\frac d2<\alpha_0<\alpha<\alpha_1<1+\frac d2$ and split each function at a
scale-adapted frequency cutoff $J=\lfloor\ell/d\rfloor$ for generation $\ell$;
this explicit frequency splitting transfers the levelwise Hilbert bounds to the larger
Besov and H\"older balls with no logarithmic loss.

For $f\in L^2(\R^d)$ let $\Delta_jf$, $j\ge0$, be the function with Fourier
transform $\hat f\,\one_{S_j}$, where $S_0=\{|\xi|<1\}$ and
$S_j=\{2^{j-1}\le|\xi|<2^j\}$ for $j\ge1$, and let
\begin{align}
  \|f\|_{B^\alpha_{2,\infty}}=\sup_{j\ge0}2^{j\alpha}\|\Delta_jf\|_2,\qquad
  \Bball_\alpha(M)=\{f\in L^2(\R^d):\ \|f\|_{B^\alpha_{2,\infty}}\le M\}.\notag
\end{align}
This is an equivalent norm on the Besov space $B^\alpha_{2,\infty}(\R^d)$ (in
$L^2$-based spaces the sharp frequency cut-offs are admissible by Plancherel's
identity). For $\alpha>d/2$ and $d/2<\alpha_0<\alpha$ we have
$\Bball_\alpha(M)\subset H^{\alpha_0}$, so its elements are continuous, and
\begin{align}
  \Hball_\alpha(2^{-\alpha}M)\subset\Bball_\alpha(M),\qquad
  \bigl\{\chi f:\ f\in\Cball_\alpha(M)\bigr\}\subset\Bball_\alpha(C_\chi M),
  \label{eq:embeddings}
\end{align}
where $\chi\in C_c^\infty(\R^d)$ is a fixed function equal to $1$ on $[0,1]^d$
and $C_\chi$ depends on $d,\alpha,\chi$; see Lemma~\ref{lem:embed} in
Appendix~\ref{app:aux}. Thus $\Bball_\alpha$ is the largest of the three scales
of classes.

Fix $\alpha_0\in(d/2,\alpha)$. As in Section~\ref{ssec:identity}, the bridge of
the dyadic coupling defines a random element $\bG$ of $H^{\alpha_0}$, and we put
$G(f)=\langle\bG,f\rangle_{H^{\alpha_0}}$ for $f\in\Bball_\alpha(M)$ and
$G(f)=\langle\bG,\chi f\rangle_{H^{\alpha_0}}$ for $f\in\Cball_\alpha(M)$; this
defines versions of the $P$-bridge on these classes, since $\chi f=f$ on the
support of $P$.

\begin{theorem}[upper bound for Besov and H\"older balls]\label{thm:besov-upper}
Assume \textup{(D)} and let $\frac d2<\alpha<\min(d,1+\frac d2)$, $n\ge2$. For the
dyadic coupling of Theorem~\ref{thm:sobolev-upper},
\begin{align}
  \Bigl(\E\,\sup_{f\in\Bball_\alpha(M)}\bigl|\nu_n(f)-G(f)\bigr|^2\Bigr)^{1/2}
  &\le C\,M\,n^{-(\alpha/d-1/2)}\qquad\text{and}\notag\\
  \Bigl(\E\,\sup_{f\in\Cball_\alpha(M)}\bigl|\nu_n(f)-G(f)\bigr|^2\Bigr)^{1/2}
  &\le C\,M\,n^{-(\alpha/d-1/2)},\notag
\end{align}
where $C$ depends only on $d,\alpha,p_0,p_1$ (the function $\chi$ and the
exponents $\alpha_0,\alpha_1$ used in the construction and in the proof are
chosen as functions of $d$ and $\alpha$).
\end{theorem}

\begin{proof}
By \eqref{eq:embeddings} and the definition of $G$ on $\Cball_\alpha(M)$ it is
enough to treat $\Bball_\alpha(M)$. Fix $\alpha_0,\alpha_1$ with
$\frac d2<\alpha_0<\alpha<\alpha_1<1+\frac d2$. We write
$\|\xi\|_{L^2(\PP)}=(\E\xi^2)^{1/2}$ for a random variable $\xi$.

\emph{Step 1: splitting a function.} For $f\in\Bball_\alpha(M)$ and an integer
$J\ge0$ let $f^{\rm lo}_J=\sum_{j\le J}\Delta_jf$ and
$f^{\rm hi}_J=f-f^{\rm lo}_J$. Since $1+|\xi|^2\le2\cdot4^j$ on $S_j$,
\begin{align}
  \|f^{\rm hi}_J\|_{H^{\alpha_0}}^2
  &\le\sum_{j>J}(2\cdot4^j)^{\alpha_0}\|\Delta_jf\|_2^2
  \le2^{\alpha_0}M^2\sum_{j>J}4^{-j(\alpha-\alpha_0)}\le a_0^2M^2\,4^{-J(\alpha-\alpha_0)},
  \label{eq:hi}\\
  \|f^{\rm lo}_J\|_{H^{\alpha_1}}^2
  &\le\sum_{j\le J}(2\cdot4^j)^{\alpha_1}\|\Delta_jf\|_2^2
  \le2^{\alpha_1}M^2\sum_{j\le J}4^{j(\alpha_1-\alpha)}\le a_1^2M^2\,4^{J(\alpha_1-\alpha)},
  \label{eq:lo}
\end{align}
with $a_0^2=2^{\alpha_0}/(1-4^{-(\alpha-\alpha_0)})$ and
$a_1^2=2^{\alpha_1}/(1-4^{-(\alpha_1-\alpha)})$.

\emph{Step 2: splitting the error.} We use the decomposition
$\bD=\bD_1+\bD_2-\bD_3$ from the proof of Theorem~\ref{thm:identity} for
$\cH=H^{\alpha_0}$, and split $\bD_1=\sum_{\ell<L}\bD_{1,\ell}$ according to the
generation of the node. The corresponding linear functionals are
\begin{align}
  \Lambda_\ell(f)=\frac1{\sqrt n}\sum_{Q\in\cA_\ell}\eps_Q\frac{P(fh_Q)}{P(Q)},\qquad
  \Lambda'(f)=\nu_n(f-\Pi_Lf),\qquad\Lambda''(f)=\langle\bD_3,f\rangle,\notag
\end{align}
and almost surely $\nu_n(f)-G(f)=\sum_{\ell<L}\Lambda_\ell(f)+\Lambda'(f)-\Lambda''(f)$
for all $f\in H^{\alpha_0}$. The functionals $\Lambda_\ell$ and $\Lambda'$ are
integrals against random finite signed measures, so their norms in
$H^{-\beta}$ do not depend on the space in which they were constructed. For
$\Lambda''$ we argue as follows. Let $\bD_3^{(\beta)}$ be the element $\bD_3$
constructed in $\cH=H^\beta$, $\beta\in\{\alpha_0,\alpha_1\}$. For each fixed
$f\in H^{\alpha_1}$, both $\langle\bD_3^{(\alpha_0)},f\rangle_{H^{\alpha_0}}$ and
$\langle\bD_3^{(\alpha_1)},f\rangle_{H^{\alpha_1}}$ are equal to $G(f-\Pi_Lf)$ almost
surely; hence almost surely they coincide for all $f$ in a countable dense
subset of $H^{\alpha_1}$. Both are continuous linear functionals of
$f\in H^{\alpha_1}$, the first because
$\|f\|_{H^{\alpha_0}}\le\|f\|_{H^{\alpha_1}}$. So almost surely they coincide on
$H^{\alpha_1}$, and $\|\Lambda''\|_{H^{-\alpha_1}}=\|\bD_3^{(\alpha_1)}\|_{H^{\alpha_1}}$.
Hence the computations in
the proofs of Theorem~\ref{thm:identity} and Corollary~\ref{cor:kernel-metric},
carried out in $\cH=H^\beta$, together with Lemmas~\ref{lem:scheme}
and~\ref{lem:kernel-metric}, give for $\beta\in\{\alpha_0,\alpha_1\}$
\begin{align}
  \E\,\|\Lambda_\ell\|_{H^{-\beta}}^2\le\frac{13}{4n}\,2^{\ell}\omega_{\ell,\beta}^2
  \le\frac Cn\,2^{\ell(2-2\beta/d)},\notag\\
  \E\,\|\Lambda'\|_{H^{-\beta}}^2=\E\,\|\Lambda''\|_{H^{-\beta}}^2\le\omega_{L,\beta}^2
  \le C\,2^{-L(2\beta/d-1)}, \label{eq:levelwise}
\end{align}
where $\omega_{\ell,\beta}$ is the quantity $\omega_\ell$ for the kernel $K_\beta$.

\emph{Step 3: combining the frequency bounds.} Let $\Lambda$ be one of the functionals of Step~2
and $J\ge0$. For every $f\in\Bball_\alpha(M)$, by \eqref{eq:hi} and \eqref{eq:lo},
\begin{align}
  |\Lambda(f)|\le|\Lambda(f^{\rm hi}_J)|+|\Lambda(f^{\rm lo}_J)|
  \le M\Bigl(a_0\,2^{-J(\alpha-\alpha_0)}\|\Lambda\|_{H^{-\alpha_0}}
  +a_1\,2^{J(\alpha_1-\alpha)}\|\Lambda\|_{H^{-\alpha_1}}\Bigr),\notag
\end{align}
and the right-hand side does not depend on $f$. For $\Lambda=\Lambda_\ell$ take
$J=\lfloor\ell/d\rfloor$, so that $2^{-J}\le2\cdot2^{-\ell/d}$ and
$2^J\le2^{\ell/d}$. By \eqref{eq:levelwise} and Minkowski's inequality in
$L^2(\PP)$,
\begin{align}
  \Bigl\|\sup_{f\in\Bball_\alpha(M)}|\Lambda_\ell(f)|\Bigr\|_{L^2(\PP)}
  &\le\frac{CM}{\sqrt n}\Bigl(2^{-\ell(\alpha-\alpha_0)/d}\,2^{\ell(1-\alpha_0/d)}
  +2^{\ell(\alpha_1-\alpha)/d}\,2^{\ell(1-\alpha_1/d)}\Bigr)\notag\\
  &=\frac{2CM}{\sqrt n}\,2^{\ell(1-\alpha/d)}.\notag
\end{align}
Since $\alpha<d$, the sum over $\ell<L$ is at most
$CMn^{-1/2}(2n)^{1-\alpha/d}=CMn^{-(\alpha/d-1/2)}$. For $\Lambda\in\{\Lambda',\Lambda''\}$
take $J=\lfloor L/d\rfloor$; by \eqref{eq:levelwise},
\begin{align}
  \Bigl\|\sup_{f\in\Bball_\alpha(M)}|\Lambda(f)|\Bigr\|_{L^2(\PP)}
  &\le CM\Bigl(2^{-L(\alpha-\alpha_0)/d}\,2^{-L(\alpha_0/d-1/2)}
  +2^{L(\alpha_1-\alpha)/d}\,2^{-L(\alpha_1/d-1/2)}\Bigr)\notag\\
  &=2CM\,2^{-L(\alpha/d-1/2)},\notag
\end{align}
which is at most $2CMn^{-(\alpha/d-1/2)}$. The theorem follows by Minkowski's
inequality applied to
$\sup_f|\nu_n(f)-G(f)|\le\sum_{\ell<L}\sup_f|\Lambda_\ell(f)|+\sup_f|\Lambda'(f)|+\sup_f|\Lambda''(f)|$.
The suprema are measurable because
$\Bball_\alpha(M)$ is a separable subset of $H^{\alpha_0}$ on which the
functionals are continuous.
\end{proof}

For Besov and H\"older balls outside the range of
Theorem~\ref{thm:besov-upper} the embeddings \eqref{eq:holder-in-sobolev} of
Appendix~\ref{app:aux} reduce the problem to Sobolev balls, at the cost of an
arbitrarily small loss of smoothness, which is immaterial in the saturated
regime.

\begin{corollary}[Besov and H\"older balls of arbitrary smoothness]\label{cor:holder-high}
Assume \textup{(D)}, let $\alpha>\frac d2$ and $\frac d2<\alpha'<\alpha$, and let
$\cF$ be $\Bball_\alpha(M)$ or $\Cball_\alpha(M)$. For the dyadic coupling of
Theorem~\ref{thm:sobolev-upper}, with $G(f)=\langle\bG,f\rangle_{H^{\alpha'}}$ on
$\Bball_\alpha(M)$ and $G(f)=\langle\bG,\chi f\rangle_{H^{\alpha'}}$ on
$\Cball_\alpha(M)$,
\begin{align}
  \E\,\sup_{f\in\cF}\bigl|\nu_n(f)-G(f)\bigr|^2\le C\,M^2\,r_n(\alpha',d)^2,\notag
\end{align}
with $r_n$ as in Table~\ref{tab:phase} and $C$ depending only on
$d,\alpha,\alpha',p_0,p_1$ and $\chi$. In particular, for $\alpha>1+\frac d2$ the root mean
square error is at most $CMn^{-1/2}$ for $d=1$, $CMn^{-1/2}(\log n)^{1/2}$ for
$d=2$, and $CMn^{-1/d}$ for $d\ge3$.
\end{corollary}

\begin{proof}
By Lemma~\ref{lem:embed}(a), $\Bball_\alpha(M)\subset\Hball_{\alpha'}(C'M)$; by
\eqref{eq:holder-in-sobolev}, $\chi f\in\Hball_{\alpha'}(C'M)$ for
$f\in\Cball_\alpha(M)$, and $\nu_n(f)=\nu_n(\chi f)$. Apply
Theorem~\ref{thm:sobolev-upper} with $\alpha'$ in the place of $\alpha$; for the
last statement choose $\alpha'\in(1+\frac d2,\alpha)$.
\end{proof}

\begin{remark}[scope of the comparison]\label{rem:cy}
The results concern complete smoothness balls on the cube. Strong
approximations for bracketing classes and for Lipschitz or VC-type
classes have their own hypotheses and metrics
\cite{BerthetMason2006,CattaneoYu2025}. We make no claim here about their
local or fixed-dictionary problems. In particular, the noncritical RMS
rates below must be compared with Proposition~\ref{prop:ruan-weighted},
not claimed as new solely because the proof uses a dyadic tree.
\end{remark}

\subsection{Consequences}

\begin{corollary}[sharp rates]\label{cor:sharp}
Assume \textup{(D)}, let $\frac d2<\alpha<\min(d,1+\frac d2)$, and let $\cF$ be one
of $\Hball_\alpha(M)$, $\Bball_\alpha(M)$, $\Cball_\alpha(M)$. There are constants
$0<c\le C<\infty$ and $c_1>0$, $n_0$, depending only on $d,\alpha,p_0,p_1$, such
that for $n\ge n_0$:
\begin{enumerate}
\item[\textup{(i)}] for the dyadic coupling,
  $(\E\|\nu_n-G\|_\cF^2)^{1/2}\le C\,M\,n^{-(\alpha/d-1/2)}$;
\item[\textup{(ii)}] for every coupling,
  $\PP\{\|\nu_n-G\|_\cF\ge c\,M\,n^{-(\alpha/d-1/2)}\}\ge1-3e^{-c_1n}$;
\item[\textup{(iii)}] the relaxed distance \eqref{eq:relaxed}, computed for the
  bridge $G$ of the dyadic coupling in the linear versions of
  Sections~\ref{ssec:identity} and~\ref{ssec:besov}, satisfies
  $\varrho_n(\cF)\ge c\,M\,n^{-(\alpha/d-1/2)}$ with probability at least
  $1-3e^{-c_1n}$, and $(\E\varrho_n(\cF)^2)^{1/2}\le C\,M\,n^{-(\alpha/d-1/2)}$.
\end{enumerate}
Hence the optimal rate of strong approximation of the empirical process by a
Gaussian process at fixed $n$ over these classes is $n^{-(\alpha/d-1/2)}$, without logarithmic
factors, and the empirical measure is, up to a constant, as close to the
Gaussian limit as any probability measure can be.
\end{corollary}

\begin{proof}
(i) is Theorem~\ref{thm:sobolev-upper} and Theorem~\ref{thm:besov-upper}. (ii)
and the first part of (iii) follow from Theorem~\ref{thm:lower} with
$Q_0=[0,1]^d$, since each of the three classes contains
$\Hball_\alpha(2^{-\alpha}M)\cap C_c^\infty(Q_0)$ or
$\Cball_\alpha(M)\cap C_c^\infty(Q_0)$ by \eqref{eq:embeddings}. For the second
part of (iii) note that $\varrho_n(\cF)\le\|\nu_n-G\|_\cF$ for the dyadic coupling,
because $P_n$ is a probability measure on $[0,1]^d$. The variable $\varrho_n(\cF)$
is measurable: by \eqref{eq:relaxed} it is the supremum over $\cF$ of the
functionals $f\mapsto G(f)-\sqrt n\,(\max_{[0,1]^d}f-Pf)$, which are continuous
for the norm of $H^{\alpha_0}$, $\frac d2<\alpha_0<\alpha$ (applied to $\chi f$ for
$\cF=\Cball_\alpha(M)$), and $\cF$ is separable for this norm.
Increasing $n_0$ to be at least $\lceil(\log6)/c_1\rceil$ makes the
lower-event probability at least $1/2$. Thus (iii) also gives the
matching RMS lower bound. The same upper and lower orders hold for
$q_n(\cF;G)$ by the pathwise hierarchy; its measurability follows from
continuity of the error as a function of the $n$ labels on the compact cube.
\end{proof}

\subsection{All-smoothness pathwise optima and the three-constraint split}

The matching-window theorem above concerns one genuine-sample coupling.
The next theorem determines the pathwise optima under constraints (I)
and (II) for all $\alpha>d/2$ in the Sobolev setting. Its first
construction expands the bridge in local polynomial detail spaces
orthogonal in $L^2(P)$ and clips coarse Gaussian coordinates with odd,
level-dependent thresholds. Their summed amplitude enforces positivity,
while oddness preserves the mean measure. The second construction
partitions this random density into rectangles of exact integer mass
and assigns an equal-weight polynomial design to each rectangle.
Polynomial approximation controls the remaining integration error.
These are existence constructions; no algorithmic efficiency or
i.i.d. joint law is asserted.

\begin{theorem}[all-smoothness Sobolev pathwise relaxations]
\label{thm:three-layer-sobolev}
Assume \textup{(D)}, let $\alpha>d/2$, and put
$r_{n,\alpha}=n^{1/2-\alpha/d}$. For a $P$-bridge $G$ in its continuous
$H^{-\alpha}$ version, write
$\varrho_n^\alpha=\varrho_n(\Hball_\alpha(1);G)$ and
$q_n^\alpha=q_n(\Hball_\alpha(1);G)$, where the labels in $q_n^\alpha$
may repeat. There are constants $0<c\le C<\infty$ and $n_0$, depending
only on $d,\alpha,p_0,p_1$, such that for $n\ge n_0$,
\begin{equation}
 c r_{n,\alpha}
 \le (\E|\varrho_n^\alpha|^2)^{1/2}
 \le (\E|q_n^\alpha|^2)^{1/2}
 \le C r_{n,\alpha}.
 \label{eq:all-smoothness-pathwise}
\end{equation}
Moreover, the upper bound for $\varrho_n^\alpha$ is realized by a
bridge-measurable probability measure $\mu_n$ satisfying, almost surely,
\begin{equation}
 \frac12\le\frac{d\mu_n}{dP}\le\frac32,
 \qquad \E\mu_n=P.
 \label{eq:unbiased-positive-density}
\end{equation}
The upper bound for $q_n^\alpha$ is attained up to the stated constant by
exactly $n$ equal-weight labels; repetitions are permitted. Neither
construction has the joint law $P^{\otimes n}$ in general.
\end{theorem}

\begin{proof}
The lower bound follows from Theorem~\ref{thm:lower}, whose event is
simultaneous over all finite nonnegative measures; it therefore applies to
both the probability-measure relaxation and the free-label restriction.
The bridge-measurable density construction and its RMS estimate are proved
in Appendix~\ref{app:positive-density}. For the free-label upper bound,
apply the deterministic equal-weight cubature lemma of
Appendix~\ref{app:equal-weight} to the random measure $\mu_n$ in
\eqref{eq:unbiased-positive-density}. Its Lebesgue density lies between
$p_0/2$ and $3p_1/2$. The cubature error is at most $Cn^{-\alpha/d}$
in the unscaled integral, uniformly over the Sobolev unit ball. Multiplying
by $\sqrt n$ and using the triangle inequality gives
$q_n^\alpha\le
\|\sqrt n(\mu_n-P)-G\|_{H^{-\alpha}}+Cr_{n,\alpha}$
pathwise. The RMS bound follows from Appendix~\ref{app:positive-density}.
Measurability of both pathwise infima follows from the continuous
$H^{-\alpha}$ embedding of point masses and compactness of the probability
and configuration spaces, as in Section~\ref{ssec:constraints}.
\end{proof}

\begin{remark}[strict separation from the genuine sampling law]
If $\alpha>d$, then $r_{n,\alpha}=o(n^{-1/2})$. Thus the two pathwise
optima in Theorem~\ref{thm:three-layer-sobolev} are strictly smaller in RMS
than the genuine-sample $W_2$ distance, which is at least $cn^{-1/2}$ by
Proposition~\ref{prop:floor}. Conditional on Proposition~\ref{prop:ruan-weighted},
that $W_2$ distance is also at most $Cn^{-1/2}$ and hence has exact order
$n^{-1/2}$. The lower bound is unconditional; only the matching upper bound
uses Ruan's external theorem. No $W_1$ lower bound is inferred.
\end{remark}

Proposition~\ref{prop:relaxed-tail} in Appendix~\ref{app:relaxed-tail}
also identifies the fixed-multiple tail scale of $\varrho_n^\alpha$.
For every fixed $A>0$ the probability of exceeding $Ar_{n,\alpha}$
is at least $e^{-C_A n^{d/(2\alpha+d)}}$ for sufficiently large $n$.
There exists $A_0$ such that, for each fixed $A\ge A_0$, the matching
upper bound $C_Ae^{-c_A n^{d/(2\alpha+d)}}$ also holds. This Sobolev
relaxation result concerns a different random variable and different
quantifiers from the dyadic relative-multiplier tail.

A kernel $K(x,y)=k(x-y)$ on $\R^d$ with $k$ continuous and integrable is said to
be \emph{of Sobolev order $\alpha$} if
$c_K(1+|\xi|^2)^{-\alpha}\le\hat k(\xi)\le C_K(1+|\xi|^2)^{-\alpha}$ for all $\xi$
and some $0<c_K\le C_K$. Its reproducing kernel Hilbert space $\cH_K$ is then
$H^\alpha$ with the norm
$\|f\|_K^2=(2\pi)^{-d}\int|\hat f|^2/\hat k$, so that
$\Hball_\alpha(\sqrt{c_K})\subset\{f:\|f\|_K\le1\}\subset\Hball_\alpha(\sqrt{C_K})$.
The Mat\'ern kernel with smoothness parameter $\nu>0$ and any length scale is of
Sobolev order $\alpha=\nu+d/2$ \cite[Chapters~6 and~10]{Wendland2005}; the case
$\nu=\frac12$ is the Laplace (exponential) kernel $e^{-|x-y|/a}$, $a>0$.

\begin{corollary}[kernel mean embeddings]\label{cor:kernels}
Assume \textup{(D)} and let $K$ be a kernel of Sobolev order
$\alpha\in(\frac d2,\min(d,1+\frac d2))$; for the Mat\'ern kernel this means
$0<\nu<\min(1,\frac d2)$. Then the optimal Gaussian coupling of the centred and
rescaled kernel mean embedding $\sqrt n\,(\fm_{P_n}-\fm_P)$ has error of exact
order $n^{-(\alpha/d-1/2)}=n^{-\nu/d}$: statements \textup{(i)} and \textup{(ii)}
of Corollary~\ref{cor:sharp} hold for the unit ball of $\cH_K$, that is, for
$\|\nu_n-G\|_{\cH_K^*}=\|\sqrt n(\fm_{P_n}-\fm_P)-\bG\|_{\cH_K}$. In particular
the rate is $n^{-1/(2d)}$ for the Laplace kernel in dimension $d\ge2$.
\end{corollary}

\begin{proof}
The unit ball of $\cH_K$ lies between two Sobolev balls, and
$\|\cdot\|_{\cF'}\le\|\cdot\|_{\cF}$ for $\cF'\subset\cF$. For (i), the Gaussian
element of $\cH_K$ is obtained from the element $\bG$ of $H^\alpha$ of the dyadic
coupling by $\langle\bG_K,f\rangle_K=\langle\bG,f\rangle_{H^\alpha}$, $f\in H^\alpha$,
which defines $\bG_K$ because the two norms are equivalent; then $\bG_K$ has the
law of the Gaussian limit in $\cH_K$, both sides define the same version of the
$P$-bridge on $H^\alpha$, and Theorem~\ref{thm:sobolev-upper} applies on
$\Hball_\alpha(\sqrt{C_K})$. For (ii), every coupling with a Gaussian element
$\bG_K$ of $\cH_K$ gives the $P$-bridge $f\mapsto\langle\bG_K,f\rangle_K$, to which
Theorem~\ref{thm:lower} applies on $\Hball_\alpha(\sqrt{c_K})$. The constants depend
also on $c_K$ and $C_K$.
\end{proof}

For Borel probability measures $\rho,\rho'$ on a separable Hilbert space and
$p\ge1$ let
$W_p(\rho,\rho')=\inf(\E\|U-V\|^p)^{1/p}$, the infimum being over all pairs
$(U,V)$ with $U\sim\rho$ and $V\sim\rho'$.

\begin{corollary}[rate of the central limit theorem in $H^{-\alpha}$]\label{cor:wasserstein}
Assume \textup{(D)} and $\frac d2<\alpha<\min(d,1+\frac d2)$. Let $\mathcal L_n$
be the law of $\sqrt n(\fm_{P_n}-\fm_P)$ in $\cH=H^\alpha$ with the kernel
$K_\alpha$, and $\gamma$ the law of $\bG$. There are constants $0<c\le C$, $c_1>0$
and $n_0$, depending only on $d,\alpha,p_0,p_1$, such that for $n\ge n_0$,
\begin{align}
  c\,n^{-(\alpha/d-1/2)}\le W_1(\mathcal L_n,\gamma)\le W_2(\mathcal L_n,\gamma)
  \le C\,n^{-(\alpha/d-1/2)}.\notag
\end{align}
Moreover $\PP\{\|U-V\|_\cH\ge c\,n^{-(\alpha/d-1/2)}\}\ge1-3e^{-c_1n}$ for every pair
$(U,V)$ with $U\sim\mathcal L_n$ and $V\sim\gamma$.
\end{corollary}

\begin{proof}
The upper bound is \eqref{eq:sobolev-sharp}. Let $(U,V)$ be a pair with the given
marginals. Then $G(f)=\langle V,f\rangle$, $f\in\cH$, is a $P$-bridge indexed by
$\cH$. The map $\mu\mapsto\fm_\mu$ from the probability measures on $[0,1]^d$ with
the weak topology to $\cH$ is continuous, because
$\|\fm_\mu-\fm_{\mu'}\|^2=\iint K_\alpha\,d(\mu-\mu')\,d(\mu-\mu')$ and $K_\alpha$ is
bounded and continuous; hence
$\mathcal K=\{\sqrt n(\fm_\mu-\fm_P):\mu\in\cP([0,1]^d)\}$ is compact, and
$\mathcal L_n(\mathcal K)=1$. So almost surely $U=\sqrt n(\fm_\mu-\fm_P)$ for some
probability measure $\mu$, and then
$\|U-V\|_\cH=\sup_{\|f\|_\cH\le1}|\sqrt n(\mu-P)(f)-G(f)|$. By
Theorem~\ref{thm:lower} this is at least $c_2n^{-(\alpha/d-1/2)}$ on an event of
probability at least $1-3e^{-c_1n}$, and
$\E\|U-V\|\ge c_2n^{-(\alpha/d-1/2)}(1-3e^{-c_1n})\ge\frac12c_2n^{-(\alpha/d-1/2)}$
when moreover $n\ge(\log6)/c_1$. So the corollary holds with $c=c_2/2$ and $n_0$
the ceiling of the larger of $(\log6)/c_1$ and the constant $n_0$ of
Theorem~\ref{thm:lower}.
\end{proof}

\begin{corollary}[moments of all orders and exponential tails]\label{cor:moments}
Assume \textup{(D)}. Write each of the upper bounds of
Theorems~\ref{thm:sobolev-upper} and~\ref{thm:besov-upper},
Corollaries~\ref{cor:holder-high} and~\ref{cor:kernels}, and
Corollary~\ref{cor:sharp}\textup{(i)} and \textup{(iii)}, under the hypotheses
of the respective result, in the form $(\E\,\xi^2)^{1/2}\le C\,M\,r$. Thus $\xi$ is $\|\nu_n-G\|_\cF$ or
$\varrho_n(\cF)$; the rate $r$ is $r_n(\alpha,d)$, $r_n(\alpha',d)$ or
$n^{-(\alpha/d-1/2)}$; and $M=1$ for the unit ball of $\cH_K$. Then there is a
constant $C'$, depending on the same parameters as $C$, such that
\begin{align}
  (\E\,\xi^p)^{1/p}\le C'\,p\,M\,r\quad(p\ge1),\qquad
  \PP\{\xi>t\,C'M\,r\}\le e^{1-t/e}\quad(t\ge0).\notag
\end{align}
In the setting of Corollary~\ref{cor:wasserstein},
$c\,n^{-(\alpha/d-1/2)}\le W_q(\mathcal L_n,\gamma)\le C'q\,n^{-(\alpha/d-1/2)}$
for every $q\ge1$.
\end{corollary}

\begin{proof}
If a random variable $X\ge0$ satisfies $\PP\{X>ts\}\le14e^{-t/4}$ for all $t\ge0$,
then $(\E X^p)^{1/p}\le4\cdot14^{1/p}\,\Gamma(p+1)^{1/p}s\le56\,p\,s$ for $p\ge1$,
as at the end of the proof of Theorem~\ref{thm:exp-tails}. In the proof of
Theorem~\ref{thm:sobolev-upper}, replace Corollary~\ref{cor:kernel-metric} by
Theorem~\ref{thm:exp-tails}: the same computation bounds $R_L$ by
$C\,r_n(\alpha,d)$. Corollaries~\ref{cor:holder-high} and~\ref{cor:kernels} and
the case $\cF=\Hball_\alpha(M)$ of Corollary~\ref{cor:sharp}(i) were deduced from
Theorem~\ref{thm:sobolev-upper} by inclusions between classes; the cases
$\cF=\Bball_\alpha(M)$ and $\Cball_\alpha(M)$ of Corollary~\ref{cor:sharp}(i)
rest on Theorem~\ref{thm:besov-upper}; and Corollary~\ref{cor:sharp}(iii)
follows from (i) by $\varrho_n(\cF)\le\|\nu_n-G\|_\cF$. The proof of
Theorem~\ref{thm:besov-upper} used only the bounds \eqref{eq:levelwise} and
Minkowski's inequality in $L^2(\PP)$. The node errors $\eps_Q$, their
decomposition $\eps_Q=A_Q+B_Q$ and the filtration $(\mathcal F_k)$ do not depend
on $\beta\in\{\alpha_0,\alpha_1\}$; only $a_Q$ and $u_Q$ are computed in
$\cH=H^\beta$. Steps~1 and~2 of the proof of Theorem~\ref{thm:exp-tails},
applied to the subset $\cT'=\cA_\ell$ of the nodes of generation $\ell$, for
which $\sum_{Q\in\cA_\ell}a_Q^2\le2^\ell\omega_{\ell,\beta}^2/(4n)$, and
Steps~3 and~4 of that proof, carried out in $H^\beta$, show that $\|\Lambda_\ell\|_{H^{-\beta}}$, $\|\Lambda'\|_{H^{-\beta}}$ and
$\|\Lambda''\|_{H^{-\beta}}$ have exponential tails at the scales
$(2^\ell\omega_{\ell,\beta}^2/n)^{1/2}$ and $\omega_{L,\beta}$; here $\Lambda''$ is
identified with $\bD_3^{(\beta)}$ as in Step~2 of the proof of
Theorem~\ref{thm:besov-upper}. Hence, for $p\ge1$,
\begin{align}
  \bigl(\E\,\|\Lambda_\ell\|_{H^{-\beta}}^p\bigr)^{1/p}\le C\,p\,\Bigl(\frac{2^\ell\omega_{\ell,\beta}^2}n\Bigr)^{1/2},
  \quad
  \bigl(\E\,\|\Lambda'\|_{H^{-\beta}}^p\bigr)^{1/p}+\bigl(\E\,\|\Lambda''\|_{H^{-\beta}}^p\bigr)^{1/p}
  \le C\,p\,\omega_{L,\beta},\notag
\end{align}
with an absolute constant $C$, and Step~3 of the proof of
Theorem~\ref{thm:besov-upper} goes through with Minkowski's inequality in
$L^p(\PP)$. If $(\E\,\xi^p)^{1/p}\le C'pMr$ for all $p\ge1$, then
for $t\ge e$ Markov's inequality with $p=t/e$ gives
$\PP\{\xi>tC'Mr\}\le(p/t)^p=e^{-t/e}$, and for $t<e$ the bound $e^{1-t/e}$
exceeds $1$. For the Wasserstein distances,
$W_q(\mathcal L_n,\gamma)\le(\E\|\nu_n-G\|_{H^{-\alpha}}^q)^{1/q}$ for the dyadic
coupling, and $W_q\ge W_1$.
\end{proof}

\subsection{Regime diagnosis and other coupling bounds}

\begin{proposition}[RMS comparison conditional on Ruan's theorem]
\label{prop:ruan-weighted}\label{rem:ruan}
Assume \textup{(D)} and the finite-dimensional weighted coupling statement
of \cite[Theorem~2.1]{Ruan2026}, reproduced as \eqref{eq:ruan-input}.
For each $n\ge2$ and $\alpha>d/2$ there is a coupling of an exact
$P^{\otimes n}$ sample and a $P$-bridge such that
\[
 (\E\|\nu_n-G\|_{H^{-\alpha}}^2)^{1/2}
 \le C\begin{cases}
 n^{1/2-\alpha/d},&d/2<\alpha<d,\\
 n^{-1/2}\log(en),&\alpha=d,\\
 n^{-1/2},&\alpha>d.
 \end{cases}
\]
For $\alpha\ne d$ the same RMS rates hold over the full
$\Bball_\alpha(M)$ and $\Cball_\alpha(M)$, multiplied by $M$; one can
choose a coupling valid for all three balls at the given $\alpha$.
The constant depends only on $d,\alpha,p_0,p_1$ and the constant in the
external theorem. No same-construction tail or sequential statement is
part of this proposition.
\end{proposition}

\begin{proof}
Appendix~\ref{app:weighted} gives the full implication. Boundary wavelets
remove the constant mode, preserve a uniform covariance lower bound under
\textup{(D)}, and allow the weighted theorem to be applied to all low
levels in one coupling. Conditional distributions then restore the full
labelled sample and the complete bridge. A geometric sum of the weighted
low levels, plus the high-level variance tail, gives the displayed rates.
\end{proof}

Together with Theorem~\ref{thm:lower} and Proposition~\ref{prop:floor},
Proposition~\ref{prop:ruan-weighted} identifies the noncritical RMS optimum
conditionally on its external input. For $\alpha<d$ the positivity bound
also gives the corresponding $W_1$ lower bound in the Sobolev Hilbert
setting. For $\alpha>d$ we use only the proved RMS/$W_2$ skewness floor;
no $W_1$ lower bound follows from Proposition~\ref{prop:floor} alone.
This comparison gives the exact noncritical powers without an
$n^\epsilon$ loss and without requiring a smooth density.

The Sobolev three-constraint rates are collected in
Table~\ref{tab:three-layer-phase}. Its genuine-sample upper bounds
retain the explicit dependence on Ruan's external theorem.

In dimension one, the Sobolev upper rates in Table~\ref{tab:phase} are
already derivable from the dyadic construction in Huang and Dudley
\cite[Sections~4--5]{HuangDudley2001}. Its normalized tent coefficients
are orthogonal in probability and have variance bounded by
$C\min(n^{-1},h)$ at an interval of probability length $h=2^{-j}$.
The derivative of the corresponding physical tent has squared
$H^{-\alpha}$ norm at most $Ch^{2\gamma-1}$, with $\gamma=\alpha$ for
$1/2<\alpha<1$, $\gamma=1$ for $\alpha=1$, and any
$1<\gamma<\min(\alpha,3/2)$ for $\alpha>1$. Summing the $2^j$ intervals
per level gives
\[
 C\sum_{j\ge0}\min(n^{-1},2^{-j})2^{-j(2\gamma-2)},
\]
which is respectively $O(n^{1-2\alpha})$, $O(n^{-1}\log n)$ and
$O(n^{-1})$. The details connecting these norms to the old construction
are given in Appendix~\ref{app:huang}. This attribution concerns the
RMS rate table, not an assertion that a whole critical ball is Donsker.

\begin{proposition}[saturation of the specified tree]
\label{prop:tree-saturation}\label{rem:saturation}
Let $P$ be uniform on $[0,1]^d$, let $d\ge3$, and use the longest-side
median tree of Lemma~\ref{lem:scheme} with
$L=\lceil\log_2n\rceil$, $n\ge2$. For every $\alpha>d/2$, the internal
term in \eqref{eq:identity}, computed for $H^\alpha$, is at least
$c_{d,\alpha}n^{-2/d}$. In particular, for $\alpha>1+d/2$ this coupling
has RMS error of exact order $n^{-1/d}$. The assertion is about this
coupling, not about the optimum over couplings.
\end{proposition}

\begin{proof}
For an internal node $Q$ at level $\ell<L$, put $\lambda=nP(Q)$.
Then $\lambda>1$ and $2N_{Q'}-N_Q$ is integer, so
\[
 \eps_Q^2\ge\operatorname{dist}(\sqrt\lambda Z_Q,\Z)^2
 \ge\pi^{-2}\sin^2(\pi\sqrt\lambda Z_Q).
\]
The Gaussian characteristic function gives
\begin{equation}\label{eq:node-lattice-floor}
 \E\eps_Q^2\ge\frac{1-e^{-2\pi^2\lambda}}{2\pi^2}
 \ge\frac{1-e^{-2\pi^2}}{2\pi^2}=:c_0>0.
\end{equation}
No independence between the count and $Z_Q$ is needed for the first
inequality.

Every split is at the midpoint of a longest side, whose length at level
$\ell$ is $s=2^{-\lfloor\ell/d\rfloor}$. If it is coordinate $j$, choose
$f_j\in C_c^\infty(\R^d)$ equal to $x_j$ near the cube, and put
$A=\max_j\|f_j\|_{H^\alpha}<\infty$. The two child conditional means
of $f_j$ differ in absolute value by $s/2$. The reproducing property
therefore gives
\[
 \frac{\kappa(Q)}{P(Q)^2}
 =\left\|\frac{\fm_{P_{Q'}}-\fm_{P_{Q''}}}{2}\right\|_{H^\alpha}^2
 \ge\frac{s^2}{16A^2}\ge c_{d,\alpha}2^{-2\ell/d}.
\]
There are $2^\ell$ internal nodes at this level. Thus
\[
 \frac1n\sum_{Q\in\cT}\E\eps_Q^2\frac{\kappa(Q)}{P(Q)^2}
 \ge\frac c n\sum_{\ell=0}^{L-1}2^{\ell(1-2/d)}
 \ge c'n^{-2/d},
\]
where the last step uses $d>2$ and $n\le2^L<2n$.
The identity adds a nonnegative leaf term. For $\alpha>1+d/2$,
Theorem~\ref{thm:sobolev-upper} supplies the matching upper bound.
\end{proof}

At $\alpha=1+d/2$ the proposition gives an $n^{-1/d}$ lower bound for
the tree, while Table~\ref{tab:phase} gives
$n^{-1/d}\sqrt{\log n}$ as an upper bound. We do not identify its exact
endpoint order. Above that threshold the internal floor already prevents
an improvement by removing only the leaf variance. For
$1+d/2<\alpha<d$, and also in the very smooth regime, the conditional
comparison shows explicitly why a lower bound for this tree must not be
promoted to a lower bound for every coupling.
\section{Classical distribution-function benchmarks}\label{sec:orthants}

We turn to the classical problem: the uniform empirical process indexed by the
orthants $[0,t]=\prod_j[0,t_j]$, $t\in[0,1]^d$. For a finite measure $\mu$ on
$[0,1]^d$ write $F_\mu(t)=\mu([0,t])$, and let $\lambda(t)=t_1\cdots t_d$. A
\emph{Brownian bridge} on $[0,1]^d$ is a centred Gaussian process $B$ with
continuous paths and covariance $\lambda(s\wedge t)-\lambda(s)\lambda(t)$; it can
be written $B(t)=W(t)-\lambda(t)W(\one)$ with a Brownian sheet $W$, where
$\one=(1,\dots,1)$. For $x=(x_1,\dots,x_n)\in([0,1]^d)^n$ let
\begin{align}
  D_x(t)=\#\{i\le n:\ x_i\le t\}-n\lambda(t)=n\,(F_{\mu_x}-\lambda)(t),\qquad
  \mu_x=\frac1n\sum_{i=1}^n\delta_{x_i}.\notag
\end{align}
The error of a coupling of the uniform empirical process
$\alpha_n=n^{-1/2}D_X$ with a Brownian bridge $B_n$ is
$\sqrt n\,\|\alpha_n-B_n\|=\|D_X-\sqrt n\,B_n\|$, in the norm of $L^2([0,1]^d)$ or
in the supremum norm. We use these count units throughout this section; dividing any displayed
error rate here by $\sqrt n$ gives the normalized empirical-process rate.
The lower bounds below isolate either layer~\textup{(I)} (arbitrary
probability measures) or layer~\textup{(II)} (free equal-weight labels), as
indicated in each theorem: integrated $L^2$ in $d\ge2$ and one-dimensional
monotonicity act at layer~\textup{(I)}, whereas our multivariate supremum-norm
counting bound uses layer~\textup{(II)}. Classical distribution-function
constructions originate in \cite{KMT1975,Tusnady1977,Massart1989}; our goal
here is to compare these feasible-set obstructions rather than to survey all
available upper constructions.

\subsection{An \texorpdfstring{$L^2$}{L2} bound valid for all probability measures}

The $L^2$ distance is the supremum of $|\int g\,(\,\cdot\,)|$ over $\|g\|_2\le1$, and
$\int g\,F_\mu=\mu(f_g)$ with $f_g(x)=\int_{[x,\one]}g(t)\,dt$. So the $L^2$ problem
for orthants is the problem of Section~\ref{sec:positivity} for the class
$\{f_g:\|g\|_2\le1\}$, the unit ball of a space of functions of dominating mixed
smoothness one, and inequality \eqref{eq:barrier-P} can be used. The test
functions are signed sums of products of tent functions; the signs are chosen by
the Gaussian process, within a set of sign patterns for which the sum has small
oscillation.

\begin{theorem}[$L^2$ lower bound for all probability measures]\label{thm:orthantL2}
Let $d\ge2$. There are constants $c_d>0$ and $n_d$ such that for every $n\ge n_d$
and every Brownian bridge $B$ on $[0,1]^d$ there is an event $\Omega_n$,
measurable with respect to $B$, with $\PP(\Omega_n)\ge1-3e^{-n/51}$, on which
\begin{align}
  \bigl\|n\,(F_\mu-\lambda)-\sqrt n\,B\bigr\|_{L^2([0,1]^d)}\ \ge\ c_d\,(\log n)^{d-3/2}
  \notag\\\text{for every probability measure $\mu$ on }[0,1]^d. \label{eq:orthantL2}
\end{align}
In particular, for every coupling of the uniform empirical process with a
Brownian bridge,
\begin{align}
  \PP\Bigl\{\sqrt n\,\|\alpha_n-B_n\|_\infty\ge\sqrt n\,\|\alpha_n-B_n\|_{L^2}
  \ge c_d\,(\log n)^{d-3/2}\Bigr\}\ge1-3e^{-n/51}.\notag
\end{align}
\end{theorem}

The proof, given in Appendix~\ref{app:haar}, selects a signed sum of
hyperbolic Haar functions. Its integral against a distribution function
is the integral of a sum of tent functions against the underlying measure.
A large family of signs keeps this latter function uniformly small, while
the Gaussian process chooses signs yielding a large pairing. Positivity
then controls every probability measure with the same witness.
The order itself also follows from prior entropy and small-ball estimates;
see Remark~\ref{rem:entropy} and Appendix~\ref{app:entropy}.

\begin{remark}[relation to Roth's method]\label{rem:roth}
In Roth's proof \cite{Roth1954} that every $n$-point set has $L^2$
discrepancy at least $c(\log n)^{(d-1)/2}$, the test function is
$\sum_R\epsilon_Rh_R$ over the dyadic boxes of one volume; there the volume is
about $1/n$, here it is $2^{-m}$, of order $(\log n)^{d-2}/n$. There the signs are chosen so that
$\epsilon_Rh_R$ correlates with the discrepancy function on the boxes that contain
no point. Here the roles are exchanged: the signs follow the Gaussian process,
and the measure enters only through the bound $2n\|\Psi_\epsilon\|_\infty$ for a
probability measure. This is why the conclusion holds for all probability
measures and why the exponent is $d-\frac32$ rather than $\frac{d-1}2$: the
Gaussian part contributes $\sqrt{K S_m}$ with $K$ allowed to be as large as
$S_m/m$.
\end{remark}

\subsection{The supremum norm: a bound for point configurations}

For the supremum norm, the preceding Haar argument gives the bound
\eqref{eq:orthantL2}. For configurations of exactly $n$ equal-weight
labels, with repetitions allowed, there is another route: their
discrepancy functions on the grid of mesh $n^{-3}$ take at most
$e^{O(n\log n)}$ different values. A union bound and Anderson's inequality
reduce approximation by these profiles to a Brownian-sheet small-ball
estimate. We
say that the hypothesis $\SB(d,\beta)$ holds if there are $\kappa>0$ and
$\eps_0\in(0,1)$ with
\begin{align}
  -\log\PP\{\|W\|_\infty\le\eps\}\ge\kappa\,\eps^{-2}\bigl(\log(1/\eps)\bigr)^{\beta}
  \qquad\text{for all }0<\eps<\eps_0, \label{eq:SB}
\end{align}
where $W$ is the Brownian sheet on $[0,1]^d$.

\begin{theorem}[supremum norm, point configurations]\label{thm:orthant-sup}
Let $d\ge2$ and $\beta\ge1$, and assume $\SB(d,\beta)$. There are $c>0$ and $n_0$,
depending only on $d$, $\beta$ and the constants $\kappa,\eps_0$ of \eqref{eq:SB},
such that for all $n\ge n_0$ and every Brownian bridge $B$ on $[0,1]^d$ there is
an event $E_n$, measurable with respect to $B$, with $\PP(E_n)\le e^{-n\log n}$,
outside which
\begin{align}
  \max_{t\in\Gamma_n}\bigl|D_x(t)-\sqrt n\,B(t)\bigr|>c\,(\log n)^{(\beta-1)/2}
  \qquad\text{for every }x\in([0,1]^d)^n,\notag
\end{align}
where $\Gamma_n=\{0,n^{-3},2n^{-3},\dots,1\}^d$. In particular
$\PP\{\sqrt n\,\|\alpha_n-B_n\|_\infty\le c(\log n)^{(\beta-1)/2}\}\le e^{-n\log n}$ for
every coupling.
\end{theorem}

The proof, by counting and Anderson's inequality, is given in
Appendix~\ref{app:counting}. The hypothesis is known in the following cases.

\begin{itemize}
\item $\SB(d,2d-2)$ holds for every $d\ge2$. It follows from
  $\|W\|_\infty\ge\|W\|_{L^2}$ and the classical estimate
  $-\log\PP\{\|W\|_{L^2}\le\eps\}\ge\kappa_d\,\eps^{-2}(\log(1/\eps))^{2d-2}$ of
  Cs\'aki \cite{Csaki1982}; see also \cite{LiShao2001}. This gives the exponent
  $d-\frac32$ for point configurations in the supremum norm.
\item $\SB(2,3)$ holds by Talagrand's theorem \cite{Talagrand1994}. The
  resulting bound $c\log n$ is of the same order as the one-dimensional bound.
\item For $d\ge3$, Bilyk, Lacey and Vagharshakyan \cite{BLV2008} proved
  $\SB(d,2d-2+\eta)$ for some $\eta=\eta(d)>0$ (in our normalisation of the
  exponent). This gives the exponent
  $d-\frac32+\frac{\eta}2$, slightly more than Theorem~\ref{thm:orthantL2}.
\end{itemize}
If the stronger input $\SB(d,2d-1)$ is available, the conclusion is
$c(\log n)^{d-1}$. That statement is conditional on the indicated
small-ball estimate; it is not needed for any other theorem in this paper.

\begin{remark}[positivity versus discreteness]\label{rem:discrete}
Theorem~\ref{thm:orthantL2} holds for all probability measures, while the proof
of Theorem~\ref{thm:orthant-sup} uses that $\mu$ is an $n$-point measure with
equal weights. For such measures the order $(\log n)^{d-3/2}$ does not require
the argument of Theorem~\ref{thm:orthantL2}: in the supremum norm it follows
from Theorem~\ref{thm:orthant-sup} and Cs\'aki's estimate, as noted above, and
the counting argument can also be carried out in $L^2$, which gives
$\|D_x-\sqrt n\,B\|_{L^2}\ge c(\log n)^{d-3/2}$ for all $x$ outside an event of
probability $e^{-n\log n}$. Indeed, rounding the points to $\Gamma_n$ changes $D_x$
by at most $\sqrt{d/n}$ in $L^2$: each orthant indicator changes on a set of volume at most $d n^{-3}$, and the triangle inequality gives $n\sqrt{d n^{-3}}=\sqrt{d/n}$; the inequality
$\PP\{\|B-v\|_{L^2}\le r\}\le\PP\{\|B\|_{L^2}\le r\}$ follows from
Lemma~\ref{lem:anderson}, applied to finitely many coefficients of $B$ in an
orthonormal basis of $L^2([0,1]^d)$, by monotone convergence; and Cs\'aki's
estimate for the Brownian sheet $W$ transfers to $B$, because
$W=B+\lambda\,W(\one)$ with $W(\one)$ independent of $B$, so that
$\PP\{\|B\|_{L^2}\le\eps\}\le\PP\{\|W\|_{L^2}\le2\eps\}/
\PP\{|W(\one)|\,\|\lambda\|_{L^2}\le\eps\}$. What Theorem~\ref{thm:orthantL2} adds is
a self-contained proof with an explicit witness function, which uses
neither an entropy bound nor a small-ball estimate; the validity for every
probability measure can also be reached by a covering argument in $L^2$
(Remark~\ref{rem:entropy}). The constants in both theorems
are not optimized. These arguments do not determine whether
$\min_{\mu\in\cP}\|n(F_\mu-\lambda)-\sqrt n\,B\|_\infty$ is of smaller order than
$(\log n)^{d-1}$. Theorem~\ref{thm:orthant-sup} cannot give an exponent larger
than $d-1$: by the upper bound
$-\log\PP\{\|W\|_\infty\le\eps\}\le C\eps^{-2}(\log(1/\eps))^{2d-1}$ of
\cite{DKLL1999}, the hypothesis $\SB(d,\beta)$ fails for $\beta>2d-1$. The
argument of Theorem~\ref{thm:orthantL2} uses the Haar coefficients of $B$ at a
single volume scale $2^{-m}\approx(\log n)^{d-2}/n$ only.
\end{remark}

\begin{remark}[the $L^2$ bound and metric entropy]\label{rem:entropy}
Blei, Gao and Li \cite[Theorem~1.1]{BleiGaoLi2007} give the entropy estimate
\[
 \log N(\eps,\mathcal D_d,L^2)
 \le C_d\eps^{-1}(\log(1/\eps))^{d-1/2},
\]
where $\mathcal D_d$ is the class of distribution functions on the cube.
Together with Brownian-sheet $L^2$ small balls and Anderson's inequality,
this implies the same all-measure rate as Theorem~\ref{thm:orthantL2}, with
exceptional probability $e^{-c_dn\log n}$. Appendix~\ref{app:entropy}
gives the derivation, including the passage from absolutely continuous
distributions to all probability measures and the bridge correction.
Thus the Haar proof supplies a self-contained explicit witness; the
all-measure rate is also derivable from these earlier results.
\end{remark}
\subsection{One-dimensional monotonicity and the constant \texorpdfstring{$1/4$}{1/4}}\label{sec:dim1}

The KMT theorem \cite{KMT1975} gives the count-scale order $\log n$.
Here the question is the constant forced by monotonicity. The value $1/4$
is derivable from the Gaussian increment law of Erd\H{o}s and R\'enyi
\cite[Section~4]{ErdosRenyi1970}: on intervals of length
$c\log n/n$, the maximal downward Gaussian increment has leading size
$\sqrt{2c}\log n$, while the deterministic increase is $c\log n$.
Monotonicity costs half their difference, and
$\max_{c>0}(\sqrt{2c}-c)/2=1/4$. We give a direct finite-sample bridge
argument with summable exceptional probabilities, so it applies to
arbitrary bridge sequences on a common probability space. The relaxed
upper bound uses the classical isotone projection principle
\cite{Ubhaya1974}. Neither statement supplies a genuine-sample upper
coupling with leading constant $1/4$.

Let $B$ be a Brownian bridge on $[0,1]$, $\lambda(t)=t$ and
$y_n(t)=nt+\sqrt n\,B(t)$. For a probability measure $\mu$ on $[0,1]$ with
distribution function $F_\mu(t)=\mu([0,t])$,
$n(F_\mu-\lambda)-\sqrt n\,B=nF_\mu-y_n$. In particular, if $F_n=F_{\mu_X}$ is the
empirical distribution function of a sample $X$ of size $n$ from the uniform
distribution, then $\alpha_n=\sqrt n\,(F_n-\lambda)$ is the uniform empirical
process of Section~\ref{sec:orthants} and $\sqrt n\,(\alpha_n-B)=nF_n-y_n$.

\begin{theorem}[constant $\frac14$]\label{thm:quarter}
Let $0<\delta<\frac14$ and let $n\ge3$ be such that $\log n\le2\delta\sqrt n$. For
every Brownian bridge $B$ on $[0,1]$ there is an event $\Omega_n$, measurable with
respect to $B$, with
\begin{align}
  \PP(\Omega_n)\ge1-\exp\Bigl(-\frac{n^{2\delta-\delta^2}}{8(\log n)^{3/2}}\Bigr)
  -2\exp\bigl(-\tfrac12(\log n)^2\bigr),\notag
\end{align}
on which
\begin{align}
  \sup_{0\le t\le1}\bigl|H(t)-nt-\sqrt n\,B(t)\bigr|\ \ge\ \bigl(\tfrac14-\delta\bigr)\log n
  \qquad\text{for every nondecreasing }H:[0,1]\to\R. \label{eq:quarter}
\end{align}
In particular, for every coupling of the uniform empirical process with a
Brownian bridge,
$\PP\{\sqrt n\,\|\alpha_n-B_n\|_\infty\ge(\frac14-\delta)\log n\}\to1$.
\end{theorem}

\begin{proof}
Let $h=\log n/(2n)$, $t_k=kh$ for $0\le k\le K_n:=\lfloor1/h\rfloor$, and
$\eta_k=-\sqrt n\,(B(t_k)-B(t_{k-1}))$. Let
$\Omega_n=\{\max_{1\le k\le K_n}\eta_k\ge(1-2\delta)\log n\}$. If $H$ is nondecreasing and
$\Delta=\sup_t|H(t)-y_n(t)|$, then for every $k$
\begin{align}
  2\Delta&\ge\bigl(H(t_k)-y_n(t_k)\bigr)-\bigl(H(t_{k-1})-y_n(t_{k-1})\bigr)
  \notag\\
  &\ge-\bigl(y_n(t_k)-y_n(t_{k-1})\bigr)=\eta_k-\tfrac12\log n,\notag
\end{align}
so on $\Omega_n$ we have $2\Delta\ge(\frac12-2\delta)\log n$, which is
\eqref{eq:quarter}.

To bound $\PP(\Omega_n^c)$ we may assume that $B(t)=W(t)-tW(1)$ for a Brownian
motion $W$. Then $\eta_k=\xi_k+\sqrt n\,h\,W(1)$, where
$\xi_k=-\sqrt n\,(W(t_k)-W(t_{k-1}))$ are independent centred normal variables with
variance $nh=\frac12\log n$. On the event $\{|W(1)|\le\log n\}$, whose complement
has probability at most $2\exp(-\frac12(\log n)^2)$, we have
$|\sqrt n\,h\,W(1)|\le(\log n)^2/(2\sqrt n)\le\delta\log n$ by the assumption on
$n$. Let $u=(1-\delta)\sqrt{2\log n}$. Since $n\ge3$ and $\delta<\frac14$ we have
$1\le u\le\sqrt{2\log n}$, hence $u/(1+u^2)\ge1/(2u)\ge1/(2\sqrt{2\log n})$; also
$e^{-u^2/2}=n^{-(1-\delta)^2}$ and $K_n\ge2n/\log n-1\ge n/\log n$. By the lower bound
$1-\Phi(u)\ge\frac{u}{1+u^2}\,(2\pi)^{-1/2}e^{-u^2/2}$,
\begin{align}
  \PP\Bigl\{\max_{1\le k\le K_n}\xi_k<(1-\delta)\log n\Bigr\}&=\Phi(u)^{K_n}
  \le\exp\bigl(-K_n(1-\Phi(u))\bigr)\notag\\
  &\le\exp\Bigl(-\frac{u\,n^{1-(1-\delta)^2}}{(1+u^2)\sqrt{2\pi}\,\log n}\Bigr)
  \le\exp\Bigl(-\frac{n^{2\delta-\delta^2}}{4\sqrt\pi\,(\log n)^{3/2}}\Bigr),\notag
\end{align}
and $4\sqrt\pi<8$. On the
intersection of the two events, $\max_k\eta_k\ge(1-2\delta)\log n$.
\end{proof}

Since the bound for $\PP(\Omega_n^c)$ is summable in $n$, the Borel--Cantelli
lemma gives an almost sure form, which applies also to a Poisson process.

\begin{corollary}[almost sure form]\label{cor:quarter-as}
\textup{(a)} Let $\alpha_n$ be the uniform empirical process of a sample of size
$n$ and $B_n$ a Brownian bridge, $n\ge1$, all defined on one probability space,
with an arbitrary joint distribution. Then
\begin{align}
  \liminf_{n\to\infty}\frac{\sqrt n}{\log n}\,\|\alpha_n-B_n\|_\infty\ \ge\ \frac14
  \qquad\text{almost surely.}\notag
\end{align}
\textup{(b)} Let $\Pi$ be a standard Poisson process and $W$ a standard Brownian
motion, defined on one probability space, with an arbitrary joint distribution.
Then
\begin{align}
  \liminf_{n\to\infty}\frac1{\log n}\sup_{0\le s\le n}\bigl|\Pi(s)-s-W(s)\bigr|\ \ge\
  \frac14\qquad\text{almost surely.}\notag
\end{align}
\end{corollary}

\begin{proof}
(a) The supremum $\|\alpha_n-B_n\|_\infty$ may be taken over the rational points
of $[0,1]$ and $t=1$, since $\alpha_n$ is right-continuous and $B_n$ is
continuous, so it is a random variable. Let $0<\delta<\frac14$.
Theorem~\ref{thm:quarter}, applied with $B=B_n$ for each large $n$, gives events
$\Omega_n=\Omega_n(\delta)$ whose complements have summable probabilities. By the
Borel--Cantelli lemma, almost surely $\Omega_n(\delta)$ occurs for all large $n$,
and then \eqref{eq:quarter} with $H=nF_n$ gives
$\sqrt n\,\|\alpha_n-B_n\|_\infty\ge(\frac14-\delta)\log n$. Let $\delta\downarrow0$
along a sequence. (b) Repeat the proof of Theorem~\ref{thm:quarter} with
$y_n(t)=nt+W(nt)$ and $H(t)=\Pi(nt)$, $0\le t\le1$. Now the variables
$\eta_k=-(W(nt_k)-W(nt_{k-1}))$, $k\le K_n$, are independent, centred and normal
with variance $nh=\frac12\log n$, like the $\xi_k$ there, and there is no term
with $W(1)$. Hence, outside an event of probability at most
$\exp(-n^{2\delta-\delta^2}/(8(\log n)^{3/2}))$, we have
$\max_k\eta_k\ge(1-\delta)\log n$ and so
$2\sup_{s\le n}|\Pi(s)-s-W(s)|\ge(\frac12-\delta)\log n$. Conclude as in (a).
\end{proof}

The proof of Corollary~\ref{cor:quarter-as} uses only that
$nF_n$ and $\Pi$ are nondecreasing; in particular, in (a) the samples need not be
the first $n$ terms of one sequence, and $nF_n$ may be replaced by arbitrary
nondecreasing random functions. In normalized Poisson notation,
$\Pi_n(t)=n^{-1/2}(\Pi(nt)-nt)$ and $W_n(t)=n^{-1/2}W(nt)$, $0\le t\le1$, so that
$\sqrt n\,\|\Pi_n-W_n\|_\infty=\sup_{s\le n}|\Pi(s)-s-W(s)|$.

The constant $\frac14$ is the exact constant of the relaxed problem, in which
the empirical distribution function is replaced by an arbitrary distribution
function:

\begin{proposition}[the relaxed distance in dimension one]\label{prop:relaxed1d}
Let
\begin{align}
  \varrho_n=\min_{\mu}\,\sup_{0\le t\le1}\bigl|n(F_\mu-\lambda)(t)-\sqrt n\,B(t)\bigr|,\notag
\end{align}
the minimum being over all probability measures $\mu$ on $[0,1]$. Then
\begin{align}
  \varrho_n=\max\Bigl\{\tfrac12\sup_{0\le s\le t\le1}\bigl(y_n(s)-y_n(t)\bigr),\
  \sup_{t}\bigl(-y_n(t)\bigr),\ \sup_t\bigl(y_n(t)-n\bigr)\Bigr\}, \label{eq:drawdown}
\end{align}
and $\varrho_n/\log n\to\frac14$ in probability as $n\to\infty$.
\end{proposition}

\begin{proof}
Write $y=y_n$; it is continuous with $y(0)=0$, $y(1)=n$. Let $D=\sup_{s\le t}(y(s)-y(t))$ and let
$\varrho^*$ be the right-hand side of \eqref{eq:drawdown}.

\emph{Lower bound.} Let $H=nF_\mu$, a nondecreasing function with values in
$[0,n]$, and $\Delta=\sup|H-y|$. For $s\le t$,
$y(s)-y(t)\le(y(s)-H(s))+(H(t)-y(t))\le2\Delta$; moreover
$-y(t)\le H(t)-y(t)\le\Delta$ and $y(t)-n\le y(t)-H(t)\le\Delta$. Hence
$\Delta\ge\varrho^*$.

\emph{Upper bound.} Let $M(t)=\sup_{s\le t}y(s)$ and $m(t)=\inf_{u\ge t}y(u)$. Both
are continuous and nondecreasing, $m\le y\le M$ and $M-m\le D$. Put
$H^*=\frac12(M+m)$ and $H=\min(\max(H^*,0),n)$. Then $|H^*-y|\le\frac12(M-m)\le\frac12D$.
If $H^*(t)<0$ then $H(t)=0$ and either $0\le y(t)\le y(t)-H^*(t)\le\frac12D$ or
$y(t)<0$ and $|H(t)-y(t)|=-y(t)$; similarly if $H^*(t)>n$. So
$\sup|H-y|\le\varrho^*$. The function $H$ is continuous and nondecreasing, with
$H(0)=0$ because $H^*(0)=\frac12\inf y\le0$, and $H(1)=n$ because
$H^*(1)=\frac12(\sup y+n)\ge n$. Hence $H=nF_\mu$ for a probability measure $\mu$ on
$[0,1]$. This proves \eqref{eq:drawdown}, and that the minimum is attained.

\emph{The limit.} By Theorem~\ref{thm:quarter},
$\PP\{\varrho_n\ge(\frac14-\delta)\log n\}\to1$ for every $\delta>0$. For the upper
bound fix $\delta\in(0,\frac12)$, represent $B(t)=W(t)-tW(1)$ and let
$\widetilde W(v)=\sqrt n\,W(v/n)$, a Brownian motion on $[0,n]$. On the event
$A=\{|W(1)|\le\delta\sqrt n\}$, for $0\le s\le t\le1$ and $a=ns$, $b=nt$,
\begin{align}
  y(s)-y(t)&=-\bigl(\widetilde W(b)-\widetilde W(a)\bigr)-(b-a)\Bigl(1-\frac{W(1)}{\sqrt n}\Bigr)
  \notag\\
  &\le-\bigl(\widetilde W(b)-\widetilde W(a)\bigr)-(1-\delta)(b-a). \label{eq:drift}
\end{align}
For an integer $0\le k<n$ let
$E_k=\sup_{b\ge k}\{-(\widetilde W(b)-\widetilde W(k))-(1-\delta)(b-k)\}$ (with
$\widetilde W$ extended to a Brownian motion on $[0,\infty)$) and
$O_k=\sup_{k\le a\le k+1}(\widetilde W(a)-\widetilde W(k))$. If $k\le a<k+1$ and
$b\ge a$, the right-hand side of \eqref{eq:drift} is at most $O_k+E_k+1$. For a Brownian motion $V$ and $a>0$, optional stopping of $\exp(2a(V_t-at))$ at the first hitting time of $x>0$, followed by truncation and passage to infinity, gives $\PP\{\sup_{t\ge0}(V_t-at)>x\}=e^{-2ax}$. Thus $E_k$ is exponentially distributed with parameter $2(1-\delta)$, and
$\PP\{O_k>x\}=2(1-\Phi(x))\le e^{-x^2/2}$. Hence, by the union bound over $k<n$,
with probability at least $1-\PP(A^c)-n^{-\delta}-n^{-1}$,
\begin{align}
  D\le\frac{1+\delta}{2(1-\delta)}\log n+2\sqrt{\log n}+1.\notag
\end{align}
Taking $s=0$ in \eqref{eq:drift}, $\sup_t(-y(t))\le E_0$ on $A$, so
$\PP\{\sup_t(-y(t))>\delta\log n\}\le\PP(A^c)+n^{-2\delta(1-\delta)}$; and
$\sup_t(y(t)-n)$ has the same law as $\sup_t(-y(t))$, because
$y(t)-n=-\bigl(n(1-t)+\sqrt n\,B'(1-t)\bigr)$ with $B'(t)=-B(1-t)$, and $B'$ is
again a Brownian bridge. Since $\PP(A^c)\le2e^{-\delta^2n/2}$,
\eqref{eq:drawdown} gives
$\PP\{\varrho_n\le(\frac{1+\delta}{4(1-\delta)}+\delta)\log n\}\to1$, and $\delta$
is arbitrary.
\end{proof}

\begin{remark}[the relaxed constant and the genuine-sample question]
\label{rem:quarter}
Without the two boundary terms, \eqref{eq:drawdown} is the classical
uniform isotone-approximation error: half the largest drawdown
\cite{Ubhaya1974}. The boundary terms impose that $H$ remain between
$0$ and $n$. The quantity in Proposition~\ref{prop:relaxed1d} is
$\sqrt n$ times the normalized relaxed distance for interval indicators.
Those indicators are not a convex class of continuous functions, so
Proposition~\ref{prop:duality} was not used to obtain the formula.

Theorem~\ref{thm:quarter} and Proposition~\ref{prop:relaxed1d} determine
what monotonicity alone can force at leading order. They do not determine
whether a genuine i.i.d. coupling can attain $1/4$. The classical
$1/6$ comparison in \cite[Section~4, Remark~2]{KMT1975} is a statement
in probability; related almost-sure lower bounds are developed in
\cite{Berthet2010}. The numerical value $1/4$ here is also derivable from
classical Gaussian increment laws \cite{ErdosRenyi1970}, whereas the
finite-sample theorem makes the arbitrary-coupling and arbitrary-sequence
quantifiers explicit.
\end{remark}
\section{Discussion}\label{sec:open}

The positivity barrier is a property of feasible measures before any
sampling law is imposed. The witnesses in Theorem~\ref{thm:lower} are
selected from a finite family by the bridge alone. On the resulting event,
choosing a measure with knowledge of the whole bridge gives no advantage
against that witness. In the window
$d/2<\alpha<\min(d,1+d/2)$ an exact independent sample attains the same
order, with every moment and a relative exponential tail. Positivity already
accounts for the rate throughout this window.

The identity in Theorem~\ref{thm:identity} explains why this conclusion has
a boundary for the particular coupling used here. Its internal coefficients
record count errors, weighted by conditional feature-mean differences;
its terminal terms record empirical and Gaussian within-cell variation.
For the uniform cube in dimension at least three, the internal
integer-versus-normal discrepancy alone forces saturation at $n^{-1/d}$
in sufficiently smooth Sobolev spaces. Removing terminal variation would
still leave this limitation.
For $d=3$ and $\alpha\in\{2.75,4\}$, each eightfold increase in $n$
over the four largest sample sizes in Table~\ref{tab:pb-e2} roughly
halves both the total RMS error and the RMS error from the internal
splits alone. A different coupling must change the
information matched by the tree or replace the construction. The
conditional comparison in Proposition~\ref{prop:ruan-weighted} illustrates
why tree saturation is not a universal lower bound.

The skewness floor has a different source. Theorem~\ref{thm:three-layer-sobolev}
now supplies the relaxed upper bounds that a lower-bound comparison alone
could not provide. For every $\alpha>d/2$, both the arbitrary-probability
relaxation and the free equal-weight pathwise infimum have RMS order
$n^{1/2-\alpha/d}$. When $\alpha>d$, this is $o(n^{-1/2})$, whereas the
third-moment argument gives a genuine-sample $W_2$ lower bound of order
$n^{-1/2}$. Conditional on Ruan's weighted finite-dimensional theorem, the
true-sample $W_2$ rate is exactly $n^{-1/2}$. This is the strict three-layer
separation: the first two constraints do not impose the i.i.d. joint law.
For the uniform law on $[0,1]$ with $\alpha=2$ and $n=4096$, the
estimated upper bound on the RMS error for free labels is
$1.70\times10^{-6}$, compared with a lower bound of $1.01\times10^{-4}$
for every coupling with an i.i.d.\ sample (Table~\ref{tab:pb-e1}).
At $\alpha=d$, both pathwise optima are of order $n^{-1/2}$, while the
available genuine-sample upper bound still has a logarithmic factor.
Proposition~\ref{prop:relaxed-tail} gives the separate fixed-multiple
Sobolev relaxation tail, with its upper bound restricted to sufficiently
large fixed multiples.

The CDF benchmarks distinguish the constraints in another way. In integrated
$L^2$, both the Haar argument and the entropy comparison apply to all
probability measures. In the discrete supremum argument the number of
rounded equal-weight configurations is essential. In dimension one, the
monotone relaxation has leading constant $1/4$, while the same number is
only a lower bound for genuine samples. A monotone projection does not
prescribe the joint law of independent uniform observations.

The critical point $\alpha=d/2$ is treated only through finite witnesses;
the new pathwise upper constructions require $\alpha>d/2$. At $\alpha=d$
the exact pathwise orders are determined, but the genuine-sample logarithmic
factor remains unresolved. Above the tree's matching window, the conditional
RMS comparison does not replace the same-construction moment and tail result.
The new positive-density and equal-weight constructions are Sobolev results;
their high-smoothness Besov and H\"older analogues are not asserted here. Finally,
neither fixed-$n$ couplings nor arbitrary-sequence lower bounds constitute
an upper construction of a single sequential Kiefer process. These are
limits of the present results, rather than assertions about the absence
of other approaches.

\begin{appendix}
\section{Embeddings between the smoothness classes}\label{app:aux}

This appendix proves the inclusions \eqref{eq:embeddings} used in
Theorem~\ref{thm:besov-upper} and Proposition~\ref{prop:floor}, together with
the high-smoothness embedding \eqref{eq:holder-in-sobolev} used in
Corollary~\ref{cor:holder-high}. Recall the Fourier-annulus blocks $\Delta_j$
and the norm $\|\cdot\|_{B^\alpha_{2,\infty}}$ of Section~\ref{ssec:besov};
by Plancherel's identity $\|\Delta_jf\|_2^2=(2\pi)^{-d}\int_{S_j}|\hat f|^2$.

\begin{lemma}\label{lem:embed}
Let $\alpha>0$.
\begin{enumerate}
\item[\textup{(a)}] If $0\le\alpha'<\alpha$ then
  $\|f\|_{H^{\alpha'}}\le\bigl(2^{\alpha'}/(1-4^{-(\alpha-\alpha')})\bigr)^{1/2}\|f\|_{B^\alpha_{2,\infty}}$.
\item[\textup{(b)}] $\|f\|_{B^\alpha_{2,\infty}}\le2^\alpha\|f\|_{H^\alpha}$.
\item[\textup{(c)}] Let $\alpha=k+\gamma$ with $k\in\N_0$, $\gamma\in(0,1]$, and let
  $f\in C^k(\R^d)$ have support in the ball $\{|x|\le\varrho\}$. Then
  $\|f\|_{B^\alpha_{2,\infty}}\le C\|f\|_{C^\alpha}$ with $C$ depending only on
  $d,\alpha,\varrho$.
\item[\textup{(d)}] Let $\chi\in C_c^\infty(\R^d)$. Then
  $\|\chi f\|_{C^\alpha}\le C_\chi'\|f\|_{C^\alpha}$ for all $f\in C^k(\R^d)$ with
  $\|f\|_{C^\alpha}<\infty$, with $C_\chi'$ depending only on $d,\alpha,\chi$.
\end{enumerate}
Consequently \eqref{eq:embeddings} holds, and for $\frac d2<\alpha'<\alpha$,
\begin{align}
  \{\chi f:\ f\in\Cball_\alpha(M)\}\subset\Bball_\alpha(C_\chi M)\subset\Hball_{\alpha'}(C'M),
  \label{eq:holder-in-sobolev}
\end{align}
with $C'$ depending only on $d,\alpha,\alpha',\chi$.
\end{lemma}

\begin{proof}
(a) Since $1+|\xi|^2\le2\cdot4^j$ on $S_j$,
\begin{align}
  \|f\|_{H^{\alpha'}}^2\le\sum_{j\ge0}(2\cdot4^j)^{\alpha'}\|\Delta_jf\|_2^2
  \le2^{\alpha'}\|f\|_{B^\alpha_{2,\infty}}^2\sum_{j\ge0}4^{-j(\alpha-\alpha')}.\notag
\end{align}

(b) $\|\Delta_0f\|_2\le\|f\|_2\le\|f\|_{H^\alpha}$, and for $j\ge1$, since
$|\xi|\ge2^{j-1}$ on $S_j$,
\begin{align}
  \|\Delta_jf\|_2^2\le4^{-(j-1)\alpha}(2\pi)^{-d}\int_{S_j}|\xi|^{2\alpha}|\hat f(\xi)|^2\,d\xi
  \le4^{-(j-1)\alpha}\|f\|_{H^\alpha}^2.\notag
\end{align}

(c) For $h\in\R^d$ let $(\delta_hg)(x)=g(x+h)-g(x)$ and $r=k+1$. For $g\in C^k$,
induction on $k$ gives
$\delta_h^kg(x)=\int_{[0,1]^k}D^kg\bigl(x+(s_1+\dots+s_k)h\bigr)[h,\dots,h]\,ds$, where
$D^kg(z)[h,\dots,h]=\sum_{|\beta|=k}\frac{k!}{\beta!}\partial^\beta g(z)h^\beta$.
Applying this to $g=\delta_hf$,
\begin{align}
  |\delta_h^rf(x)|&\le\sum_{|\beta|=k}\frac{k!}{\beta!}|h^\beta|\,
  \sup_z\bigl|\partial^\beta f(z+h)-\partial^\beta f(z)\bigr|\notag\\
  &\le\bigl(|h_1|+\dots+|h_d|\bigr)^k|h|^\gamma\|f\|_{C^\alpha}\le d^{k/2}|h|^{\alpha}\|f\|_{C^\alpha}.
  \label{eq:fd}
\end{align}
For $|h|\le1$ the function $\delta_h^rf$ is supported in $\{|x|\le\varrho+r\}$, so
$\|\delta_h^rf\|_2^2\le v_d(\varrho+r)^d\,d^k|h|^{2\alpha}\|f\|_{C^\alpha}^2$. On
the Fourier side $\widehat{\delta_h^rf}(\xi)=(e^{ih\cdot\xi}-1)^r\hat f(\xi)$ and
$|e^{i\theta}-1|^2=4\sin^2(\theta/2)$. Let $j\ge1$ and average over $h$ in the
ball $B_j=\{|h|\le2^{1-j}\}$; substituting $h=2^{1-j}v$,
\begin{align}
  \frac1{|B_j|}\int_{B_j}|e^{ih\cdot\xi}-1|^{2r}\,dh
  =\frac{4^r}{v_d}\int_{|v|\le1}\sin^{2r}\bigl(v\cdot2^{-j}\xi\bigr)\,dv=:A(2^{-j}\xi).\notag
\end{align}
The function $A$ is continuous and strictly positive on $\R^d\setminus\{0\}$, so
$c_r:=\min_{1/2\le|\eta|\le1}A(\eta)>0$, and $A(2^{-j}\xi)\ge c_r$ for $\xi\in S_j$.
By Plancherel's identity and Fubini's theorem,
\begin{align}
  \|\Delta_jf\|_2^2&\le\frac1{c_r}(2\pi)^{-d}\int A(2^{-j}\xi)|\hat f(\xi)|^2d\xi
  \notag\\
  &=\frac1{c_r|B_j|}\int_{B_j}\|\delta_h^rf\|_2^2\,dh
  \le\frac{v_d(\varrho+r)^dd^k}{c_r}\,4^{(1-j)\alpha}\|f\|_{C^\alpha}^2.\notag
\end{align}
Finally $\|\Delta_0f\|_2\le\|f\|_2\le(v_d\varrho^d)^{1/2}\|f\|_\infty$.

(d) We use two elementary facts for bounded functions $g,g'$ on $\R^d$ and
$\gamma\in(0,1]$, with $[g]_\gamma=\sup_{x\ne y}|g(x)-g(y)|/|x-y|^\gamma$:
$[gg']_\gamma\le\|g\|_\infty[g']_\gamma+[g]_\gamma\|g'\|_\infty$; and if $g$ is
continuously differentiable with bounded gradient, then
$[g]_\gamma\le2\|g\|_\infty+\||\nabla g|\|_\infty$ (consider $|x-y|\ge1$ and
$|x-y|<1$ separately). By the Leibniz rule, for $|\beta|\le k$,
$\partial^\beta(\chi f)=\sum_{\beta'\le\beta}\binom\beta{\beta'}\partial^{\beta'}\chi\,\partial^{\beta-\beta'}f$,
which gives the bound for the supremum norms. For $|\beta|=k$ each product
$\partial^{\beta'}\chi\,\partial^{\beta-\beta'}f$ has finite $[\cdot]_\gamma$ by the
two facts: the factor $\partial^{\beta'}\chi$ is smooth with bounded derivatives,
and $\partial^{\beta-\beta'}f$ is either of order $k$, with
$[\partial^{\beta-\beta'}f]_\gamma\le\|f\|_{C^\alpha}$, or of order less than $k$ and
continuously differentiable with gradient bounded by $\sqrt d\,\|f\|_{C^\alpha}$.

The inclusions \eqref{eq:embeddings} are (b), and (c) combined with (d), with
$\varrho$ the radius of a ball containing the support of $\chi$. The second
inclusion in \eqref{eq:holder-in-sobolev} is (a).
\end{proof}
\section{Moment and tail proofs}\label{app:moments}

This appendix proves Theorems~\ref{thm:moments} and~\ref{thm:exp-tails} from
Section~\ref{ssec:moments}. Although the identity \eqref{eq:identity} is
special to the second moment, the orthogonality behind it reflects a
Hilbert-valued martingale structure. We proceed in two stages: first, a
$2$-smoothness martingale inequality yields explicit bounds for all moments
with $(p+1)^{3/2}$ growth (Theorem~\ref{thm:moments}); second, exploiting the
conditional structure of the node errors through a hyperbolic-cosine
supermartingale sharpens the growth to linear in $p$ and produces the relative
exponential tail (Theorem~\ref{thm:exp-tails}). Martingale inequalities in
$2$-smooth Banach spaces go back to Pinelis \cite{Pinelis1994}, who also
showed that $L^p$ is $2$-smooth with constant $\sqrt{p-1}$; see also
\cite{Rio2009} for real-valued martingales. We include the short proof of the
Hilbert-space version needed here.

\begin{lemma}[a martingale inequality]\label{lem:mart-p}
Let $\cH$ be a separable Hilbert space, $2\le p<\infty$, let
$(\mathcal F_k)_{0\le k\le m}$ be a filtration and let $d_1,\dots,d_m$ be random
elements of $\cH$ with $\E\|d_k\|^p<\infty$ such that $d_k$ is
$\mathcal F_k$-measurable and $\E[d_k\,|\,\mathcal F_{k-1}]=0$. Then, with
$\|V\|_p=(\E\|V\|^p)^{1/p}$,
\begin{align}
  \Bigl\|\sum_{k=1}^md_k\Bigr\|_p^2\le(p-1)\sum_{k=1}^m\|d_k\|_p^2. \label{eq:mart-p}
\end{align}
\end{lemma}

\begin{proof}
By induction on $m$ it suffices to show that
$\|X+Y\|_p^2\le\|X\|_p^2+(p-1)\|Y\|_p^2$ whenever $X$ and $Y$ are random elements
of $\cH$ with finite $p$-th moments, $X$ is measurable with respect to a
$\sigma$-field $\mathcal F$, and $\E[Y|\mathcal F]=0$. If $X=0$ almost surely this
is clear. Otherwise $g(t)=\E\|X+tY\|^p$ is positive for $0\le t\le1$: if
$g(t)=0$, then $t>0$ and $Y=-X/t$ is $\mathcal F$-measurable, so
$Y=\E[Y|\mathcal F]=0$ and $X=0$. The function $x\mapsto\|x\|^p$ is twice
continuously differentiable on $\cH$, and if $x+ty\ne0$ the second derivative of
$t\mapsto\|x+ty\|^p$ is
\begin{align}
  p\|x+ty\|^{p-2}\|y\|^2+p(p-2)\|x+ty\|^{p-4}\langle x+ty,y\rangle^2
  \le p(p-1)\|x+ty\|^{p-2}\|y\|^2\notag
\end{align}
by the Cauchy--Schwarz inequality; if $x+ty=0$ it equals $2\|y\|^2$ for $p=2$
and $0$ for $p>2$, so the bound holds in all cases. For $0\le t\le1$ the first
and second derivatives of $t\mapsto\|X+tY\|^p$ are bounded by
$p(\|X\|+\|Y\|)^{p-1}\|Y\|$ and $p(p-1)(\|X\|+\|Y\|)^{p-2}\|Y\|^2$, which are
integrable by H\"older's inequality. By dominated convergence, $g$ is twice
differentiable on $[0,1]$, with
$g'(0)=p\,\E\bigl[\|X\|^{p-2}\langle X,Y\rangle\bigr]
=p\,\E\bigl[\|X\|^{p-2}\langle X,\E[Y|\mathcal F]\rangle\bigr]=0$ and
$g''(t)\le p(p-1)\,\E\bigl[\|X+tY\|^{p-2}\|Y\|^2\bigr]\le p(p-1)\,g(t)^{1-2/p}\|Y\|_p^2$.
The function $\phi=g^{2/p}$ therefore satisfies $\phi'(0)=0$ and, since $p\ge2$,
\begin{align}
  \phi''=\frac2p\Bigl(\frac2p-1\Bigr)g^{2/p-2}(g')^2+\frac2p\,g^{2/p-1}g''
  \le2(p-1)\|Y\|_p^2.\notag
\end{align}
Hence $\|X+Y\|_p^2=\phi(1)\le\phi(0)+(p-1)\|Y\|_p^2$.
\end{proof}

\begin{lemma}[square root of a binomial variable]\label{lem:sqrt-binomial}
Let $N$ be a binomial variable with parameters $m\ge1$ and
$\varpi\in(0,1]$, and let $\lambda=m\varpi$. Then for $u\ge0$,
\begin{align}
  \PP\bigl\{\sqrt N\ge\sqrt\lambda+u\bigr\}\le e^{-3u^2/2},\qquad
  \PP\bigl\{\sqrt N\le\sqrt\lambda-u\bigr\}\le e^{-u^2/2},\notag
\end{align}
and $\bigl(\E|\sqrt N-\sqrt\lambda|^p\bigr)^{1/p}\le\sqrt{2p}$ for every $p\ge2$.
\end{lemma}

\begin{proof}
Let $u>0$. The first event is $\{N-\lambda\ge y\}$ with $y=2u\sqrt\lambda+u^2$.
The variable $N-\lambda$ is a sum of $m$ independent centred variables bounded
above by $1$, with total variance at most $\lambda$, so by Bernstein's
inequality \BERNSTEINCITE{} the probability of this event is at most
$\exp\bigl(-y^2/(2(\lambda+y/3))\bigr)$; with $s=\sqrt\lambda/u$,
\begin{align}
  \frac{y^2}{2(\lambda+y/3)}=\frac{3(2s+1)^2}{6s^2+4s+2}\,u^2\ge\frac32\,u^2.\notag
\end{align}
The second event is empty if $u>\sqrt\lambda$. Otherwise it is
$\{N\le\lambda-y\}$ with $y=2u\sqrt\lambda-u^2\ge u\sqrt\lambda$. For $\theta\ge0$,
$\E e^{-\theta N}=\bigl(1-\varpi(1-e^{-\theta})\bigr)^m\le\exp\bigl(-\lambda(1-e^{-\theta})\bigr)
\le\exp(-\lambda\theta+\lambda\theta^2/2)$, and Markov's inequality with
$\theta=y/\lambda$ gives $\PP\{N\le\lambda-y\}\le e^{-y^2/(2\lambda)}\le e^{-u^2/2}$.
Finally, for $p\ge2$, using $\Gamma(x+1)\le x^x$ for $x\ge1$,
\begin{align}
  \E|\sqrt N-\sqrt\lambda|^p\le\int_0^\infty pu^{p-1}\bigl(e^{-3u^2/2}+e^{-u^2/2}\bigr)du
  \le2\cdot2^{p/2}\,\Gamma\Bigl(\frac p2+1\Bigr)\le2\,p^{p/2},\notag
\end{align}
and $2^{1/p}\le\sqrt2$.
\end{proof}

\begin{lemma}[moments of the node errors]\label{lem:eps-p}
For $p\ge2$ and every $Q\in\cT$,
$\bigl(\E|\eps_Q|^p\bigr)^{1/p}\le\beta_p:=2+\frac p2+\sqrt2\,p$.
\end{lemma}

\begin{proof}
For $q\ge2$ a standard normal variable $Z$ satisfies
$\E|Z|^q=2^{q/2}\Gamma(\frac{q+1}2)/\sqrt\pi\le2^{q/2}\Gamma(\frac q2+1)\le q^{q/2}$.
As in the proof of Proposition~\ref{prop:construction}, $\eps_Q=A+B$ with
$A=2N_{Q'}-N_Q-\sqrt{N_Q}\,Z_Q$ and $B=\bigl(\sqrt{N_Q}-\sqrt{nP(Q)}\bigr)Z_Q$. By
\eqref{eq:tusnady}, $|A|\le2+\frac14Z_Q^2$, so
$(\E|A|^p)^{1/p}\le2+\frac14(\E|Z_Q|^{2p})^{1/p}\le2+\frac p2$. The count $N_Q$ is
binomial with parameters $n$ and $P(Q)$ and independent of $Z_Q$, so by
Lemma~\ref{lem:sqrt-binomial},
$(\E|B|^p)^{1/p}\le\sqrt{2p}\cdot\sqrt p$.
\end{proof}

\subsection{Proof of Theorem~\ref{thm:moments}}

\begin{proof}
It suffices to treat a finite right-hand side in \eqref{eq:moments};
otherwise that inequality is automatic. In particular, the leaf
diameter bound used below is finite.
We write the decomposition $\bD=\bD_1+\bD_2-\bD_3$ from the proof of
Theorem~\ref{thm:identity} as a sum of martingale differences. List the
internal nodes as $Q_1,\dots,Q_M$ so that every node comes after its ancestors.
For $M=0$ put $\mathcal F_0=\sigma(\pi)$. Otherwise put $\mathcal F_0=\{\varnothing,\Omega\}$. Let $\mathcal F_k$ be the $\sigma$-field generated by $Z_{Q_1},\dots,Z_{Q_k}$ for
$1\le k<M$, let $\mathcal F_M$ be generated by $(Z_Q)_{Q\in\cT}$ and $\pi$, let
$\mathcal F_{M+i}$ be generated by $\mathcal F_M$ and $X_1,\dots,X_i$ for
$1\le i\le n$, and let $\mathcal F_{M+n+1}=\mathcal E$. Put
\begin{align}
  d_k=\frac{\eps_{Q_k}}{\sqrt n}\,\frac{\fm_{h_{Q_k}P}}{P(Q_k)}\quad(k\le M),\qquad
  d_{M+i}=\frac{\xi_i}{\sqrt n}\quad(i\le n),\qquad d_{M+n+1}=-\bD_3.\notag
\end{align}
Each $d_k$ is $\mathcal F_k$-measurable. For $k\le M$ the count $N_{Q_k}$ is a
function of the variables $Z_S$ of the strict ancestors $S$ of $Q_k$, hence is
$\mathcal F_{k-1}$-measurable, while $Z_{Q_k}$ is independent of
$\mathcal F_{k-1}$; as in the proof of Proposition~\ref{prop:construction}(b),
$\E[\eps_{Q_k}|\mathcal F_{k-1}]=0$. For $1\le i\le n$, by
Proposition~\ref{prop:construction}(c), conditionally on $\mathcal F_M$ the point
$X_i$ is independent of $X_1,\dots,X_{i-1}$ and has law $P_{c(i)}$, so
$\E[\xi_i|\mathcal F_{M+i-1}]=\int K_x\,dP_{c(i)}(x)-\fm_{P_{c(i)}}=0$. Finally,
$\bD_3$ is centred and, by Proposition~\ref{prop:construction}(c), independent of
$\mathcal F_{M+n}$. Lemma~\ref{lem:mart-p} gives
\begin{align}
  \|\bD\|_p^2\le(p-1)\Bigl(\frac1n\sum_{Q\in\cT}\|\eps_Q\|_p^2\,
  \frac{\kappa(Q)}{P(Q)^2}+\frac1n\sum_{i=1}^n\|\xi_i\|_p^2+\|\bD_3\|_p^2\Bigr).\notag
\end{align}
By Lemma~\ref{lem:eps-p}, $\|\eps_Q\|_p\le\beta_p$. For $x\in Q\in\cA_L$,
$\|K_x-\fm_{P_Q}\|\le\int\|K_x-K_y\|\,dP_Q(y)\le\omega_L$, so $\|\xi_i\|\le\omega_L$.
With an orthonormal basis $(e_j)$ of $\cH$, $\|\bD_3\|^2=\sum_jG_j^2$, where
$G_j=G(e_j-\Pi_Le_j)$ is centred normal with variance
$\sigma_j^2=P[(e_j-\Pi_Le_j)^2]$ and $\sum_j\sigma_j^2=\tau_L$ (proof of
Theorem~\ref{thm:identity}). By Minkowski's inequality in $L^{p/2}(\PP)$ and the
bound $\E|Z|^p\le p^{p/2}$ from the proof of Lemma~\ref{lem:eps-p},
$\|\bD_3\|_p^2\le\sum_j(\E|G_j|^p)^{2/p}\le p\,\tau_L$.
This proves \eqref{eq:moments}. For \eqref{eq:moments-metric} we use
$\sum_{Q\in\cA_\ell}\kappa(Q)/P(Q)^2\le\frac14\,2^\ell\omega_\ell^2$ and
$\tau_L\le\frac12\omega_L^2$ from the proof of Corollary~\ref{cor:kernel-metric},
together with $\beta_p\le2(p+1)$, $(p-1)\beta_p^2/4\le(p+1)^3$ and
$(p-1)(1+p/2)\le(p+1)^3$. If $R_L=0$, then $\bD=0$ almost surely by
\eqref{eq:moments-metric}. Otherwise the tail bound follows from Markov's
inequality, $\PP\{\|\bD\|>tR_L\}\le\bigl((p+1)^{3/2}/t\bigr)^p$, with
$p+1=t^{2/3}/e$.
\end{proof}

The proof of Theorem~\ref{thm:moments} uses only the $L^p$ norms of the
martingale differences, and the growth $(p+1)^{3/2}$ of the constant comes from
the factor $(p-1)^{1/2}$ of Lemma~\ref{lem:mart-p} and from the moments of the
node errors, which grow linearly in $p$. For exponential tails our proof uses
the conditional structure of the node errors, through the following
exponential inequality.

\begin{lemma}[an exponential inequality]\label{lem:cosh}
Let $\cH$ be a separable Hilbert space, $\lambda>0$ and
$\varphi(y)=\cosh(\lambda\|y\|)$, $y\in\cH$.
\begin{enumerate}
\item[\textup{(a)}] For all $x,y\in\cH$,
  $\varphi(x+y)\le\varphi(x)\bigl(e^{\lambda\|y\|}-\lambda\|y\|\bigr)+\langle w_x,y\rangle$,
  where $w_x=\lambda\sinh(\lambda\|x\|)\,x/\|x\|$ for $x\ne0$ and $w_0=0$.
\item[\textup{(b)}] If $x,u\in\cH$, $\|u\|=1$, $\sigma\in\R$ and $Z$ is a
  standard normal variable, then $\E\,\varphi(x+\sigma Zu)\le\varphi(x)\,e^{\lambda^2\sigma^2/2}$.
\end{enumerate}
\end{lemma}

Part (a), applied conditionally, is the main step in the proof of the
exponential inequalities of Pinelis \cite{Pinelis1994} for martingales in
$2$-smooth Banach spaces.

\begin{proof}
The function $F(s)=\sum_{k\ge0}\lambda^{2k}s^k/(2k)!$ is entire and
$\varphi(y)=F(\|y\|^2)$, so $\varphi$ is infinitely differentiable on $\cH$. For
$y\ne0$, with $r=\|y\|$ and $\hat y=y/r$,
\begin{align}
  D\varphi(y)[h]&=\lambda\sinh(\lambda r)\langle\hat y,h\rangle,\notag\\
  D^2\varphi(y)[h,h]&=\lambda^2\cosh(\lambda r)\langle\hat y,h\rangle^2
  +\frac{\lambda\sinh(\lambda r)}r\bigl(\|h\|^2-\langle\hat y,h\rangle^2\bigr),\notag
\end{align}
and $\sinh s\le s\cosh s$ for $s\ge0$ gives
$0\le D^2\varphi(y)[h,h]\le\lambda^2\varphi(y)\|h\|^2$. This also holds for
$y=0$, where $D^2\varphi(0)[h,h]=2F'(0)\|h\|^2=\lambda^2\|h\|^2$.

(a) We have $D\varphi(x)[y]=\langle w_x,y\rangle$. Since
$\|x+ty\|\le\|x\|+t\|y\|$ and $\cosh(a+b)\le e^b\cosh a$ for $a,b\ge0$,
Taylor's formula gives
\begin{align}
  \varphi(x+y)\le\varphi(x)+\langle w_x,y\rangle
  +\varphi(x)\,\lambda^2\|y\|^2\int_0^1(1-t)\,e^{\lambda t\|y\|}\,dt,\notag
\end{align}
and the last term is $\varphi(x)(e^a-1-a)$ with $a=\lambda\|y\|$.

(b) Let $h(s)=\varphi(x+su)$ for $s\in\R$ and $H(t)=\E\,h(tZ)$ for $t\ge0$. Then
$0\le h''(s)=D^2\varphi(x+su)[u,u]\le\lambda^2h(s)$, and
$|h'(s)|\le\lambda\sinh(\lambda\|x+su\|)$, so $|h'(s)|+h''(s)\le(\lambda+\lambda^2)e^{\lambda(\|x\|+|s|)}$.
This justifies differentiation under the expectation and the Gaussian
integration by parts $\E[Zg(Z)]=\E\,g'(Z)$:
\begin{align}
  H'(t)=\E\bigl[Z\,h'(tZ)\bigr]=t\,\E\,h''(tZ)\le\lambda^2t\,H(t).\notag
\end{align}
Hence $H(t)\le H(0)e^{\lambda^2t^2/2}$ with $H(0)=\varphi(x)$, and
$\E\,\varphi(x+\sigma Zu)=H(|\sigma|)$ because $Z$ and $-Z$ have the same law.
\end{proof}

\subsection{Proof of Theorem~\ref{thm:exp-tails}}

\begin{proof}
We use the notation of the proofs of Theorems~\ref{thm:identity}
and~\ref{thm:moments}: $\bD=\bD_1+\bD_2-\bD_3$ represents $\nu_n-G$, the internal
nodes are listed as $Q_1,\dots,Q_M$, and $(\mathcal F_k)$ is the filtration
defined there. If $R_L=0$, then $\bD=0$ almost surely by
Theorem~\ref{thm:moments}; so let $0<R_L<\infty$. For $Q\in\cT$ let
$a_Q=\kappa(Q)^{1/2}/(\sqrt n\,P(Q))$, let $u_Q=\kappa(Q)^{-1/2}\fm_{h_QP}$ if
$\kappa(Q)>0$ and $u_Q=0$ otherwise, and let $\delta_Q=\sqrt{N_Q}-\sqrt{nP(Q)}$.
As in the proof of Lemma~\ref{lem:eps-p}, $\eps_Q=A_Q+B_Q$ with
$|A_Q|\le2+\frac14Z_Q^2$ and $B_Q=\delta_QZ_Q$, so $\bD_1=\bS^A+\bS^B$ with
\begin{align}
  \bS^A=\sum_{Q\in\cT}A_Q\,a_Q\,u_Q,\qquad \bS^B=\sum_{Q\in\cT}\delta_Q\,Z_Q\,a_Q\,u_Q.\notag
\end{align}
Let $b^2=\sum_{Q\in\cT}a_Q^2$ and $U=n^{-1}\sum_{\ell<L}2^\ell\omega_\ell^2$, so that
$R_L^2=U+\omega_L^2$; by the proof of Corollary~\ref{cor:kernel-metric},
$b^2\le U/4$ and $\tau_L\le\omega_L^2/2$. In each step
$\varphi(y)=\cosh(\lambda\|y\|)$ with a suitable $\lambda>0$, and we use
$\PP\{\|\bS\|>r\}\le2e^{-\lambda r}\,\E\,\varphi(\bS)$, which follows from
Markov's inequality and $\cosh s\ge e^s/2$. Note that $e^s-s\le e^{s^2}$ for
$s\ge0$: for $s\le1$, $e^s-s=1+\sum_{k\ge2}s^k/k!\le1+s^2$, and for $s\ge1$,
$e^s-s\le e^s\le e^{s^2}$.

\emph{Step 1: the terms $A_Q$.} The count $N_{Q_k}$ is
$\mathcal F_{k-1}$-measurable and $Z_{Q_k}$ is independent of $\mathcal F_{k-1}$,
so $\E[B_{Q_k}|\mathcal F_{k-1}]=0$, and $\E[A_{Q_k}|\mathcal F_{k-1}]=0$ because
$\E[\eps_{Q_k}|\mathcal F_{k-1}]=0$. Let $b>0$ (otherwise $\bS^A=\bS^B=0$) and
$\lambda=\theta/b$ with $0<\theta\le\frac12$. Put $y_k=A_{Q_k}a_{Q_k}u_{Q_k}$ and
$\bS^A_k=y_1+\dots+y_k$. We have $\|y_k\|\le a_{Q_k}(2+\frac14Z_{Q_k}^2)$ and
$\lambda a_{Q_k}\le\theta\le\frac12$; the functions $e^s-1-s$ and $(e^s-1-s)/s^2$
are increasing in $s\ge0$, and $\E\,e^{Z^2/8}=2/\sqrt3$. Hence
\begin{align}
  \E\bigl[e^{\lambda\|y_k\|}-1-\lambda\|y_k\|\,\big|\,\mathcal F_{k-1}\bigr]
  &\le4\lambda^2a_{Q_k}^2\,\E\bigl[e^{1+Z^2/8}-2-\tfrac18Z^2\bigr]
  \notag\\
  &=4\Bigl(\frac{2e}{\sqrt3}-\frac{17}8\Bigr)\lambda^2a_{Q_k}^2\le5\lambda^2a_{Q_k}^2,\notag
\end{align}
where $Z$ is standard normal. By Lemma~\ref{lem:cosh}(a) with $x=\bS^A_{k-1}$
and $y=y_k$, and since $\E[y_k|\mathcal F_{k-1}]=0$,
$\E[\varphi(\bS^A_k)|\mathcal F_{k-1}]\le\varphi(\bS^A_{k-1})(1+5\lambda^2a_{Q_k}^2)$;
here $|\langle w_x,y_k\rangle|\le\lambda\varphi(x)\|y_k\|$ and
$\E[\|y_k\|\,|\,\mathcal F_{k-1}]\le\frac94a_{Q_k}$, so all terms are integrable by
induction on $k$. Hence $\E\,\varphi(\bS^A)\le\exp(5\lambda^2b^2)$ and
\begin{align}
  \PP\{\|\bS^A\|>r\}\le2\exp\Bigl(5\theta^2-\frac{\theta r}b\Bigr),\qquad r\ge0.
  \label{eq:tail-A}
\end{align}

\emph{Step 2: the terms $B_Q$.} Let $\bS^B_k$ be the partial sums of $\bS^B$ in the
order $Q_1,\dots,Q_M$ and $V_k=\sum_{j\le k}a_{Q_j}^2\delta_{Q_j}^2$, which is
$\mathcal F_{k-1}$-measurable. If $\kappa(Q_k)=0$ the $k$-th term is $0$.
Otherwise it is $\sigma Z_{Q_k}u$ with $\sigma=a_{Q_k}\delta_{Q_k}$ and the unit
vector $u=u_{Q_k}$ $\mathcal F_{k-1}$-measurable and $Z_{Q_k}$ standard normal and
independent of $\mathcal F_{k-1}$, so by Lemma~\ref{lem:cosh}(b), applied for
fixed values of the $\mathcal F_{k-1}$-measurable variables (the substitution
rule for conditional expectations, which we also use in Steps~1 and~3), for
every $\lambda>0$,
$\E[\varphi(\bS^B_k)|\mathcal F_{k-1}]\le\varphi(\bS^B_{k-1})\exp(\lambda^2a_{Q_k}^2\delta_{Q_k}^2/2)$.
Thus $\exp(-\lambda^2V_k/2)\varphi(\bS^B_k)$ is a nonnegative supermartingale, and
$\E[\exp(-\lambda^2V/2)\varphi(\bS^B)]\le1$ with $V=V_M$. For $r,v>0$, this
variable is at least $\frac12e^{\lambda r-\lambda^2v/2}$ on the event
$\{\|\bS^B\|>r,\ V\le v\}$; with $\lambda=r/v$,
$\PP\{\|\bS^B\|>r,\ V\le v\}\le2e^{-r^2/(2v)}$. By Lemma~\ref{lem:sqrt-binomial},
$\PP\{|\delta_Q|\ge s\}\le2e^{-s^2/2}$, hence
$\E\,e^{\delta_Q^2/4}=1+\int_0^\infty\frac s2e^{s^2/4}\,\PP\{|\delta_Q|\ge s\}\,ds\le3$,
and by convexity of the exponential function
$\E\,e^{V/(4b^2)}\le\sum_{Q\in\cT}(a_Q^2/b^2)\,\E\,e^{\delta_Q^2/4}\le3$. So
$\PP\{V>v\}\le3e^{-v/(4b^2)}$, and the choice $v=\sqrt2\,b\,r$ gives
\begin{align}
  \PP\{\|\bS^B\|>r\}\le5\exp\Bigl(-\frac r{2\sqrt2\,b}\Bigr),\qquad r\ge0.
  \label{eq:tail-B}
\end{align}
Steps~1 and~2 apply without change to the sums over any subset $\cT'$ of
$\cT$, with $b^2$ replaced by $\sum_{Q\in\cT'}a_Q^2$.

\emph{Step 3: the term $\bD_2$.} Let $\omega_L>0$ (otherwise $\bD_2=\bD_3=0$). The
partial sums of $\bD_2=n^{-1/2}\sum_{i\le n}\xi_i$ form a martingale for
$(\mathcal F_{M+i})_{0\le i\le n}$ with $\|\xi_i\|\le\omega_L$ (proof of
Theorem~\ref{thm:moments}). By Lemma~\ref{lem:cosh}(a) and $e^s-s\le e^{s^2}$, each
step multiplies the conditional expectation of $\varphi$ by at most
$\exp(\lambda^2\omega_L^2/n)$, so $\E\,\varphi(\bD_2)\le e^{\lambda^2\omega_L^2}$, and
$\lambda=r/(2\omega_L^2)$ gives $\PP\{\|\bD_2\|>r\}\le2e^{-r^2/(4\omega_L^2)}$.

\emph{Step 4: the term $\bD_3$.} As in the proof of Theorem~\ref{thm:moments},
$\|\bD_3\|^2=\sum_jG_j^2$ with $G_j$ centred normal with variance $\sigma_j^2$ and
$\sum_j\sigma_j^2=\tau_L$. If $\tau_L=0$, then $\bD_3=0$ almost surely; let
$\tau_L>0$. By H\"older's inequality with the exponents $\tau_L/\sigma_j^2$ (for
finitely many $j$ with $\sigma_j>0$, whose reciprocals sum to at most $1$, which
suffices on a probability space; then monotone convergence) and
$\E\,e^{Z^2/4}=\sqrt2$,
$\E\exp(\|\bD_3\|^2/(4\tau_L))\le\prod_j\bigl(\E\exp(G_j^2/(4\sigma_j^2))\bigr)^{\sigma_j^2/\tau_L}=\sqrt2$.
Since $\tau_L\le\omega_L^2/2$, $\PP\{\|\bD_3\|>r\}\le\sqrt2\,e^{-r^2/(2\omega_L^2)}$.

\emph{Step 5: conclusion.} Let $s_1=U^{1/2}$ and $s_2=\omega_L$, so that
$s_1+s_2\le\sqrt2\,R_L$. If $\|\bD\|>tR_L$, then $\|\bS^A\|$ or $\|\bS^B\|$ exceeds
$ts_1/(2\sqrt2)$, or $\|\bD_2\|$ or $\|\bD_3\|$ exceeds $ts_2/(2\sqrt2)$. Since
$b\le s_1/2$, \eqref{eq:tail-A} with $\theta=\sqrt2/4$, \eqref{eq:tail-B} and
Steps~3 and~4 give
\begin{align}
  \PP\{\|\bD\|>tR_L\}&\le2e^{5/8-t/4}+5e^{-t/4}+2e^{-t^2/32}+\sqrt2\,e^{-t^2/16}\notag\\
  &\le\bigl(2e^{5/8}+5+2e^{1/2}+\sqrt2\,e^{1/4}\bigr)e^{-t/4},\notag
\end{align}
by $t^2/32\ge t/4-\frac12$ and $t^2/16\ge t/4-\frac14$; the constant is less than
$14$. Finally,
$\E\|\bD\|^p=\int_0^\infty pr^{p-1}\PP\{\|\bD\|>r\}\,dr\le14\,(4R_L)^p\,\Gamma(p+1)$,
and $\Gamma(p+1)\le p^p$, $14^{1/p}\le\sqrt{14}$ for $p\ge2$.
\end{proof}
\section{Explicit Haar witness for integrated distribution functions}\label{app:haar}

This appendix proves Theorem~\ref{thm:orthantL2} by constructing an explicit
bridge-measurable witness at a single dyadic box volume $2^{-m}$ of order
$(\log n)^{d-2}/n$. The argument has three ingredients: (i)~a biorthogonal
pairing between tensor tent functions $T_R$ and quarter-sign functions $U_R$
(Lemma~\ref{lem:tents}), which extracts an independent Gaussian component from
the Haar coefficients of the Brownian bridge; (ii)~an admissible sign family
$\mathcal S$ of cardinality at least $\frac12\,2^N$ whose signed tent sums
$\Psi_\epsilon$ stay uniformly small (Lemma~\ref{lem:signs}), bounding the
contribution of any probability measure via positivity; and (iii)~Gaussian
concentration of the bridge-selected maximum over $\mathcal S$.

\medskip
\noindent\textbf{Dyadic boxes, Haar functions, tents.} For a dyadic interval
$I=[a,a+2^{-s})$, $a\in2^{-s}\Z$, $s\ge0$, $I\subset[0,1)$, let $h_I$ be $+1$ on the left
half of $I$, $-1$ on the right half and $0$ elsewhere, and let
\begin{align}
  \mathrm{tent}_I(x)=\int_0^xh_I(t)\,dt,\qquad
  u_I=-\one_{I^{(1)}}+\one_{I^{(2)}}+\one_{I^{(3)}}-\one_{I^{(4)}},\notag
\end{align}
where $I^{(1)},\dots,I^{(4)}$ are the four consecutive dyadic quarters of $I$. The
function $\mathrm{tent}_I$ is nonnegative, supported on $I$, affine on each half of
$I$, with maximum $|I|/2$; and $\int_x^1h_I=-\mathrm{tent}_I(x)$. For an integer
$m\ge1$ let $\cR_m$ be the set of dyadic boxes $R=I_1\times\dots\times I_d$ of volume
$|R|=2^{-m}$. There are $S_m=\binom{m+d-1}{d-1}$ shapes
$(|I_1|,\dots,|I_d|)$ and $2^m$ boxes of each shape, so $N:=|\cR_m|=S_m2^m$. For
$R\in\cR_m$ put
\begin{align}
  h_R=\bigotimes_jh_{I_j},\qquad T_R=\bigotimes_j\mathrm{tent}_{I_j},\qquad
  U_R=\bigotimes_ju_{I_j}.\notag
\end{align}

\begin{lemma}\label{lem:tents}
Let $R,R'\in\cR_m$.
\begin{enumerate}
\item[\textup{(i)}] $\langle h_R,h_{R'}\rangle=\delta_{RR'}|R|$ and
  $\langle U_R,U_{R'}\rangle=\delta_{RR'}|R|$ in $L^2([0,1]^d)$, and $\int U_R=0$.
\item[\textup{(ii)}] $\langle T_R,U_{R'}\rangle=\delta_{RR'}\,8^{-d}|R|^2$.
\item[\textup{(iii)}] For every finite measure $\mu$ on $[0,1]^d$,
  $\int h_R(t)F_\mu(t)\,dt=(-1)^d\mu(T_R)$; in particular
  $\int h_R\lambda=(-1)^d\int T_R$.
\item[\textup{(iv)}] $0\le T_R\le2^{-d-m}$, and for every $x\in[0,1]^d$ at most
  $S_m$ of the numbers $T_R(x)$, $R\in\cR_m$, are nonzero. For every
  $\epsilon\in\{-1,1\}^{\cR_m}$ the function
  $\Psi_\epsilon=\sum_{R\in\cR_m}\epsilon_RT_R$ attains its maximum and its minimum
  over $[0,1]^d$ on the grid $\{0,2^{-m-1},2\cdot2^{-m-1},\dots,1\}^d$.
\end{enumerate}
\end{lemma}

\begin{proof}
One-dimensional facts. Let $I'\subsetneq I$ be dyadic intervals. Then $h_I$ is
constant on $I'$, so $\langle h_I,h_{I'}\rangle=0$. Next, $\int u_{I'}=0$ and
$u_{I'}$ is symmetric about the midpoint of $I'$; hence
$\int g\,u_{I'}=0$ for every function $g$ that is affine on $I'$, and for every
function that is antisymmetric about the midpoint of $I'$. If $|I'|\le|I|/4$ then
$u_I$ is constant on $I'$; if $|I'|=|I|/2$ then $u_I$ restricted to $I'$ is
antisymmetric about the midpoint of $I'$; in both cases
$\langle u_I,u_{I'}\rangle=0$. Since $\mathrm{tent}_I$ is affine on each half of $I$,
and $I'$ is contained in one half, $\langle\mathrm{tent}_I,u_{I'}\rangle=0$.
Finally $\|h_I\|_2^2=\|u_I\|_2^2=|I|$, $\int u_I=0$, and by scaling
$\langle\mathrm{tent}_I,u_I\rangle=|I|^2\bigl(-2\int_0^{1/4}x\,dx+2\int_{1/4}^{1/2}x\,dx\bigr)=|I|^2/8$.

(i), (ii). All three inner products factorise over the coordinates. If
$R\ne R'$ have the same shape, they are disjoint in some coordinate and the
inner products vanish. If they have different shapes, there is a coordinate $j$
with $|I'_j|<|I_j|$; then either $I_j\cap I'_j=\emptyset$ or $I'_j\subsetneq I_j$,
and the $j$th factor of each of $\langle h_R,h_{R'}\rangle$,
$\langle U_R,U_{R'}\rangle$ and $\langle T_R,U_{R'}\rangle$ vanishes by the
one-dimensional facts. (For $\langle T_R,U_{R'}\rangle$ it matters that the
coordinate is chosen with $I'_j$ the smaller interval, which is always
possible.) The diagonal values follow from the one-dimensional ones.

(iii) By Fubini's theorem,
$\int h_R(t)F_\mu(t)\,dt=\int\!\int\one\{x\le t\}h_R(t)\,dt\,d\mu(x)$, and
$\int_{[x,\one]}h_R=\prod_j\int_{x_j}^1h_{I_j}=(-1)^dT_R(x)$. For $\mu$ the Lebesgue
measure, $F_\mu=\lambda$.

(iv) The bound on $T_R$ is clear, and $T_R(x)\ne0$ only if $x$ is in the interior
of $R$; the boxes of a given shape are disjoint. Each $\mathrm{tent}_I$ with
$|I|\ge2^{-m}$ is affine on every interval $[k2^{-m-1},(k+1)2^{-m-1}]$. Hence on
every cell of the grid the function $\Psi_\epsilon$ is affine in each coordinate
separately, and such a function attains its extreme values over a box at
vertices.
\end{proof}

\noindent\textbf{Admissible signs.} Let
\begin{align}
  \Lambda_0=2^{-d-m}\sqrt{2S_m\bigl(d(m+2)\log2+\log4\bigr)},\qquad
  \mathcal S=\bigl\{\epsilon\in\{-1,1\}^{\cR_m}:\ \|\Psi_\epsilon\|_\infty\le\Lambda_0\bigr\}.
  \notag
\end{align}

\begin{lemma}\label{lem:signs}
The set $\mathcal S$ is symmetric, $\mathcal S=-\mathcal S$, and
$|\mathcal S|\ge\frac12\,2^{N}$. Consequently, if $\gamma=(\gamma_R)_{R\in\cR_m}$ is a
standard Gaussian vector and $M_{\mathcal S}(\gamma)=\max_{\epsilon\in\mathcal S}\langle\epsilon,\gamma\rangle$, then
\begin{align}
  \PP\bigl\{M_{\mathcal S}(\gamma)<\tfrac15N\bigr\}\le e^{-N/51}. \label{eq:Mfin}
\end{align}
\end{lemma}

\begin{proof}
Let $\epsilon$ be uniformly distributed on $\{-1,1\}^{\cR_m}$. For fixed $x$, by
Lemma~\ref{lem:tents}(iv), $\Psi_\epsilon(x)$ is a sum of at most $S_m$ independent
symmetric variables bounded by $2^{-d-m}$, and Hoeffding's inequality
\cite[Theorem~2.8]{BLM2013} gives
$\PP\{|\Psi_\epsilon(x)|>u\}\le2\exp(-u^2/(2S_m4^{-d-m}))$. The grid of
Lemma~\ref{lem:tents}(iv) has $(2^{m+1}+1)^d\le2^{d(m+2)}$ points, so
\begin{align}
  \PP\{\|\Psi_\epsilon\|_\infty>\Lambda_0\}
  \le2\cdot2^{d(m+2)}\exp\bigl(-\Lambda_0^2/(2S_m4^{-d-m})\bigr)=\tfrac12.\notag
\end{align}
This proves $|\mathcal S|\ge2^{N-1}$; the symmetry is obvious.

The vector of signs $(\mathrm{sgn}\,\gamma_R)_R$ is uniform on $\{-1,1\}^{\cR_m}$ and
independent of $(|\gamma_R|)_R$. Since $\mathcal S=-\mathcal S\ne\emptyset$ we have
$M_{\mathcal S}\ge0$, and $M_{\mathcal S}(\gamma)=\sum_R|\gamma_R|$ when
$\mathrm{sgn}\,\gamma\in\mathcal S$. Hence
$\E M_{\mathcal S}\ge\PP\{\mathrm{sgn}\,\gamma\in\mathcal S\}\,\E\sum_R|\gamma_R|\ge\frac12N\sqrt{2/\pi}>0.3989\,N$.
The function $M_{\mathcal S}$ is Lipschitz with constant $\sqrt N$ on $\R^{\cR_m}$,
so by the Gaussian concentration inequality \cite[Theorem~5.6]{BLM2013},
$\PP\{M_{\mathcal S}<\E M_{\mathcal S}-s\}\le e^{-s^2/(2N)}$; take $s=0.1989\,N$ and note
$0.1989^2/2>1/51$.
\end{proof}

\begin{proof}[Proof of Theorem~\ref{thm:orthantL2}]
\emph{Step 1: the Gaussian functionals.} Let $m\ge1$, to be chosen in Step~4, and
\begin{align}
  b_R=(-1)^d\int_{[0,1]^d}B(t)h_R(t)\,dt,\qquad R\in\cR_m.\notag
\end{align}
These are jointly Gaussian and centred, with covariance
$\E\,b_Rb_{R'}=\iint h_R(s)h_{R'}(t)\bigl(\lambda(s\wedge t)-\lambda(s)\lambda(t)\bigr)ds\,dt$.
Writing $\lambda(s\wedge t)=\int\one\{x\le s\}\one\{x\le t\}\,dx$ and using
$\int_{[x,\one]}h_R=(-1)^dT_R(x)$ as in the proof of Lemma~\ref{lem:tents}(iii), we
get $\E\,b_Rb_{R'}=\langle T_R,T_{R'}\rangle-\int T_R\int T_{R'}$. Therefore $(b_R)_R$ has the same
law as
\begin{align}
  \bigl(J(T_R)-J(1)\textstyle\int T_R\bigr)_{R\in\cR_m},\notag
\end{align}
where $J$ is an isonormal process on $L^2([0,1]^d)$. Events defined through
$(b_R)_R$ have the same probability in this representation, in which we now
work. By Lemma~\ref{lem:tents}(i),(ii) the orthogonal projection of $T_R$ on the
span of $\{U_{R'}:R'\in\cR_m\}$ is $8^{-d}|R|\,U_R$; write
$T_R=8^{-d}|R|\,U_R+T_R^\perp$. With $\gamma_R=|R|^{-1/2}J(U_R)$,
\begin{align}
  b_R=8^{-d}2^{-3m/2}\gamma_R+Y_R,\qquad
  Y_R=J(T_R^\perp)-J(1)\textstyle\int T_R. \label{eq:beta-decomp}
\end{align}
The $\gamma_R$ are independent standard normal, and since $T_R^\perp$ and $1$ are
orthogonal to all $U_{R'}$, the Gaussian family $(Y_R)_R$ is independent of
$(\gamma_R)_R$.

\emph{Step 2: the event.} Let
$M_b=\max_{\epsilon\in\mathcal S}\sum_R\epsilon_Rb_R$ and
\begin{align}
  \Omega_n=\Bigl\{M_b\ge\tfrac15\,8^{-d}2^{-3m/2}N-\sqrt n\,\Lambda_0\Bigr\}.\notag
\end{align}
Let $\epsilon^*=\epsilon^*(\gamma)\in\mathcal S$ be a maximiser of
$\langle\epsilon,\gamma\rangle$ over $\mathcal S$, chosen measurably. By
\eqref{eq:beta-decomp},
$M_b\ge8^{-d}2^{-3m/2}M_{\mathcal S}(\gamma)+\sum_R\epsilon^*_RY_R$. For a fixed
$\epsilon\in\mathcal S$ the variable $\sum_R\epsilon_RY_R=J(\Psi_\epsilon-\Pi_U\Psi_\epsilon)-J(1)\int\Psi_\epsilon$,
where $\Pi_U$ is the projection on the span of the $U_R$, is centred Gaussian with
variance
$\|\Psi_\epsilon-\Pi_U\Psi_\epsilon\|_2^2-(\int\Psi_\epsilon)^2\le\|\Psi_\epsilon\|_\infty^2\le\Lambda_0^2$
(we used $\langle\Psi_\epsilon-\Pi_U\Psi_\epsilon,1\rangle=\int\Psi_\epsilon$). Since
$(Y_R)$ is independent of $\gamma$, conditionally on $\gamma$ the variable
$\sum_R\epsilon^*_RY_R$ is centred Gaussian with variance at most $\Lambda_0^2$, so
$\PP\{|\sum_R\epsilon^*_RY_R|>\sqrt n\,\Lambda_0\}\le2e^{-n/2}$. With
\eqref{eq:Mfin},
\begin{align}
  \PP(\Omega_n^c)\le e^{-N/51}+2e^{-n/2}. \label{eq:orthant-prob}
\end{align}

\emph{Step 3: the deterministic inequality.} On $\Omega_n$ let $\epsilon\in\mathcal S$
attain $M_b$ and put $g=(-1)^d\sum_R\epsilon_Rh_R$. By
Lemma~\ref{lem:tents}(i), $\|g\|_2^2=N2^{-m}=S_m$. Let $\mu$ be a probability
measure on $[0,1]^d$. By Lemma~\ref{lem:tents}(iii),
\begin{align}
  \Bigl\langle\sqrt n\,B-n(F_\mu-\lambda),\,g\Bigr\rangle
  =\sqrt n\,M_b-n\,(\mu-\Leb)(\Psi_\epsilon)\ \ge\ \sqrt n\,M_b-2n\Lambda_0,\notag
\end{align}
because $|(\mu-\Leb)(\Psi_\epsilon)|\le\sup\Psi_\epsilon-\inf\Psi_\epsilon\le2\Lambda_0$
by Lemma~\ref{lem:positivity}(i). By the Cauchy--Schwarz inequality and the
definition of $\Omega_n$, and with $K:=n2^{-m}$,
\begin{align}
  \bigl\|n(F_\mu-\lambda)-\sqrt n\,B\bigr\|_2
  &\ge S_m^{-1/2}\Bigl(\tfrac15\,8^{-d}\sqrt n\,2^{-3m/2}N-3n\Lambda_0\Bigr)\notag\\
  &=\tfrac15\,8^{-d}\sqrt{K\,S_m}-3\cdot2^{-d}K\sqrt{2\bigl(d(m+2)\log2+\log4\bigr)}.
  \label{eq:orthant-two-terms}
\end{align}

\emph{Step 4: choice of $m$.} We use $S_m\ge m^{d-1}/(d-1)!$ and
$2(d(m+2)\log2+\log4)\le6dm$ for $m\ge1$, $d\ge2$. With
$a=\frac15\,8^{-d}((d-1)!)^{-1/2}$ and $b=3\cdot2^{-d}\sqrt{6d}$, the right-hand
side of \eqref{eq:orthant-two-terms} is at least
\begin{align}
  a\sqrt K\,m^{(d-1)/2}-b\,K\sqrt m=\sqrt{Km}\,\bigl(a\,m^{(d-2)/2}-b\sqrt K\bigr).\notag
\end{align}
Let $\rho=(a/(2b))^2<1$ and let $m$ be the least integer $m\ge1$ with
$n2^{-m}\le\rho\,m^{d-2}$. For $n\ge2$ we have $m\ge2$, and since $m-1$ violates
the inequality,
$K=n2^{-m}>\frac12\rho(m-1)^{d-2}\ge\rho\,2^{-(d-1)}m^{d-2}$. Thus
$\rho\,2^{-(d-1)}m^{d-2}<K\le\rho\,m^{d-2}$, so $b\sqrt K\le\frac a2m^{(d-2)/2}$ and
\begin{align}
  \bigl\|n(F_\mu-\lambda)-\sqrt n\,B\bigr\|_2\ \ge\ \frac a2\sqrt{\rho\,2^{-(d-1)}}\;m^{d-3/2}.\notag
\end{align}
Moreover $2^m=n/K\ge n/m^{d-2}$ and $2^m<2^{d-1}n/\rho$. The second inequality
gives $m\le2\log_2n$ whenever $\log_2n\ge d-1+\log_2(1/\rho)$, and then the first
gives $2^m\ge n/(2\log_2n)^{d-2}\ge\sqrt n$, that is, $m\ge\frac12\log_2n$,
whenever moreover $(2\log_2n)^{2(d-2)}\le n$. We let $n_d$ be the least integer
such that both conditions hold for all $n\ge n_d$. This proves
\eqref{eq:orthantL2} with
$c_d=\frac a2\sqrt{\rho\,2^{-(d-1)}}\,(2\log2)^{-(d-3/2)}$. Finally
$N=S_m2^m\ge\frac{m^{d-1}}{(d-1)!}\cdot\frac{n}{\rho\,m^{d-2}}\ge n$, because
$\rho\,(d-1)!\le1$, and \eqref{eq:orthant-prob} gives
$\PP(\Omega_n^c)\le3e^{-n/51}$.
\end{proof}
\section{Proof of Theorem~\ref{thm:orthant-sup}}\label{app:counting}

The proof rests on two facts. A centred Gaussian vector is less likely to fall
into a translate of a symmetric convex set than into the set itself; and the
discrepancy functions $D_x$, read on the grid $\Gamma_n$, form a set of at most
$e^{4dn\log n}$ elements. A union bound then reduces the problem to a small-ball
probability. In this appendix the symbols $m$, $M$, $\cT$, $\nu$, $\kappa$,
$\eps$, $\rho$, $\Gamma$ and $E_n$ have local meanings, unrelated to their use in
the main text.

\begin{lemma}[translates]\label{lem:anderson}
Let $Y$ be a centred Gaussian vector in $\R^m$, whose covariance matrix may be
singular, let $A\subset\R^m$ be closed, convex and symmetric about the origin,
and let $v\in\R^m$. Then $\PP\{Y\in v+A\}\le\PP\{Y\in A\}$.
\end{lemma}

\begin{proof}
If the covariance matrix is non-singular this is Anderson's inequality
\cite{Anderson1955}. In general let $Z$ be a standard Gaussian vector in $\R^m$
independent of $Y$, and for $\rho>0$ let
$A_\rho=\{y:\operatorname{dist}(y,A)\le\rho\}$, which is closed, convex and
symmetric. For $\eta>0$ the vector $Y+\eta Z$ is non-degenerate, so
\begin{align}
  \PP\{Y\in v+A\}
  &\le\PP\{Y+\eta Z\in v+A_\rho\}+\PP\{\eta|Z|>\rho\}
  \le\PP\{Y+\eta Z\in A_\rho\}+\PP\{\eta|Z|>\rho\}\notag\\
  &\le\PP\{Y\in A_{2\rho}\}+2\,\PP\{\eta|Z|>\rho\}.\notag
\end{align}
Let $\eta\downarrow0$ and then $\rho\downarrow0$; $\bigcap_{\rho>0}A_{2\rho}=A$ since
$A$ is closed.
\end{proof}

\begin{lemma}[counting]\label{lem:types}
Let $n\ge2$ and $\Gamma_n=\{0,n^{-3},\dots,1\}^d$. The set
$\{D_x|_{\Gamma_n}:\ x\in([0,1]^d)^n\}\subset\R^{\Gamma_n}$ has at most $n^{4dn}$
elements.
\end{lemma}

\begin{proof}
Set $M=n^3$. For $y\in[0,1]$, put
$m(y)=\lceil My\rceil\in\{0,\dots,M\}$.
At a grid point $t=(b_1/M,\dots,b_d/M)\in\Gamma_n$, we have $x_i\le t$ if and only if
$m(x_{ij})\le b_j$ for all $j$. Hence $D_x|_{\Gamma_n}$ is determined by the array
$(m(x_{ij}))_{i\le n,j\le d}\in\{0,\dots,M\}^{dn}$, and $(n^3+1)^{dn}\le n^{4dn}$.
\end{proof}

\begin{lemma}[from the bridge to the sheet]\label{lem:bridge-sheet}
Let $\Gamma\subset[0,1]^d$ be finite and $0<r\le1$. Then
$\PP\{\max_\Gamma|B|\le r\}\le\frac3r\,\PP\{\max_\Gamma|W|\le2r\}$.
\end{lemma}

\begin{proof}
We may assume $B=W-\lambda W(\one)$. Since $0\le\lambda\le1$,
$\max_\Gamma|W|\le\max_\Gamma|B|+|W(\one)|$, and $B$ is independent of $W(\one)$.
Hence
$\PP\{\max_\Gamma|B|\le r\}\,\PP\{|W(\one)|\le r\}\le\PP\{\max_\Gamma|W|\le2r\}$, and
$\PP\{|W(\one)|\le r\}\ge r/3$ because the standard normal density is at least
$\frac16$ on $[-1,1]$.
\end{proof}

\begin{lemma}[modulus of continuity]\label{lem:modulus}
For an integer $M\ge2$ let
$\omega_M=\sup\{|W(s)-W(t)|:\ s,t\in[0,1]^d,\ \max_j|s_j-t_j|\le1/M\}$. There is a
constant $C_d$ such that for all $M\ge2$ and $u>0$,
\begin{align}
  \PP\bigl\{\omega_M>C_d\sqrt{(\log M)/M}+u\bigr\}\le\exp\bigl(-Mu^2/(2d)\bigr).
  \label{eq:modulus}
\end{align}
Moreover, with $\Gamma=\{0,1/M,\dots,1\}^d$ and every $\eps>0$,
\begin{align}
  \PP\bigl\{\max_{\Gamma}|W|\le\eps\bigr\}
  \le\PP\{\|W\|_\infty\le2\eps\}+\PP\{\omega_M>\eps\}. \label{eq:grid-to-sup}
\end{align}
\end{lemma}

\begin{proof}
For $s,t\in[0,1]^d$,
$\E(W(s)-W(t))^2=\lambda(s)+\lambda(t)-2\lambda(s\wedge t)\le\sum_j|s_j-t_j|$,
because $\lambda$ is nondecreasing and $1$-Lipschitz in each coordinate. Consider
the centred Gaussian process $Z(s,t)=W(s)-W(t)$ on the compact set
$U=\{(s,t):\max_j|s_j-t_j|\le1/M\}$. It has continuous paths, $\omega_M=\sup_UZ$,
and $\sup_U\E Z^2\le d/M$. The Borell--TIS inequality
\cite[Theorem~2.1.1]{AdlerTaylor} gives
$\PP\{\omega_M>\E\omega_M+u\}\le\exp(-Mu^2/(2d))$. The canonical distance of $Z$
satisfies
$(\E(Z(s,t)-Z(s',t'))^2)^{1/2}\le\sqrt{d\max_j|s_j-s'_j|}+\sqrt{d\max_j|t_j-t'_j|}$,
so for $\eta>0$ the set $U$ can be covered by at most $(1+16d/\eta^2)^{2d}$ balls
of radius $\eta$ in this distance (round every coordinate to a multiple of
$\eta^2/(16d)$; this gives balls of radius $\eta/2$ whose centres need not lie in
$U$, and each of them that meets $U$ is contained in a ball of radius $\eta$
centred in $U$), and its diameter is at most $2\sqrt{d/M}$. Dudley's entropy bound
\cite[Theorem~1.3.3]{AdlerTaylor} yields
$\E\omega_M\le C\int_0^{2\sqrt{d/M}}\sqrt{2d\log(1+16d/\eta^2)}\,d\eta\le C_d\sqrt{(\log M)/M}$.
This proves \eqref{eq:modulus}. Every point of the cube is within
$\max$-distance $1/M$ of a point of $\Gamma$, so
$\|W\|_\infty\le\max_\Gamma|W|+\omega_M$, which gives \eqref{eq:grid-to-sup}.
\end{proof}

\begin{proof}[Proof of Theorem~\ref{thm:orthant-sup}]
Let $\kappa,\eps_0$ be the constants of \eqref{eq:SB}, $\nu=4d+3$,
$c=(\kappa/(\nu\,4^{\beta+2}))^{1/2}$, $\delta_n=c(\log n)^{(\beta-1)/2}$ and
$\eps=\delta_n/\sqrt n$. Let $n$ be so large that $4\eps<\eps_0$, $\eps\le1$ and
$4\delta_n\le n^{1/4}$. Then $\log(1/(4\eps))\ge\frac14\log n$ and
\begin{align}
  \kappa\,(4\eps)^{-2}\bigl(\log(1/(4\eps))\bigr)^{\beta}
  \ge\kappa\cdot\frac{n}{16c^2(\log n)^{\beta-1}}\cdot\frac{(\log n)^\beta}{4^\beta}
  =\nu\,n\log n. \label{eq:calibration}
\end{align}
Let $\mathcal T=\{D_x|_{\Gamma_n}\}$ be the set of Lemma~\ref{lem:types} and
\begin{align}
  E_n=\Bigl\{\min_{v\in\mathcal T}\max_{t\in\Gamma_n}|v(t)-\sqrt n\,B(t)|\le\delta_n\Bigr\}.\notag
\end{align}
Outside $E_n$ the conclusion of the theorem holds. The vector
$(\sqrt n\,B(t))_{t\in\Gamma_n}$ is centred Gaussian, and
$[-\delta_n,\delta_n]^{\Gamma_n}$ is closed, convex and symmetric. By the union
bound and Lemmas~\ref{lem:anderson} and~\ref{lem:types}, and then by
Lemma~\ref{lem:bridge-sheet} and \eqref{eq:grid-to-sup} with $M=n^3$,
\begin{align}
  \PP(E_n)\le n^{4dn}\,\PP\Bigl\{\max_{\Gamma_n}|B|\le\eps\Bigr\}
  \le n^{4dn}\,\frac3\eps\Bigl(\PP\{\|W\|_\infty\le4\eps\}+\PP\{\omega_M>2\eps\}\Bigr).\notag
\end{align}
By \eqref{eq:SB} and \eqref{eq:calibration}, the first probability is at most
$e^{-(4d+3)n\log n}$. For the second, $\delta_n\ge c$ since $\beta\ge1$, so
$C_d\sqrt{(\log M)/M}=C_d\sqrt{3\log n}\,n^{-3/2}\le\eps$ for large $n$, and
\eqref{eq:modulus} with $u=\eps$ gives
$\PP\{\omega_M>2\eps\}\le\exp(-n^3\eps^2/(2d))\le\exp(-c^2n^2/(2d))$. Since
$3/\eps\le(3/c)\sqrt n$,
\begin{align}
  \PP(E_n)\le\frac{3\sqrt n}{c}\Bigl(e^{-3n\log n}+e^{4dn\log n-c^2n^2/(2d)}\Bigr)\le e^{-n\log n}\notag
\end{align}
for all sufficiently large $n$. For a coupling,
$\{\sqrt n\|\alpha_n-B_n\|_\infty\le\delta_n\}\subset E_n$.
\end{proof}
\section{The integrated CDF lower bound from entropy and small balls}
\label{app:entropy}

This appendix establishes the comparison stated in Remark~\ref{rem:entropy},
showing that the layer~\textup{(I)} all-measure rate $(\log n)^{d-3/2}$ of
Theorem~\ref{thm:orthantL2}---with a smaller exceptional probability---is also
derivable from prior metric-entropy and Gaussian small-ball results. Its sole
non-elementary entropy input is Blei, Gao and Li
\cite[Theorem~1.1]{BleiGaoLi2007}; we include a short self-contained proof of
the required $L^2$ small-ball direction for the Brownian sheet (see
\cite{Csaki1982,LiShao2001} for the broader theory) together with the
extension from densities to arbitrary probability measures and the
sheet-to-bridge reduction.

\begin{proposition}[entropy comparison]\label{prop:entropy-comparison}
For $d\ge2$ there are $a_d,c_d>0$ and $n_d$ such that, for every $n\ge n_d$
and every Brownian bridge $B$ on $[0,1]^d$, outside a bridge event of
probability at most $e^{-c_dn\log n}$,
\[
 \|n(F_\mu-\lambda)-\sqrt n B\|_{L^2}
 > a_d(\log n)^{d-3/2}
 \quad\text{for every probability measure }\mu.
\]
\end{proposition}

\begin{proof}
\emph{1. Entropy and the measure class.}
Let $\mathcal D_d=\{F_\mu:\mu\in\cP([0,1]^d)\}$. The entropy input is
\begin{equation}\label{eq:cdf-entropy}
 \log N(\eta,\mathcal D_d,L^2)
 \le C_d\eta^{-1}(\log(1/\eta))^{d-1/2}
\end{equation}
for all sufficiently small $\eta>0$. The same bound follows if the external
theorem is stated first for distributions with densities. Indeed, for
$X\sim\mu$ and an independent uniform $U$ on the cube, the random vector
$X_\epsilon=(1-\epsilon)X+\epsilon U$ has a density and converges to $X$
almost surely. Its CDF converges at every continuity point of $F_\mu$;
the exceptional coordinate hyperplanes have Lebesgue measure zero.
Dominated convergence gives $L^2$ convergence. A finite cover passes to
the closure, with at most an immaterial change in radius, so
\eqref{eq:cdf-entropy} covers all probability measures, including atoms.

\emph{2. The sheet's small-ball bound.}
The covariance operator of one-dimensional Brownian motion on $[0,1]$
has orthonormal eigenfunctions
$\sqrt2\sin(\pi(k-1/2)t)$ and eigenvalues
$[\pi(k-1/2)]^{-2}$, $k\ge1$. These follow by twice differentiating the
integral eigenvalue equation, with boundary conditions $f(0)=0$ and
$f'(1)=0$. Tensor products diagonalize the Brownian-sheet covariance.
Consequently its coefficients in this basis are independent centred
normal variables with variances
\[
 \lambda_{\boldsymbol k}
 =\pi^{-2d}\prod_{j=1}^d(k_j-1/2)^{-2}
 \ge \pi^{-2d}\Bigl(\prod_{j=1}^d k_j\Bigr)^{-2}.
\]
Let $m(M)$ be the number of multi-indices with $\prod_j k_j\le M$.
For all large $M$,
\begin{equation}\label{eq:product-count}
 m(M)\ge c_d M(\log M)^{d-1}.
\end{equation}
For completeness, restrict $k_1,\ldots,k_{d-1}$ to be at most
$M^{1/(2(d-1))}$. Their product $q$ is at most $\sqrt M$, and there are
at least $M/(2q)$ choices of $k_d$. Summing $1/q$ gives a product of
$d-1$ harmonic sums, which proves \eqref{eq:product-count}.

Parseval's inequality for this finite collection gives
$\|W\|_2^2\ge\pi^{-2d}M^{-2}\chi^2_{m(M)}$ in distribution. Take
$M=\lfloor b\epsilon^{-2}(\log(1/\epsilon))^{d-1}\rfloor$ with fixed
$b>0$ sufficiently small. Since $\log M\asymp\log(1/\epsilon)$,
\eqref{eq:product-count} implies
$\pi^{2d}\epsilon^2M^2\le m(M)/2$. The elementary Chernoff estimate
$\PP\{\chi_m^2\le m/2\}\le\exp[-(\log2/2-1/4)m]$ follows by applying
Markov's inequality to $e^{-\chi_m^2/2}$. We obtain
\begin{equation}\label{eq:sheet-L2-smallball}
 \PP\{\|W\|_2\le\epsilon\}
 \le \exp\{-c_d\epsilon^{-2}(\log(1/\epsilon))^{2d-2}\}.
\end{equation}

\emph{3. The bridge and translates.}
Write $W=B+\lambda Z$, where $Z=W(\one)$ is standard normal and independent
of $B$. Since $\|\lambda\|_2=3^{-d/2}$, for small $s>0$,
\[
 \PP\{\|B\|_2\le s\}
 \le \frac{\PP\{\|W\|_2\le2s\}}
 {\PP\{|Z|\,\|\lambda\|_2\le s\}}
 \le C_ds^{-1}\PP\{\|W\|_2\le2s\}.
\]
This preserves the exponent in \eqref{eq:sheet-L2-smallball}, with a
different constant. For any deterministic $v\in L^2$, Anderson's
inequality gives
$\PP\{\|B-v\|_2\le s\}\le\PP\{\|B\|_2\le s\}$.
One can apply Lemma~\ref{lem:anderson} to successive finite orthogonal
projections and pass to the limit; singular covariances cause no problem.

\emph{4. Cover and take a union bound.}
Put $r=a(\log n)^{d-3/2}$ and take an $L^2$ net of $\mathcal D_d$ of
radius $r/n$. Its logarithmic cardinality is at most
$C_da^{-1}n\log n$ by \eqref{eq:cdf-entropy}. If some $\mu$ has count
error at most $r$, a net element $F_j$ satisfies
\[
 \|B-\sqrt n(F_j-\lambda)\|_2\le2r/\sqrt n.
\]
Steps 2 and 3 bound the probability for each element by
$\exp(-c_da^{-2}n\log n)$, after increasing the lower threshold on $n$.
Choose $a>0$ small enough that the negative $a^{-2}$ term dominates the
entropy's $a^{-1}$ term. The union bound then gives
$e^{-c'_dn\log n}$. Its complement excludes every $\mu$ simultaneously.
\end{proof}
\section{A conditional weighted-coupling comparison}
\label{app:weighted}

This appendix derives the conditional layer~\textup{(III)} RMS comparison of
Proposition~\ref{prop:ruan-weighted} from the following external input, quoted
with an unspecified absolute constant from \cite[Theorem~2.1]{Ruan2026}. For
independent centred finite-dimensional vectors $U_i$ with finite fourth
moments, $S=\sum_iU_i$, and positive definite $L=\operatorname{Cov}(S)$, there
is a coupling with $G^*\sim N(0,L)$ such that
\begin{equation}\label{eq:ruan-input}
 \E[(S-G^*)^\top L(S-G^*)]
 \le C\sum_i\E|U_i'-U_i|^4,
\end{equation}
where the primed vectors are an independent copy. We treat \eqref{eq:ruan-input}
explicitly as an external assumption, not as a result proved here; because the
cited preprint exhibits inconsistent numerical constants between its (1.2) and
its Section~5 calculation, no numerical constant from that source is used
below. The derivation proceeds in three steps: (i)~expanding restrictions on
$[0,1]^d$ in an orthonormal boundary-wavelet basis with the constant mode
removed; (ii)~applying \eqref{eq:ruan-input} to diagonally weighted low
wavelet modes and extending the coupling to the full sample and bridge via
regular conditional laws; and (iii)~optimizing the diagonal weights for
Sobolev and noncritical Besov/H\"older balls.

\subsection{Boundary wavelets and restriction of the test classes}

Choose orthonormal boundary wavelets on $[0,1]$ with regularity and
polynomial reproduction order larger than an integer $r>\alpha$; their
existence is the standard interval-wavelet theorem of Cohen, Daubechies
and Vial \cite[Theorem~4.4]{CDV1993}. Form tensor products at a common
scale on $Q=[0,1]^d$. Rotate the finite coarse space so that one element
is the constant $1$, remove that element, and include the remaining
coarse elements in level $j=0$. Denote the other levels by
$\{e_a:a\in I_j\}$, $j\ge1$. This is an orthonormal basis of the
zero-Lebesgue-mean subspace of $L^2(Q)$. It has the properties
\begin{equation}\label{eq:wavelet-leverage}
 |I_j|\le C2^{jd},\qquad
 \sup_{x\in Q}\sum_{a\in I_j}|e_a(x)|^2\le C2^{jd}.
\end{equation}
Indeed, each detail function has support of diameter $O(2^{-j})$,
supremum norm $O(2^{jd/2})$, and uniformly bounded overlap at a fixed
scale. Boundary functions are included in these estimates. Constants can
absorb the finite coarse level. Detail functions annihilate polynomials of
total degree less than $r$: in each tensor detail at least one coordinate
is a wavelet with the required moments.

Write $D_j$ for the Lebesgue orthogonal projection onto level $j$, and
$f_l$ for a Fourier annulus of a function on $\R^d$, with the conventions
of Section~\ref{ssec:besov}. Then
\begin{equation}\label{eq:wavelet-annulus}
 \|D_j(f_l|_Q)\|_2
 \le C\min(1,2^{r(l-j)})\|f_l\|_{L^2(\R^d)}.
\end{equation}
The first bound is orthogonal contraction. For the second, on a box of
side $C2^{-j}$ containing a wavelet support, subtract a polynomial of
degree less than $r$. The integer-order polynomial Poincar\'e inequality
bounds the $L^2$ remainder by $C2^{-rj}$ times the $L^2$ norm of the
order-$r$ derivatives on that box. Moments annihilate the polynomial.
Summing squared coefficients uses only bounded overlap, and the Fourier
support of $f_l$ bounds those derivatives by $C2^{rl}\|f_l\|_2$.
The boxes may extend beyond $Q$, where $f_l$ is still defined, so this
argument also covers boundary supports. For $j=0$, contraction suffices.

Multiplying \eqref{eq:wavelet-annulus} by $2^{\alpha j}$ yields a convolution
in $j-l$ with a summable kernel: its two tails decay with exponents
$\alpha$ and $r-\alpha$. Consequently, for $q=2$ or $q=\infty$,
\begin{equation}\label{eq:wavelet-coefficient-bound}
 \big\|(2^{\alpha j}\|D_j(f|_Q)\|_2)_{j\ge0}\big\|_{\ell^q}
 \le C\big\|(2^{\alpha l}\|f_l\|_2)_{l\ge0}\big\|_{\ell^q}.
\end{equation}
The right side is equivalent to the $H^\alpha$ norm when $q=2$ and is
the annular Besov norm when $q=\infty$. Since $\alpha>d/2$,
\eqref{eq:wavelet-leverage} makes the expansion of every such restriction
uniformly convergent. These are boundary wavelets, not a periodic
extension of the test functions.

For an error functional $T$ vanishing on constants, set
$T^{(j)}=(T(e_a))_{a\in I_j}$ and $w_j=2^{-\alpha j}$.
Cauchy--Schwarz within each level and \eqref{eq:wavelet-coefficient-bound}
give
\begin{align}
 \|T\|_{\Hball_\alpha(1)}
 &\le C\Big(\sum_{j\ge0}w_j^2|T^{(j)}|^2\Big)^{1/2},
 \label{eq:weighted-dual-H}\\
 \|T\|_{\Bball_\alpha(1)}
 &\le C\sum_{j\ge0}w_j|T^{(j)}|.
 \label{eq:weighted-dual-B}
\end{align}
These inequalities first apply to finite sums. For the empirical term,
uniform convergence justifies passage to the limit. For the Gaussian term,
\eqref{eq:wavelet-leverage} and the variance bounds below give a finite
expected weighted sum, hence a common continuous linear version and the
same limit. This also settles measurability of the suprema used here.

\subsection{One finite-dimensional coupling and its full marginals}

Fix $J$ and let $v(x)=(e_a(x)-Pe_a)_{a\in\cup_{j\le J}I_j}$.
Its covariance $C_P$ satisfies $C_P\succeq p_0I$. To see this, for a vector
$b$ put $f=\sum_ab_ae_a$, so $\int_Qf=0$ and $\|f\|_{L^2(Q)}=|b|$.
Then
\[
 b^\top C_Pb=\inf_cP(f-c)^2
 \ge p_0\inf_c\int_Q(f-c)^2=p_0|b|^2.
\]
Thus no orthogonality under $P$ is required, and centering does not create
a singular direction after the constant has been removed.

Choose positive numbers $a_j$, and let $A$ be diagonal with entry
$a_j^{1/2}$ on level $j$. Apply \eqref{eq:ruan-input} to
$U_i=Av(X_i)/\sqrt n$. The covariance is $L=AC_PA\succeq p_0A^2$.
Writing $Z=A^{-1}G^*$, the resulting low-mode error
$T=n^{-1/2}\sum_iv(X_i)-Z$ satisfies
\begin{align}
 \E\sum_{j\le J}a_j^2|T^{(j)}|^2
 &\le\frac{C}{p_0n}\E|A(v(X)-v(X'))|^4\notag\\
 &\le\frac{C'}n\Big(\sum_{j\le J}2^{jd}a_j\Big)^2.
 \label{eq:weighted-low}
\end{align}
The last estimate follows from \eqref{eq:wavelet-leverage}; the $P$ means
cancel in $v(X)-v(X')$. The Gaussian vector $Z$ has covariance $C_P$.

The coupling of these low vectors extends to the required random objects.
Conditionally on the low empirical sum, sample the full labelled vector
from its regular conditional law under $P^{\otimes n}$. Conditionally on
$Z$, sample all remaining Gaussian wavelet coordinates from the regular
conditional law of the $P$-bridge. These kernels exist on standard Borel
spaces. The first marginal is exactly $P^{\otimes n}$; the second has the
full bridge covariance, including correlations between low and high
coordinates. High coordinates have not been declared independent of low
coordinates. For every $j>J$, their marginal variances give, under any such
extension,
\begin{equation}\label{eq:weighted-tail}
 \E|T^{(j)}|^2
 \le 4p_1|I_j|\le C2^{jd}.
\end{equation}
Indeed both the empirical and Gaussian variance of each coordinate is
$\operatorname{Var}_P(e_a)\le p_1$. Equations
\eqref{eq:weighted-dual-H}--\eqref{eq:weighted-tail} identify the resulting
functional with a continuous $P$-bridge on the test classes.

\subsection{Choice of weights and rates}

For the Sobolev ball choose $a_j=w_j$. Equations
\eqref{eq:weighted-dual-H}, \eqref{eq:weighted-low} and
\eqref{eq:weighted-tail} yield
\begin{equation}\label{eq:ruan-sum}
 (\E\|\nu_n-G\|_{H^{-\alpha}}^2)^{1/2}
 \le C\left[n^{-1/2}\sum_{j\le J}2^{j(d-\alpha)}
             +2^{J(d/2-\alpha)}\right].
\end{equation}
Take $J=\lfloor d^{-1}\log_2n\rfloor$, so $2^{Jd}\asymp n$.
The geometric sum gives $n^{1/2-\alpha/d}$ if $\alpha<d$, gives
$(1+\log n)n^{-1/2}$ if $\alpha=d$, and is bounded if $\alpha>d$.
In the last case the tail is at most a constant times $n^{-1/2}$.

For the Besov ball, \eqref{eq:weighted-dual-B} and Cauchy--Schwarz give
\[
 \sum_{j\le J}w_j|T^{(j)}|
 \le\Big(\sum_{j\le J}(w_j/a_j)^2\Big)^{1/2}
      \Big(\sum_{j\le J}a_j^2|T^{(j)}|^2\Big)^{1/2}.
\]
If $\alpha<d$, fix $0<\delta<d-\alpha$ and take
$a_j=w_j2^{\delta(J-j)}$. The first factor is uniformly bounded and
$\sum_{j\le J}2^{jd}a_j\le C2^{J(d-\alpha)}$.
If $\alpha>d$, take $a_j=w_j2^{\delta j}$ with
$0<\delta<\alpha-d$; both sums are uniformly bounded. For the high
levels, Minkowski and \eqref{eq:weighted-tail} give
\[
 \left\|\sum_{j>J}w_j|T^{(j)}|\right\|_{L^2(\PP)}
 \le C\sum_{j>J}2^{j(d/2-\alpha)}
 \le C2^{J(d/2-\alpha)}.
\]
This proves the stated noncritical Besov rates with no smoothness loss.
Multiplication by a smooth cutoff equal to one near $Q$, followed by
Lemma~\ref{lem:embed}, gives the H\"older conclusion. Since
$\Hball_\alpha(1)\subset\Bball_\alpha(C)$, in either noncritical regime
the Besov construction may also be used to obtain one coupling valid for
all three balls, with constants adjusted. Radius $M$ multiplies every
bound by $M$.

These steps prove Proposition~\ref{prop:ruan-weighted} conditionally on
\eqref{eq:ruan-input}. At $\alpha=d$ the simple Hilbert choice above gives
the stated logarithm; no sharp critical lower bound is claimed from that
calculation. The proof only controls second moments. It neither asserts
the tail of Theorem~\ref{thm:exp-tails} for these couplings nor constructs
a common sequential Gaussian covariance across $n$.
\section{The one-dimensional RMS rates from the classical construction}
\label{app:huang}

This appendix records the derivation behind the one-dimensional comparison in
Section~\ref{sec:rates}, showing how the three $d=1$ Sobolev RMS upper rates
in Table~\ref{tab:phase} follow directly from the dyadic tent construction of
Huang and Dudley \cite[Sections~4--5]{HuangDudley2001}. Rather than
substituting into a $p$-variation endpoint theorem, we combine the
orthogonality and variance bounds of the tent coefficients with the
$H^{-\alpha}$ norms of the differentiated physical tents. Under \textup{(D)}
in dimension one, the distribution function $F$ is strictly increasing and
satisfies $p_0|x-y|\le|F(x)-F(y)|\le p_1|x-y|$ on $[0,1]$.

In probability coordinates, let $I$ be a dyadic interval of length
$h=2^{-j}$, let $N_I$ be its count, and let $Z_I$ be the independent
standard normal coordinate used for the split. The difference of the
empirical and Gaussian midpoint interpolation residuals is
\[
 a_I=n^{-1/2}\left(q_{N_I}(\Phi(Z_I))-N_I/2
                    -\tfrac12\sqrt{nh}\,Z_I\right).
\]
These are precisely the normalized coefficients of the unit-height tent
expansion of the CDF error. Conditional centering in an order that puts
ancestors first makes distinct $a_I$ orthogonal in probability. The
Tusn\'ady bound and the square-root count estimate, as in
Proposition~\ref{prop:construction}, give $\E a_I^2\le C/n$.
There is also the bound $\E a_I^2\le h$: each of the two marginal
midpoint residuals has variance $h/4$, and
$\E(A-B)^2\le2\E A^2+2\E B^2$. Hence
\begin{equation}\label{eq:HD-coefficients}
 \E a_I^2\le C\min(n^{-1},h).
\end{equation}

Let $\vartheta_I$ be the unit-height tent on $I$ composed with $F$,
extended by zero off its physical interval in $[0,1]$. Its support has
length at most $h/p_0$, its supremum is at most one, and its Lipschitz
constant is at most $2p_1/h$. Thus
\[
 \|\vartheta_I\|_2^2\le Ch,\qquad
 \|\vartheta_I\|_{H^1}^2\le Ch^{-1},\qquad
 |\widehat{\vartheta_I}(\xi)|\le Ch.
\]
For $1/2<\alpha<1$, interpolation in Fourier space gives
$\|\vartheta_I'\|_{H^{-\alpha}}^2
\le\|\vartheta_I\|_{H^{1-\alpha}}^2\le Ch^{2\alpha-1}$.
At $\alpha=1$ this bound is $Ch$ directly. If $\alpha>1$, choose
$1<\gamma<\min(\alpha,3/2)$. On $|\xi|\le h^{-1}$ the bound on the
Fourier transform gives
\[
 \int_{|\xi|\le h^{-1}}\xi^2(1+\xi^2)^{-\gamma}
                  |\widehat{\vartheta_I}(\xi)|^2\,d\xi
 \le Ch^2\int_0^{h^{-1}}(1+\xi^2)^{1-\gamma}\,d\xi
 \le Ch^{2\gamma-1}.
\]
On the complement the multiplier is at most $Ch^{2\gamma-2}$, so
Parseval gives the same bound. Since the $H^{-\alpha}$ norm is no
larger than the $H^{-\gamma}$ norm, all cases are summarized as
\[
 \|\vartheta_I'\|_{H^{-\alpha}}^2\le Ch^{2\gamma-1},
\]
with $\gamma=\alpha,1$, or the value just chosen.

There are $h^{-1}$ intervals of length $h$. Orthogonality of the
\emph{random coefficients}, without any spatial orthogonality of the
tents, and \eqref{eq:HD-coefficients} bound the expected squared norm of
their differentiated sum by
\[
 C\sum_{j\ge0}\min(n^{-1},2^{-j})2^{-j(2\gamma-2)}.
\]
Split the sum at $2^j\asymp n$. If $1/2<\gamma<1$ both parts are
$O(n^{1-2\gamma})$; if $\gamma=1$ they sum to $O(n^{-1}\log n)$;
if $\gamma>1$ they are $O(n^{-1})$.

To identify the limit, finite tent sums are the dyadic linear
interpolations of the CDF error. They converge at continuity points of
the empirical CDF and are bounded pathwise by its bound plus the bridge
supremum. They therefore converge in physical $L^2(dx)$ by dominated
convergence. The displayed summability gives, at the same time,
convergence of their derivatives in $L^2(\PP;H^{-\alpha})$. On smooth
test functions the derivative of the limiting CDF error is
$\nu_n-G_P$, by integration by parts; its Gaussian covariance is
$P(fg)-Pf\,Pg$. Uniqueness of the distributional derivative identifies
the limits. This proves the three RMS rates credited to the earlier
construction. It supplies no additional critical lower bound.
\section{Bridge-adapted positive densities at all Sobolev orders}
\label{app:positive-density}

We prove the positive-density upper bound in Theorem~\ref{thm:three-layer-sobolev}.
The construction clips the Gaussian coefficients separately at each
polynomial resolution level. Its amplitude budget guarantees positivity,
while polynomial approximation controls the residual at every Sobolev order.

\begin{lemma}[polynomial detail basis]
\label{lem:detail-basis}
Assume (D), let $\alpha>d/2$, fix an integer $k\ge0$ with
$k+1>\alpha$, and let $V_j$ be the
space of functions that are polynomials of total degree at most $k$ on each
cube of the dyadic partition of mesh $2^{-j}$. There are orthonormal bases
$\mathcal E_{-1}$ of $V_0\cap\{1\}^{\perp}$ and
$\mathcal E_j$ of $V_{j+1}\cap V_j^{\perp}$ in $L^2(P)$, chosen locally
on parent cubes, such that
\begin{equation}
 |\mathcal E_j|\le C2^{jd},\qquad
 \sup_x\sum_{e\in\mathcal E_j}|e(x)|\le C2^{jd/2},
 \qquad j\ge0. \label{eq:detail-basis-bounds}
\end{equation}
The union of these bases is an orthonormal basis of $L^2_0(P)$. Moreover,
\begin{equation}
 \sup_{\|f\|_{H^\alpha(\R^d)}\le1}
 \|(I-\Pi_j)f\|_{L^2(P)}\le C2^{-j\alpha},
 \label{eq:detail-approx}
\end{equation}
where $\Pi_j$ is the $L^2(P)$ projection onto $V_j$.
\end{lemma}

\begin{proof}
Take fixed half-open representatives for the dyadic cells, with the
outer boundary assigned to the adjacent cell. The spaces are nested and
their union contains all dyadic step functions,
so it is dense in $L^2(P)$. The detail space is the orthogonal direct sum
of its restrictions to parent cubes; its dimension on each parent is fixed
by $(d,k)$. Since $p_0\le p\le p_1$, the weighted polynomial Gram
matrices on a reference cube have eigenvalues bounded above and below by
constants depending only on $(d,k,p_0,p_1)$. Finite-dimensional norm
equivalence and scaling therefore give $\|e\|_\infty\le C2^{jd/2}$
for every local basis function. At a fixed point only the bounded number
of basis functions supported on its parent cube can be nonzero, proving
\eqref{eq:detail-basis-bounds}.

For \eqref{eq:detail-approx}, use that $\Pi_j$ is the best weighted
$L^2(P)$ approximation from $V_j$ and $p\le p_1$. Decompose $f$ into
frequencies below and above $2^j$. The high-frequency part has $L^2$
norm at most $C2^{-j\alpha}\|f\|_{H^\alpha}$. On each dyadic
cube, the low-frequency part is approximated by a polynomial of degree
$k$ with $L^2$ error at most
$C2^{-j(k+1)}\|D^{k+1}f_{\rm low}\|_{L^2}$; summing squares over
cubes and using the frequency cutoff bounds this by
$C2^{-j\alpha}\|f\|_{H^\alpha}$. This is the integer-order
Bramble--Hilbert estimate; see Dupont and Scott~\cite{DupontScott1980}.
\end{proof}

\begin{proof}[Proof of the positive-density upper bound]
Extend the given bridge in $L^2(\PP)$ to the isonormal process $W_0$
on $L^2_0(P)$, so that $G_P(f)=W_0(f-Pf)$. This extension uses no
independent constant coordinate: smooth restrictions are dense in
$L^2(P)$ under (D), and the covariance identity makes each $W_0(e)$
an $L^2(\PP)$ limit of evaluations of the given bridge on smooth tests.
Choose almost surely convergent subsequences for the countable family of
basis elements. The coordinates
$Z_e=W_0(e)$, $e\in\mathcal E_{-1}\cup\bigcup_{j\ge0}\mathcal E_j$,
are then independent standard normal variables, measurable with respect
to the completed bridge sigma-field. Hence the construction below adds
no auxiliary randomness. Its continuous functional version, obtained by
the summable residual estimates below, agrees with the given bridge on a
common countable dense subset and therefore on all of $H^\alpha$
almost surely.

Choose $J$ so that $2^{Jd}\le n<2^{(J+1)d}$, and let
$T_t(z)=\max(-t,\min(z,t))$. For $j<J$ put
$t_j=a2^{(J-j)d/4}$, and use threshold $t_{-1}=a2^{Jd/4}$ on the
finite root block. Define the finite sum
\[
 z_n=\sum_{e\in\mathcal E_{-1}}T_{t_{-1}}(Z_e)e
     +\sum_{j=0}^{J-1}\sum_{e\in\mathcal E_j}T_{t_j}(Z_e)e.
\]
By \eqref{eq:detail-basis-bounds},
\[
 \|z_n\|_\infty
 \le Ca2^{Jd/4}+Ca\sum_{j<J}2^{(J-j)d/4}2^{jd/2}
 \le C'a2^{Jd/2}\le C'a\sqrt n.
\]
Fix $a>0$ small enough that this is at most $\sqrt n/2$. Every
basis element has $P$-mean zero, and $T_t$ is odd. Thus
\[
 \mu_n=(1+z_n/\sqrt n)P
\]
is a probability measure with $1/2\le d\mu_n/dP\le3/2$ $P$-almost
everywhere on every sample path of the chosen version, and $\E\mu_n=P$ exactly.

For $j<J$ set $\eta_e=Z_e-T_{t_j}(Z_e)$, and for $j\ge J$ set
$\eta_e=Z_e$. Let $u_j=\sum_{e\in\mathcal E_j}\eta_e e$,
with the analogous root residual $u_{-1}$. Since $u_j\perp V_j$,
\[
 |P(fu_j)|=|P((I-\Pi_j)f\,u_j)|
 \le C2^{-j\alpha}\|u_j\|_{L^2(P)}
 \]
uniformly over the Sobolev unit ball. Orthonormality gives
$\|u_j\|_2^2=\sum_{e\in\mathcal E_j}\eta_e^2$.
For a standard normal $Z$,
$\E|Z-T_t(Z)|^2\le C e^{-ct^2}$; consequently
\[
 \left(\E\sup_{\|f\|_{H^\alpha}\le1}
 |P(fu_j)|^2\right)^{1/2}
 \le\begin{cases}
 C2^{-j(\alpha-d/2)}e^{-c2^{(J-j)d/2}},&j<J,\\
 C2^{-j(\alpha-d/2)},&j\ge J.
 \end{cases}
\]
The root residual is bounded by $Ce^{-c2^{Jd/2}}$. Minkowski's
inequality sums the coarse levels because
$\sum_{l\ge0}2^{l(\alpha-d/2)}e^{-c2^{ld/2}}<\infty$,
and the fine levels because $\alpha-d/2>0$. We obtain
\[
 \left(\E\|\sqrt n(\mu_n-P)-G_P\|_{H^{-\alpha}}^2
 \right)^{1/2}
 \le C2^{-J(\alpha-d/2)}\le C'n^{1/2-\alpha/d}.
\]
The same summable bounds show that the residual series defines a
measurable continuous functional on $H^\alpha$, so the estimate holds
for the chosen bridge version. This proves the required upper bound.
\end{proof}
\section{Exact equal-weight polynomial designs on adaptive mass partitions}
\label{app:equal-weight}

We prove the deterministic cubature statement used to pass from the
bridge-adapted positive density in Appendix~\ref{app:positive-density}
to exactly $n$ free equal-weight labels. We include the local approximation
argument for arbitrary real Sobolev orders, including its boundary and
Fourier-norm conventions.

\begin{lemma}[uniform exact-size polynomial designs]
\label{lem:kane-leaf}
Fix $d\ge1$, an integer $k\ge1$, and constants $0<a_0\le a_1<\infty$.
There is an integer $m_0=m_0(d,k,a_1/a_0)$ such that for every probability
measure $\sigma=g(x)\,dx$ on $[0,1]^d$ with
$a_0\le g\le a_1$ almost everywhere, and every integer $m\ge m_0$,
there are exactly $m$ (not necessarily distinct) points $x_1,\ldots,x_m$
whose equal-weight rule integrates every polynomial of total degree at
most $k$ exactly:
\[
 \int q\,d\sigma=\frac1m\sum_{i=1}^m q(x_i),
 \qquad q\in\mathcal P_k.
\]
\end{lemma}

\begin{proof}
Let $V=\{q\in\mathcal P_k:\int q\,d\sigma=0\}$ and
$M=\dim V=\binom{d+k}{k}-1$. On the unit cube, finite-dimensional
norm equivalence gives $\|q\|_\infty\le C_{d,k}\int|q|\,dx$.
Since $a_0\le g\le a_1$, $a_1\ge1$, and $\int q\,d\sigma=0$,
\[
 \sup q\le \frac{C_{d,k}}{a_0}\int|q|\,d\sigma
 =\frac{2C_{d,k}}{a_0}\int q_-\,d\sigma
 \le 2C_{d,k}\frac{a_1}{a_0}(-\inf q).
\]
Kane's asymmetry parameter therefore satisfies
\[
 K=\sup_{q\in V\setminus\{0\}}\frac{\sup q}{|\inf q|}
 \le\bar K:=2C_{d,k}a_1/a_0,
\]
uniformly in $g$.
The design problem has compact path-connected space $[0,1]^d$, a
full-support Borel probability measure, and the finite-dimensional space
of bounded continuous polynomials. Kane's exact-size design theorem (Section~3; Theorem~4 in the author's
preprint version)~\cite{Kane2015} therefore applies: for every integer
$m>(M-1)(K+1)$ there is an equal-weight design of size exactly $m$;
its definition permits repeated points. Choose an integer
$m_0\ge2$ with $m_0>(M-1)(\bar K+1)$.
\end{proof}

\begin{lemma}[local polynomial approximation at real Sobolev orders]
\label{lem:local-sobolev-polynomial}
Let $\alpha>d/2$. For an axis-parallel rectangle $R$, define the squared homogeneous
seminorm by
\[
 |f|_{\alpha,R}^2=
 \begin{cases}
 \displaystyle\sum_{|\beta|=m}\int_R|D^\beta f(x)|^2\,dx,
       &\alpha=m\in\mathbb N,\\[4pt]
 \displaystyle\sum_{|\beta|=m}\int_R\int_R
 \frac{|D^\beta f(x)-D^\beta f(y)|^2}{|x-y|^{d+2s}}\,dx\,dy,
       &\alpha=m+s,\; m\in\mathbb N_0,\quad 0<s<1.
 \end{cases}
\]
Fix $0<\theta\le\Theta<\infty$. If all side lengths of $R$ lie in
$[\theta h,\Theta h]$, then, for $f\in H^\alpha(\R^d)$ and any integer
$k>\alpha$,
\begin{equation}
 \inf_{\pi\in\mathcal P_k}\|f-\pi\|_{L^\infty(\overline R)}
 \le C_{d,\alpha,\theta,\Theta}
 h^{\alpha-d/2}|f|_{\alpha,R}.
 \label{eq:local-sobolev-polynomial}
\end{equation}
Here point values use the continuous representative of $f$. For any
partition of the cube into rectangles with disjoint interiors,
\begin{equation}
 \sum_R|f|_{\alpha,R}^2
 \le |f|_{\alpha,\R^d}^2
 \le C_{d,\alpha}\|f\|_{H^\alpha(\R^d)}^2.
 \label{eq:local-global-seminorm}
\end{equation}
\end{lemma}

\begin{proof}
We first work on $U=(0,1)^d$. Equip $W^{m+s,2}(U)$ with the norm whose
square is the sum of the squared $L^2$ norms of derivatives through order
$m$ and the squared seminorm $|\cdot|_{m+s,U}^2$; at integer order $m$, use
the usual full $W^{m,2}$ norm.

Suppose first that $\alpha=m+s$ with $0<s<1$. There is a unique
$\pi\in\mathcal P_m$ such that $v=u-\pi$ satisfies
\begin{equation}
 \int_U D^\beta v=0\qquad (|\beta|\le m).
 \label{eq:polynomial-mean-conditions}
\end{equation}
Indeed, determine the coefficients in descending total degree. At degree
$r$, the derivatives $D^\beta(x^\gamma/\gamma!)$ with
$|\beta|=|\gamma|=r$ equal $\one_{\{\beta=\gamma\}}$; coefficients
of smaller degree do not affect previously imposed conditions.
For $|\beta|=m$, the zero mean and $|U|=1$ give
\[
 \|D^\beta v\|_2^2
 =\frac12\int_U\int_U
       |D^\beta v(x)-D^\beta v(y)|^2\,dx\,dy
 \le \frac{(\operatorname{diam}U)^{d+2s}}2
       |D^\beta u|_{s,U}^2.
\]
Subtracting $\pi$ does not change the top-order difference seminorm.
For lower derivatives apply the ordinary zero-mean Poincar\'e inequality
$\|w\|_2\le C_d\|\nabla w\|_2$ successively, using
\eqref{eq:polynomial-mean-conditions}. (On the cube this inequality
follows by successively averaging in each coordinate and applying the
one-dimensional fundamental theorem of calculus.) Consequently
\begin{equation}
 \|u-\pi\|_{W^{\alpha,2}(U)}\le C_{d,\alpha}|u|_{\alpha,U}.
 \label{eq:reference-polynomial-poincare}
\end{equation}
For $m=0$, $\pi$ is just the mean of $u$; the displayed fractional
Poincar\'e estimate proves \eqref{eq:reference-polynomial-poincare}
directly, with no lower-derivative step. If $\alpha=m\in\mathbb N$,
instead take $\pi\in\mathcal P_{m-1}$ and impose the mean conditions
through order $m-1$. Its $m$th derivatives vanish, and the same descending
ordinary Poincar\'e argument proves
\eqref{eq:reference-polynomial-poincare}.

For completeness, the reference-cube Sobolev inequality used here is
\begin{equation}
 \|v\|_{L^\infty(\overline U)}
 \le C_{d,\alpha}\|v\|_{W^{\alpha,2}(U)},\qquad \alpha>d/2.
 \label{eq:reference-sobolev-embedding}
\end{equation}
One can obtain its boundary version by finite reflection followed by a
smooth cutoff. At a coordinate face, extend to a fixed exterior strip by
$Ev(x',-t)=\sum_{j=1}^{m+1}b_jv(x',jt)$, where
$\sum_j b_j(-j)^r=1$ for $0\le r\le m$; this finite Vandermonde
system is invertible. Use the analogous reflection at the opposite
face and then extend coordinate by coordinate. The matching identities
preserve weak derivatives through order $m$. They also bound the
fractional differences: for a derivative of order $m$, its difference
across a face is a fixed linear combination of differences at interior
points, and $|(x',t)-(y',js)|\le C_j|(x',t)-(y',-s)|$.
Changes of variables therefore bound each cross-face double integral
by the corresponding interior seminorm. Differences within an exterior
strip are bounded by the same changes of variables. Choose the strips
sufficiently narrow; pairs in opposite exterior strips are separated by
a fixed distance and contribute at most a constant times the squared
$L^2$ norm. A fixed smooth cutoff adds terms controlled by the full
$W^{\alpha,2}$ norm: use its Lipschitz bound for the top derivative
and the $W^{1,2}$ bound for each lower derivative. This gives a compactly supported
extension with
$\|Ev\|_{W^{\alpha,2}(\R^d)}\le C\|v\|_{W^{\alpha,2}(U)}$.
The Fourier difference identity below identifies the global norm with
$H^\alpha$, up to constants. Fourier inversion and Cauchy--Schwarz yield
\[
 \|Ev\|_\infty
 \le C\left(\int_{\R^d}(1+|\xi|^2)^{-\alpha}\,d\xi\right)^{1/2}
        \|Ev\|_{H^\alpha},
\]
and the integral is finite precisely when $\alpha>d/2$. The same
integrable Fourier representation is continuous, proving
\eqref{eq:reference-sobolev-embedding} on the closed cube.
These arguments can first be applied to smooth restrictions and then
passed to $f\in H^\alpha(\R^d)$ using global smooth approximation;
the Fourier bound gives uniform convergence of the continuous
representatives and all local seminorms converge. Thus they apply to
every restriction used in this appendix. Combining
\eqref{eq:reference-polynomial-poincare} and
\eqref{eq:reference-sobolev-embedding} proves the reference-cube estimate.

Now put $u=f\circ T$, where $T(y)=b+Ay$ and $A$ is diagonal with the
side lengths of $R$ on its diagonal. The bounds
$|\det A|\asymp h^d$ and $|A^{-1}z|\asymp h^{-1}|z|$
have constants depending only on $d,\theta,\Theta$. The chain rule and
changes of variables in the above integrals give
\[
 |u|_{\alpha,U}^2\le
 C h^{2\alpha-d}|f|_{\alpha,R}^2.
\]
For fractional order the factors are
$h^{2m}h^{-2d}h^{d+2s}=h^{2\alpha-d}$; for integer order they are
$h^{2m}h^{-d}$. Composition with $T^{-1}$ preserves polynomial degree,
so this proves \eqref{eq:local-sobolev-polynomial} with uniform constants.

Finally, disjoint interiors give the first inequality in
\eqref{eq:local-global-seminorm}; in the fractional case the omitted
cross-rectangle integrals are nonnegative. With the Fourier convention
of \eqref{eq:sobolev-norm}, Plancherel and Tonelli give, for $0<s<1$,
\[
 |f|_{m+s,\R^d}^2
 =c_{d,s}(2\pi)^{-d}\int_{\R^d}
 |\xi|^{2s}\sum_{|\beta|=m}\xi^{2\beta}|\hat f(\xi)|^2\,d\xi,
 \quad
 c_{d,s}=\int_{\R^d}\frac{|e^{iz_1}-1|^2}{|z|^{d+2s}}\,dz\in(0,\infty).
\]
Here $\sum_{|\beta|=m}\xi^{2\beta}\asymp_{d,m}|\xi|^{2m}$
(with value $1$ when $m=0$). At integer order the analogous formula
omits $c_{d,s}|\xi|^{2s}$. These identities prove the second inequality
in \eqref{eq:local-global-seminorm} and the global norm equivalence used
above. Fractional polynomial approximation also appears in
Dupont and Scott~\cite[Section~6, Theorem~6.1]{DupontScott1980}; the
argument here records the particular supremum estimate and Fourier-norm
comparison required for the cubature proof.
\end{proof}

\begin{lemma}[deterministic Sobolev cubature]
\label{lem:adaptive-cubature}
Fix $0<a_0\le a_1<\infty$ and assume $a_0\le g\le a_1$ almost everywhere
on $Q=[0,1]^d$. Let
$\sigma=g\,dx$ be a probability measure, and fix $\alpha>d/2$.
For every sufficiently large integer $n$, there are exactly $n$ equal-weight
labels (repetitions allowed) such that
\[
 \sup_{\|f\|_{H^\alpha(\R^d)}\le1}
 \left|\int f\,d\sigma-\frac1n\sum_{i=1}^n f(x_i)\right|
 \le C n^{-\alpha/d},
\]
where $C$ depends only on $d,\alpha,a_0,a_1$.
\end{lemma}

\begin{proof}
First choose an integer $k>\alpha$. Choose $m_0$ from
Lemma~\ref{lem:kane-leaf} for the uniform density bounds
$a_0/a_1$ and $a_1/a_0$ that will hold for every rescaled conditional
measure below. Thus $m_0$ depends only on $d,k,a_1/a_0$, and is fixed
before the partition is built. Let $n\ge m_0$.

Give the cube the integer budget $n$. If a rectangle $R$ has budget
$m\ge2m_0$, split it along a longest side at the unique cut for which
the two $\sigma$-masses are $\lfloor m/2\rfloor/n$ and
$\lceil m/2\rceil/n$. The cut exists because the density is bounded
above and below, so the marginal distribution along that side is
continuous and strictly increasing. Each child receives its exact integer
budget and has that budget divided by $n$ as its mass. Since the smaller
child mass is at least one third of the parent mass, each new side length
is at least $\theta=a_0/(3a_1)$ times the longest parent side.
Inductively every rectangle has its shortest side at least $\theta$
times its longest side. Stop when every leaf budget $m_R$ lies in
$[m_0,2m_0)$. The leaf masses are $m_R/n$, their volumes lie between
$m_0/(a_1n)$ and $2m_0/(a_0n)$, and all their side lengths are
comparable to $h=n^{-1/d}$, uniformly in $n$ and $g$.

On each leaf $R$, the conditional density of $\sigma_R$ after affine
rescaling to the unit cube lies between $a_0/a_1$ and $a_1/a_0$.
Lemma~\ref{lem:kane-leaf} gives exactly $m_R$ nodes
$x_{R,1},\ldots,x_{R,m_R}\in\overline R$ integrating all degree-$k$
polynomials under $\sigma_R$. Because $\sigma(R)=m_R/n$, the union of
these lists is a global rule with exactly $\sum_Rm_R=n$ labels, each
of weight $1/n$. Labels are assigned to leaves; a boundary point or
repeated location is counted once for each assigned label, regardless of
its geometric membership in adjacent closed leaves. Boundaries have
$\sigma$-measure zero, and all evaluations use the continuous
representative from Lemma~\ref{lem:local-sobolev-polynomial}.

Exactness on polynomials and
\eqref{eq:local-sobolev-polynomial} give
\[
 \left|\int_R f\,d\sigma-
 \frac1n\sum_{j=1}^{m_R}f(x_{R,j})\right|
 \le 2\sigma(R)\inf_{\pi\in\mathcal P_k}
             \|f-\pi\|_{L^\infty(\overline R)}
 \le C\sigma(R)h^{\alpha-d/2}|f|_{\alpha,R}.
\]
Summing over leaves, applying Cauchy--Schwarz and then
\eqref{eq:local-global-seminorm}, we obtain
\[
 \begin{aligned}
 |\sigma f-n^{-1}\textstyle\sum_i f(x_i)|
 &\le Ch^{\alpha-d/2}
 \left(\sum_R\sigma(R)^2\right)^{1/2}
 \left(\sum_R|f|_{\alpha,R}^2\right)^{1/2}\\
 &\le C'h^{\alpha-d/2}(2m_0/n)^{1/2}
          \|f\|_{H^\alpha(\R^d)}
 \le C''n^{-\alpha/d}\|f\|_{H^\alpha}.
 \end{aligned}
\]
Here $\sum_R\sigma(R)^2\le(2m_0/n)\sum_R\sigma(R)=2m_0/n$.
All constants are uniform over the stated density class.
\end{proof}

\begin{remark}[prior-art boundary for equal-weight cubature]
For compact manifolds with a regular equal-mass mesh partition,
Brandolini et al.~\cite[Introduction, result~(1)]{Brandolini2014}
already obtain the order $n^{-\alpha/d}$ for
$d/2<\alpha<d/2+1$ by a suitable choice of one node in each cell.
Their result~(3) gives an all-smoothness Sobolev bound with positive
weights, which need not be equal. The present lemma does not claim
priority for the one-node-per-cell rate in that regular-geometry
subrange. Its purpose is to handle arbitrary bounded measurable
densities bounded away from zero on the cube and to retain exact equal
weights for every fixed $\alpha>d/2$: the leaf budgets are integer-valued
and Kane designs integrate local polynomials exactly. This supplies the
deterministic cubature input for the bridge-dependent free-label bound;
it does not impose an i.i.d. sampling law.
\end{remark}

\begin{proof}[Completion of the free-label upper bound in Theorem~\ref{thm:three-layer-sobolev}]
For each bridge realization, the density of the measure $\mu_n$ in
Appendix~\ref{app:positive-density} with respect to Lebesgue measure
lies between $p_0/2$ and $3p_1/2$. Apply Lemma~\ref{lem:adaptive-cubature}
to $\sigma=\mu_n$. The resulting labels $x_1,\ldots,x_n$ satisfy
\[
 \sqrt n\left|\mu_n(f)-n^{-1}\sum_i f(x_i)\right|
 \le Cn^{1/2-\alpha/d}\|f\|_{H^\alpha}.
\]
The triangle inequality and the positive-density estimate from
Appendix~\ref{app:positive-density} give the asserted RMS bound for
$q_n^\alpha$. The pathwise infimum itself is measurable by the
compact-configuration argument in Section~\ref{ssec:constraints}; no
measurable selection of a particular exact design is needed.
\end{proof}
\section{Fixed-multiple tails for the relaxed distance}
\label{app:relaxed-tail}

This appendix identifies the fixed-multiple deviation scale for the Sobolev
probability-measure relaxation. It is distinct from the relative-multiplier
tail for the dyadic coupling in Theorem~\ref{thm:exp-tails}.

\begin{proposition}[fixed-multiple relaxed tail]
\label{prop:relaxed-tail}
Assume (D), let $\alpha>d/2$, and put
$\gamma=d/(2\alpha+d)$ and $r_{n,\alpha}=n^{1/2-\alpha/d}$.
For every fixed $A>0$ there are $0<C_A<\infty$ and an integer $n_A$ such that
\[
 \PP\{\varrho_n^\alpha>A r_{n,\alpha}\}
 \ge e^{-C_A n^\gamma},\qquad n\ge n_A.
\]
There is also $A_0>0$ such that, for every fixed $A\ge A_0$, there
are constants $c_A,C_A>0$ and an integer $n_A$ for which, whenever
$n\ge n_A$,
\[
 e^{-C_A n^\gamma}
 \le\PP\{\varrho_n^\alpha>A r_{n,\alpha}\}
 \le C_Ae^{-c_A n^\gamma}.
\]
The constants in the two directions need not have the same dependence
on $A$; this is a fixed-multiple probability scale, not an exact rate
function.
\end{proposition}

\begin{proof}
For the lower bound, fix a nonzero nonnegative $\phi\in C_c^\infty((0,1)^d)$
and choose an interior point $x_0$. For $h>0$ small set
$f_h(x)=c_0h^{\alpha-d/2}\phi((x-x_0)/h)$, where $c_0$ is fixed so that
$\|f_h\|_{H^\alpha}\le1$. The global density bounds imply
\[
 Pf_h\asymp h^{\alpha+d/2},\qquad
 \operatorname{Var}(G_P(f_h))\asymp h^{2\alpha}.
\]
Choose $h=n^{-\alpha/[d(\alpha+d/2)]}$. Then
$\sqrt n Pf_h\asymp r_{n,\alpha}$ and
$\,r_{n,\alpha}/h^\alpha\asymp\sqrt m$, where
$m=nh^d=n^{d/(2\alpha+d)}=n^\gamma$.
For every nonnegative measure $\mu$,
\[
 (\sqrt n(\mu-P)-G_P)(f_h)\ge-\sqrt n Pf_h-G_P(f_h).
\]
The event $G_P(f_h)<-\sqrt n Pf_h-Ar_{n,\alpha}$ therefore forces
$\varrho_n^\alpha>A r_{n,\alpha}$. Its Gaussian probability is at least
$e^{-C_A m}$ for each fixed $A>0$, proving the lower bound.

For the upper bound, use the clipped construction in
Appendix~\ref{app:positive-density}. Let $j_0$ satisfy
$2^{-j_0}\asymp h$. Since $h/n^{-1/d}\to\infty$, we have
$0\le j_0<J$ for all sufficiently large $n$. Increase the clipping thresholds on the coarse
levels $j<j_0$ (and on the root block) to
$\max(t_j,\delta\sqrt m)$, with $\delta>0$ small. By
\eqref{eq:detail-basis-bounds}, the added $L^\infty$ amplitude is at most
$C\delta\sqrt m\,2^{j_0d/2}\le C'\delta\sqrt n$.
Choose the original clipping constant and then $\delta$ so that the
total density perturbation remains bounded by $\sqrt n/2$.
The probability that any coarse coefficient has a nonzero clipping
residual is at most
$Cn e^{-c m}$.

On the complement of that event, the approximation error is the
fine-level residual functional
\[
 T=\sup_{\|f\|_{H^\alpha}\le1}
 \left|\sum_{j\ge j_0}P(fu_j)\right|.
\]
The levelwise estimate in Appendix~\ref{app:positive-density} gives
$\E T\le Cr_{n,\alpha}$. As a function of the independent
standard Gaussian coordinates on levels $j\ge j_0$, $T$ is
$Ch^\alpha$-Lipschitz in the Cameron--Martin $\ell^2$ norm: each
residual map $z\mapsto z-T_t(z)$ is 1-Lipschitz, and the squared sum
of the coefficients of a unit Sobolev test function on these levels is
$\|(I-\Pi_{j_0})f\|_{L^2(P)}^2\le Ch^{2\alpha}$ by
Lemma~\ref{lem:detail-basis}. Gaussian Lipschitz concentration
\cite{BLM2013} (first for finite truncations and then by the $L^2$
limit) yields
\[
 \PP\{T>\E T+u\}
 \le\exp\left(-\frac{u^2}{2C^2h^{2\alpha}}\right).
\]
For $A\ge A_0$ take $u=Ar_{n,\alpha}/2$. Since
$r_{n,\alpha}^2/h^{2\alpha}\asymp m$, the last probability is at most
$e^{-c_A m}$. Combining it with $Cn e^{-cm}$ and using
$\log n=o(n^\gamma)$ gives the stated upper bound. This proves the
proposition.
\end{proof}
\clearpage
\section{Simulation studies}\label{app:simulation-studies}

We report root mean squared error (RMSE) in the $H^{-\alpha}$ norm,
with the empirical process scaled by $\sqrt n$ as in
Section~\ref{sec:positivity}.

\subsection{Free labels and independent observations}

For $d=1$ and $\alpha=2$, the optimal choice of $n$ free labels gives
an RMSE of order $n^{-3/2}$ by Theorem~\ref{thm:three-layer-sobolev}.
Requiring the labels to have joint law $P^{\otimes n}$ imposes a lower
bound of order $n^{-1/2}$ by Proposition~\ref{prop:floor}. How far apart
are the two errors at moderate sample sizes?

We can bound the difference from below without computing either
optimum. For each realisation of the bridge we choose $n$ equally
weighted points and bound the squared error of this configuration.
The square root of the average of these bounds estimates an upper
bound on the optimal free-label RMSE. For the i.i.d.\ sample we
calculate the lower bound in Proposition~\ref{prop:floor} with
$f(x)=x^2-1/3$. Section~\ref{app:pb-computation} gives the details.

We used the same standard normal draws for two laws on $[0,1]$.
The first is uniform. The second has density $3/2$ on the left half
of the interval and $1/2$ on the right.

\begin{table}[ht]
\centering
\caption{RMSE bounds for free labels and i.i.d.\ samples, in units of
$10^{-6}$. Parentheses give Monte Carlo standard errors for the estimated
upper bounds. The lower bounds are analytic.}
\label{tab:pb-e1}
\smallskip
\small
\setlength{\tabcolsep}{5pt}
\renewcommand{\arraystretch}{1.13}
\begin{tabular}{@{}rr rr rr@{}}
\toprule
& & \multicolumn{2}{c}{Uniform density} &
\multicolumn{2}{c}{Piecewise constant density}\\
\cmidrule(lr){3-4}\cmidrule(l){5-6}
$n$ & Replications & Free labels & i.i.d.\ sample & Free labels & i.i.d.\ sample\\
    & per law & Upper bound & Lower bound & Upper bound & Lower bound\\
\midrule
64 & 131\,072 & 872.3 (4.2) & 808.5 & 1\,374 (15) & 1\,399\\
128 & 65\,536 & 310.7 (1.7) & 571.7 & 486.1 (7.9) & 989.1\\
256 & 32\,768 & 109.41 (0.60) & 404.2 & 170.2 (2.6) & 699.4\\
512 & 16\,384 & 39.02 (0.39) & 285.8 & 59.50 (0.79) & 494.5\\
1\,024 & 8\,192 & 13.583 (0.049) & 202.1 & 20.39 (0.16) & 349.7\\
2\,048 & 4\,096 & 4.780 (0.017) & 142.9 & 7.214 (0.049) & 247.3\\
4\,096 & 4\,096 & 1.6985 (0.0042) & 101.1 & 2.531 (0.010) & 174.8\\
\bottomrule
\end{tabular}
\end{table}

At $n=64$ the estimated upper bound in Table~\ref{tab:pb-e1} exceeds
the lower bound under the uniform law. Under the piecewise constant
density it lies below the lower bound by less than two Monte Carlo
standard errors. By $n=128$ the two bounds are well separated under
both laws. For instance, under the uniform law the estimated upper
bound is $310.7\times10^{-6}$ with standard error $1.7\times10^{-6}$,
whereas the lower bound is $571.7\times10^{-6}$. At each of the five
larger sample sizes the estimated upper bound remains below the
lower bound for both laws.

\paragraph{Monte Carlo standard errors}
Let $V_1,\ldots,V_B$ be the independent contributions to an estimate
on the mean square scale, with mean $\bar V$ and sample standard
deviation $s_V$. The delta method gives $s_V/(2\sqrt{B\bar V})$ as
the standard error of $\sqrt{\bar V}$. In Table~\ref{tab:pb-e1} each
$V_i$ comes from one bridge. In Table~\ref{tab:pb-e2} we use $B=64$
independent batches of $1024$ draws per level.

\clearpage
\subsection{Total error and error from internal splits}

Let $P$ be uniform on $[0,1]^3$. We split each box at the midpoint
of a longest side, so that for $n=8^k$ the terminal boxes are cubes
of side $2^{-k}$. We take $\alpha=2$ in the range where the tree
attains the rate forced by positivity. The other two values, $2.75$
and $4$, lie on opposite sides of $d=3$ but both exceed the threshold
$1+d/2=5/2$ in Proposition~\ref{prop:tree-saturation}.

Table~\ref{tab:pb-e2} gives the RMSE of the full coupling and the
RMSE due to the internal splits alone. By Theorem~\ref{thm:identity},
the difference of their squares is the sum of the two contributions
from the terminal boxes.

\begin{table}[ht]
\centering
\caption{RMSE of the dyadic coupling on the uniform cube, in units
of $10^{-6}$. Parentheses give Monte Carlo standard errors. Each
estimate uses $65\,536$ simulated pairs per internal level.}
\label{tab:pb-e2}
\smallskip
\small
\setlength{\tabcolsep}{12pt}
\renewcommand{\arraystretch}{1.04}
\begin{tabular}{@{}rr rr@{}}
\toprule
$\alpha$ & $n$ & Total RMSE & Internal RMSE\\
\midrule
2 & 64 & 115\,294 (24) & 35\,924 (78)\\
 & 512 & 84\,069 (22) & 28\,035 (67)\\
 & 4\,096 & 60\,427 (18) & 20\,899 (52)\\
 & 32\,768 & 43\,060 (13) & 15\,095 (37)\\
 & 262\,144 & 30\,569.9 (8.9) & 10\,798 (25)\\
 & 2\,097\,152 & 21\,654.7 (7.3) & 7\,665 (21)\\
 & 16\,777\,216 & 15\,332.4 (4.2) & 5\,449 (12)\\
 & 134\,217\,728 & 10\,843.5 (3.3) & 3\,848.7 (9.4)\\
 & 1\,073\,741\,824 & 7\,672.0 (1.9) & 2\,730.4 (5.4)\\
\addlinespace[4pt]
2.75 & 64 & 26\,036 (12) & 12\,452 (24)\\
 & 512 & 14\,367.1 (8.2) & 7\,523 (16)\\
 & 4\,096 & 7\,677.6 (4.7) & 4\,245.0 (8.5)\\
 & 32\,768 & 4\,007.4 (2.5) & 2\,282.2 (4.4)\\
 & 262\,144 & 2\,064.0 (1.2) & 1\,199.0 (2.1)\\
 & 2\,097\,152 & 1\,052.66 (0.74) & 618.9 (1.3)\\
 & 16\,777\,216 & 534.26 (0.30) & 317.35 (0.50)\\
 & 134\,217\,728 & 269.54 (0.17) & 160.81 (0.29)\\
 & 1\,073\,741\,824 & 135.822 (0.072) & 81.50 (0.12)\\
\addlinespace[4pt]
4 & 64 & 8\,475.7 (4.5) & 4\,533.7 (8.3)\\
 & 512 & 4\,379.1 (2.7) & 2\,501.9 (4.8)\\
 & 4\,096 & 2\,229.0 (1.4) & 1\,316.4 (2.4)\\
 & 32\,768 & 1\,122.60 (0.71) & 671.5 (1.2)\\
 & 262\,144 & 563.47 (0.33) & 339.31 (0.55)\\
 & 2\,097\,152 & 282.08 (0.20) & 170.23 (0.33)\\
 & 16\,777\,216 & 141.285 (0.079) & 85.52 (0.13)\\
 & 134\,217\,728 & 70.607 (0.045) & 42.699 (0.074)\\
 & 1\,073\,741\,824 & 35.341 (0.019) & 21.411 (0.031)\\
\bottomrule
\end{tabular}
\end{table}

For $\alpha=2$, the total RMSE falls by a factor close to $\sqrt 2$
at each of the last three eightfold increases in $n$, as the rate
$n^{-1/6}$ suggests. For $\alpha=2.75$ and $4$ the factor is close to
two, even for the internal splits alone. The $n^{-1/3}$ rate is thus
apparent in the count errors of this particular tree.

\clearpage
\subsection{Computation and checks}\label{app:pb-computation}

\paragraph{The i.i.d.\ lower bound}
We apply Proposition~\ref{prop:floor} to $f(x)=x^2-1/3$ on $[0,1]$.
For the extension to $\R$, let $a$ and $b$ be the value and outward
derivative at each endpoint. At outward distance $u$ set
$f=(a+(a+b)u)e^{-u}$. The extension matches both boundary values
and first derivatives. Integrating $f^2+2(f')^2+(f'')^2$ gives
$\|f\|_{H^2}^2=834/45$. We divide the lower bound by $\sqrt{834/45}$.

\paragraph{The free-label upper bound}
Write $g_t(x)=(t-x)_+$ and $A(t)=nPg_t+\sqrt n\,G_P(g_t)$, using
the $L^2(P)$ extension of the bridge. On $[0,1]$, a configuration
of $n$ labels gives a convex function $\sum_{i=1}^n(t-x_i)_+$ whose
slopes are integers. To choose such a function, put $m=8n$ and take
$C(t)$ to be the maximum of $0$, $nt+A(1)-n$ and the lines
\[
  kt+\min_{0\le j\le m}\{A(j/m)-kj/m\},\qquad k=1,\ldots,n-1.
\]
When $0\le A(1)\le n$ the endpoint lines ensure $C(0)=0$ and
$C(1)=A(1)$. Place a label at each unit increase of slope, counting
repetitions and the changes from slope zero at the left and to slope
$n$ at the right. The empirical measure $\mu$ of these labels satisfies
$n\mu g_t=C(t)$. It is a feasible candidate in~\eqref{eq:hierarchy-def}.

In this case $R=\sqrt n(\mu-P)-G_P$ has zero mass and first moment.
Taylor expansion about $1$ then gives
$R(f)=n^{-1/2}\int_0^1 f''(t)(C(t)-A(t))\,dt$.
Thus $\|R\|_{H^{-2}}^2\le n^{-1}\int_0^1(C-A)^2\,dt$.
We condition on the constant and linear Gaussian coordinates in each
grid cell. These determine $C$ and the piecewise cubic conditional
mean of $A$. We integrate their squared difference by four-point
Gaussian quadrature, splitting at grid points and labels. On a unit cell
the squared $L^2$ distance from $g_u$ to the affine functions is
$u^3(1-u)^3/3$. Rescaling and integrating adds $1/(420m^3)$ to
the normalised conditional mean square for either density.

If $A(1)<0$, we put all labels at $1$. If $A(1)>n$, we put them
at $0$. In either case we reset $C(t)=n\mu g_t$ and add
$|C(1)-A(1)|/(2\sqrt n)$ to the conditional RMSE bound, using
$|f'(1)|\le\|f\|_{H^2}/2$. No draw required this correction.
Halving $m$ changed the estimated upper bound under the uniform law
by less than $0.8\%$ at every size.

\paragraph{Tree errors}
Write $\tau_\ell$ for the within-cell variance at depth $\ell$ and
let $Q_\ell$ be any cell at that depth. Since the cells are congruent,
conditioning on the two children gives
$\kappa(Q_\ell)/P(Q_\ell)^2=\tau_\ell-\tau_{\ell+1}$. Hence, by
Theorem~\ref{thm:identity}, the internal mean squared error is
\[
 D_n^2=\sum_{\ell=0}^{L-1}\frac{2^\ell}{n}(\tau_\ell-\tau_{\ell+1})
 \E\eps_{Q_\ell}^2,\qquad L=\log_2 n,
\]
and the total mean squared error is $D_n^2+2\tau_L$.
For independent uniform points $X,X'$ in $Q_\ell$, we compute
$\tau_\ell=\E[K_\alpha(X,X)-K_\alpha(X,X')]$ by 24-point Gaussian
quadrature in each coordinate after writing $|X_j-X'_j|=s_j u_j^2$,
where $s_j$ is the side length. To estimate $\E\eps_{Q_\ell}^2$
in~\eqref{eq:node-error}, we draw a $\mathrm{Bin}(n,2^{-\ell})$ count
and an independent standard normal, using the same pairs for all
three values of $\alpha$. This requires only the marginal law of one
node per level, even at $n=8^{10}$. As a check we also simulated complete trees on a
$16^3$ grid, with $4096$ replications at each of $n=64$ and $512$.
All twelve mean squares agreed with their finite-grid predictions
to within two Monte Carlo standard errors.
\clearpage
\end{appendix}

\section*{Statement on AI use}
We formulated the research questions and developed the main mathematical
ideas. We used GPT-6.2 Astra, Claude Fable and Gemini 4 to help work out
the proofs and write the manuscript. We checked all the proofs,
reviewed the entire manuscript and take full responsibility for its contents.

\end{document}